\documentclass[11pt]{amsart}
\usepackage{amsmath,amssymb,amsfonts,amsthm}
\usepackage[margin=1.1in]{geometry}
\usepackage[hypertexnames=false]{hyperref}
\usepackage{enumitem,booktabs,array}
\usepackage{xcolor}
\usepackage{tikz}
\usepackage{verbatim}
\usetikzlibrary{decorations.pathreplacing}
\newtheorem{theorem}{Theorem}[section]
\newtheorem{proposition}[theorem]{Proposition}
\newtheorem{lemma}[theorem]{Lemma}
\newtheorem{corollary}[theorem]{Corollary}
\theoremstyle{definition}
\newtheorem{definition}[theorem]{Definition}
\newtheorem{remark}[theorem]{Remark}
\newtheorem{conjecture}[theorem]{Conjecture}
\numberwithin{equation}{section}

\def\R{\mathbb R}
\def\C{\mathbb C}
\def\ds{\,ds}
\def\II{\mathrm{II}}
\def\cD{\mathcal D}

\def\cV{\mathcal V}

\def\cA{\mathcal A}
\def\cL{\mathcal L}

\def\pp{\mathfrak p}
\def\fE{\mathfrak E}

\def\dist{\mathrm{dist}}

\title{Curve shortening flow untwists twisted curves}
\author{Gabriel Khan}
\email{gabe.khan.math@gmail.com}
\date{\today}

\begin{document}

\begin{abstract}
A closed curve in $\R^{3}$ is \emph{twisted} if its curvature $\kappa$ and its torsion $\tau$ are both positive everywhere. We prove that every closed twisted curve, evolving by curve shortening flow, forms an inflection ($\kappa=0$ at some point) strictly before its singular time. The proof uses the curvature--torsion entropy and analyzes the complexified curvature in complex arclength. The argument has been formalized in Lean~4, assuming standard properties of curve shortening flow. 

The mathematical arguments in this paper were devised by Claude Opus 5.5 (Anthropic), which also wrote the Lean formalization. The author posed the problem, proposed the entropy-based approach, and has rewritten and edited the text to improve clarity and exposition.
\end{abstract}

\maketitle
\tableofcontents

\section{Introduction}\label{sec:intro}

\begin{figure}[tbp]
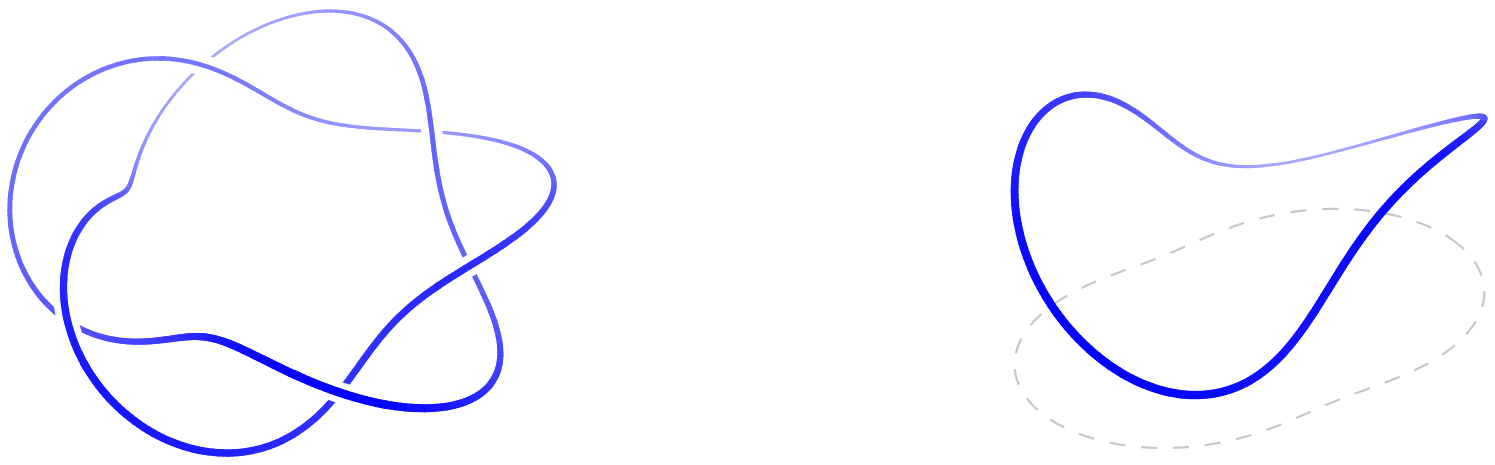

\centering
\begin{tikzpicture}
\begin{scope}
\input{figures/twisted-knot.tikz}
\node[font=\scriptsize,align=center,text width=6cm] at (0,-2.6) {(a) a twisted $(2,5)$ torus knot};
\end{scope}
\begin{scope}[xshift=6.4cm,yshift=0.2cm]
\input{figures/twisted-bean.tikz}
\node[font=\scriptsize,align=center,text width=4.5cm] at (0,-2.8) {(b) an unknotted twisted curve, above its projection to the $xy$-plane (dashed)};
\end{scope}
\end{tikzpicture}
\caption{Two examples of twisted curves.}\label{fig:twisted}
\end{figure}

Let $\gamma:\mathbb{S}^{1}\times[0,\omega)\to\R^{3}$ be a smooth solution of curve shortening flow,
\[
\partial_t\gamma=\partial_s^{2}\gamma=\kappa N,
\]
with maximal existence time $\omega<\infty$. Here $s$ is arclength, $\kappa\ge0$ is the curvature and $N$ the principal normal. We call the curve \emph{twisted} at time $t$ if the curvature $\kappa$ and the torsion $\tau$ are both positive everywhere on $\gamma_t$ (Figure~\ref{fig:twisted}).\footnote{Curves with $\tau<0$ everywhere reduce to this case by a reflection.}  The main result of this paper is that a closed curve cannot stay twisted all the way to its singular time.

\begin{theorem}\label{thm:main}
Let $\gamma_t$, $t\in[0,\omega)$, be a closed curve shortening flow in $\R^{3}$ with maximal time $\omega$, and suppose that $\gamma_0$ is twisted. Then the flow forms an inflection before its singular time. More precisely, if $T_{\rm tw}$ is the supremum of the times $t$ such that $\gamma$ is twisted on $[0,t]$, then $T_{\rm tw}<\omega$ and $\gamma_{T_{\rm tw}}$ has an inflection point, that is, a point $x$ with $\kappa(x,T_{\rm tw})=0$.
\end{theorem}

\begin{remark} Twistedness cannot be lost by the torsion vanishing while the curvature remains positive. So long as $\kappa>0$, the torsion stays positive (Lemma~\ref{lem:tau}). 
\end{remark}

This should be contrasted with the planar case where an application of Sturm's principle implies the number of inflection points cannot increase~\cite{An88}. In space, Theorem~\ref{thm:main} shows that a twisted curve is forced to create one.

\subsection{Background}\label{sec:context}

\subsubsection{Curves in the plane} Curve shortening flow was originally studied for curves in the plane, and its behavior in that setting is well understood. Gage and Hamilton~\cite{GH} showed that a convex curve stays convex and shrinks to a point, becoming asymptotically round as it does. Grayson~\cite{Gr} showed that every embedded curve becomes convex before it becomes singular, so every embedded plane curve shrinks to a round point. Huisken later found a distance comparison principle that simplifies the proof~\cite{Hu98}, and Andrews and Bryan~\cite{AB} sharpened it to give a short, direct proof of Grayson's theorem. Both arguments compare distances along the curve with distances in the plane.

For immersed curves, singularities come in two kinds, Type~I and Type~II. At a \emph{Type~I} singularity the rescaled curves converge to a self-similar shrinking solution~\cite{Hu90}: a circle, possibly multiply covered, or one of the curves classified by Abresch and Langer~\cite{AL}. The Abresch--Langer curves are non-generic, so we expect that, generically, the self-crossings of a curve with a Type~I singularity disappear along the flow and the curve shrinks to a round point. Some curves, however, cannot do this for topological reasons. For example, the flow preserves the turning number, so a curve whose turning number is not plus or minus one never loses all of its self-crossings and cannot shrink to a round point. Even when the turning number is no obstruction, removing the loops may require deforming a large part of the curve, and a small loop can collapse before this happens. 

At a \emph{Type~II} singularity a suitable blow-up sequence converges to the Grim Reaper curve $y=-\log\cos x$ (Angenent~\cite{An91a}, Altschuler~\cite{Al}), which is a translating soliton under the flow. So one expects that, generically, an immersed plane curve either shrinks to a round point or forms cusps where small loops collapse (Figure~\ref{fig:planar}).

The theory for curve shortening flow in the plane (and codimension-one mean curvature flow more generally) relies heavily on the \emph{avoidance principle}: solutions that start disjoint stay disjoint, and the number of self-intersections of a solution cannot increase~\cite{An91b}. In particular, an embedded curve stays embedded, which is essential for the comparison principles of Huisken and of Andrews--Bryan. More generally, the avoidance principle is crucial for arguments based on the \emph{extrinsic}, ambient geometry.

For a good reference on curve shortening flow in the plane or on surfaces, we refer readers to the book of Chou and Zhu~\cite{CZ}.

\begin{figure}[tbp]
\centering
\begin{tikzpicture}[scale=0.9]
\begin{scope}
\draw[thick,blue] plot[domain=0:360,samples=120,smooth] ({(1+0.3*cos(3*\x))*cos(\x)},{(1+0.3*cos(3*\x))*sin(\x)});
\draw[thick,blue!70] plot[domain=0:360,samples=120,smooth] ({0.7*(1+0.07*cos(3*\x))*cos(\x)},{0.7*(1+0.07*cos(3*\x))*sin(\x)});
\draw[thick,blue!45] (0,0) circle (0.35);
\fill[blue!45] (0,0) circle (1.2pt);
\node[align=center,font=\scriptsize,text width=3.9cm] at (0,-2.05) {(a) an embedded curve becomes\\ convex and shrinks to a round point};
\end{scope}
\begin{scope}[xshift=5.2cm,yshift=0cm]
\draw[thick,red] plot[domain=0:360,samples=200,smooth] ({(0.5+cos(\x))*cos(\x)-0.75},{(0.5+cos(\x))*sin(\x)});
\draw[->] (0.15,0.15)--(-0.45,0.05);
\node[align=center,font=\scriptsize,text width=3.9cm] at (0,-2.05) {(b) a small inner loop collapses\\ into a cusp: a Type~II singularity};
\end{scope}
\begin{scope}[xshift=10.4cm,yshift=-0.9cm]
\draw[->] (-1.7,0)--(1.7,0) node[right]{\scriptsize $x$};
\draw[->] (0,-0.2)--(0,2.2) node[above]{\scriptsize $y$};
\draw[dotted] (-1.5708,0)--(-1.5708,2.1); \draw[dotted] (1.5708,0)--(1.5708,2.1);
\draw[thick,red] plot[domain=-1.42:1.42,samples=100,smooth] (\x,{-ln(cos(\x r))});
\node[align=center,font=\scriptsize,text width=3.9cm] at (0,-1.15) {(c) the blow-up limit, the Grim\\ Reaper $y=-\log\cos x$};
\end{scope}
\end{tikzpicture}
\caption{Singularities of curve shortening flow in the plane, schematically. (a) Gage--Hamilton and Grayson: an embedded curve becomes convex and shrinks to a round point. (b) An immersed curve, here a lima\c{c}on, can develop a Type~II singularity when its small inner loop (arrow) collapses. (c) Rescaling near such a singularity gives the Grim Reaper, which translates under the flow.}\label{fig:planar}
\end{figure}

\subsubsection{Curves in space} Curve shortening flow is defined for curves in $\R^{n}$. For $n\ge3$, however, the avoidance principle fails; two distant strands of a curve can pass through each other and an initially embedded curve can become self-intersecting. As a result, many of the techniques that work in the plane are lost. 

One of the first insights into the structure of spatial curve shortening flow is due to Altschuler~\cite{Al}, who showed that singularities are asymptotically planar: along an \emph{essential blow-up sequence} (points and times at which $\kappa^{2}$ is at least a fixed fraction of its maximum), $\tau/\kappa\to0$, and the rescaled curves converge to the planar models above.\footnote{In particular, Type~II blow-ups for spatial curves are also Grim Reapers. The solitons of curve shortening flow in $\R^{n}$ are described in~\cite{AAAW}.}  In a subsequent paper, Altschuler and Grayson extended curves into space as a way to continue planar flows through their singularities~\cite{AG}.

Yang and Jiao~\cite{YJ} extended Altschuler's result to curves in Euclidean space of arbitrary dimension. Litzinger~\cite{Li} revisited the singularity analysis in high codimension and showed that curves whose Gaussian entropy, in the sense of Colding and Minicozzi~\cite{CM}, is below a threshold shrink to round points. 

Minar\v{c}{\'\i}k and Bene\v{s}~\cite{MB} studied the long-term behavior of space curves. They showed that a space curve whose orthogonal projection to some plane is convex keeps this property. Sun~\cite{Su} showed that a closed curve whose projection to some plane is convex shrinks to a point. Corrales~\cite{Co} ruled out Type~II singularities for embedded curves with total curvature less than $4\pi$, assuming that a spanning minimal disc has bounded Gauss curvature and that the knot type does not change under the flow.

\subsubsection{Spherical curves} 
An important special case, where much more is known, is a curve that lies on a sphere. A curve on a sphere stays on a shrinking concentric sphere, and after rescaling the flow becomes curve shortening flow on the sphere, a codimension-one flow, and much of the planar theory carries over with spherical geometry in place of Euclidean geometry. Gage~\cite{Ga90} and Grayson~\cite{Gr89} studied curve shortening on surfaces, and Bryan, Langford and Zhu~\cite{BLZ} proved a sharp distance comparison on the round sphere, with a short proof that a simple spherical curve either shrinks to a round point or converges to a great circle.

\subsubsection{A conjectural picture of spatial singularities} 
\begin{figure}[tbp]
\centering
\begin{tikzpicture}[scale=0.62]
\begin{scope}
\draw[thick,red] plot[domain=-3.3:3.3,samples=150,smooth] ({\x-1.6*sin(\x r)},{1-1.6*cos(\x r)});
\fill[red] (0,1.046) circle (2.5pt);
\node[align=center,font=\scriptsize] at (0,-1.7) {in the plane: the strands\\ cannot cross, so the loop\\ shrinks to a cusp};
\end{scope}
\begin{scope}[xshift=8.3cm]
\draw[thick,blue] plot[domain=-3.3:3.3,samples=150,smooth] ({\x-1.6*sin(\x r)},{1-1.6*cos(\x r)});
\draw[white,line width=5pt] plot[domain=1.2:2.0,samples=30,smooth] ({\x-1.6*sin(\x r)},{1-1.6*cos(\x r)});
\draw[thick,blue] plot[domain=1.15:2.05,samples=30,smooth] ({\x-1.6*sin(\x r)},{1-1.6*cos(\x r)});
\node[align=center,font=\scriptsize] at (0,-1.7) {in space: one strand passes\\ over the other};
\end{scope}
\draw[->,thick] (11.6,1)--(13.2,1);
\begin{scope}[xshift=16.6cm]
\draw[thick,blue] plot[domain=-3.3:3.3,samples=150,smooth] ({\x-0.55*sin(\x r)},{1-0.55*cos(\x r)});
\node[align=center,font=\scriptsize] at (0,-1.7) {the loop slides off};
\end{scope}
\end{tikzpicture}
\caption{Why Type~II singularities should be rare in space. In the plane (left), a small loop cannot escape and it collapses into a cusp. In space (middle), the two strands at the crossing are at different heights, so after a small perturbation the loop can slide off (right) without the curve becoming singular.}\label{fig:untwist}
\end{figure}
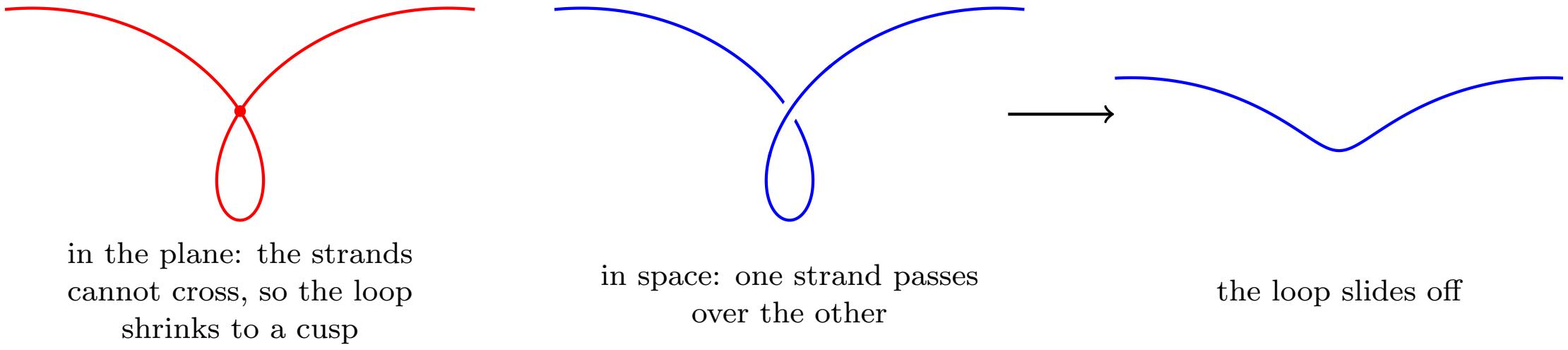

In the plane, Type~II singularities form when a small loop collapses. In space, a small loop has room: after a small perturbation it can move out of its plane, and the two strands at its crossing can pass over one another. The loop then slides off, and the curve never becomes singular (Figure~\ref{fig:untwist}).\footnote{The loop cannot slide off without an inflection forming. While $\kappa>0$, the tantrix $T=\partial_s\gamma$ is an immersed closed curve on $\mathbb{S}^{2}$, and the flow moves it by a regular homotopy. Immersed closed curves on $\mathbb{S}^{2}$ fall into exactly two regular homotopy classes~\cite{Sm}, and a great circle traversed twice is not regularly homotopic to one traversed once. Consider a curve close to a planar curve with turning number $2$, such as the lima\c{c}on of Figure~\ref{fig:planar}(b): its tantrix is close to a great circle traversed twice. Near a round point, the tantrix is close to a great circle traversed once. So if the loop slides off and the curve shrinks to a round point, $\kappa$ must vanish somewhere along the way.} This heuristic picture suggests that Type~II singularities should be non-generic for space curves. Twisted curves give a test of this picture (\S\ref{sec:twistedbg}).

However, unlike the planar case, one should not expect every embedded space curve to shrink to a round point. For example, the flow preserves the symmetries of the initial curve, so a sufficiently symmetric torus knot may instead converge to a multiply covered circle or to an Abresch--Langer curve.

These observations motivate the following two conjectures. Both are folklore and deliberately bold, but give some sense of the expected behavior of curve shortening flow in $\R^{3}$.

\begin{conjecture}\label{conj:typeI}
Any curve that is initially embedded in $\R^{3}$ develops a Type~I singularity.
\end{conjecture}

\begin{conjecture}\label{conj:generic}
The set of smooth closed curves in $\R^{3}$ whose flow converges to a round point is open and dense in the $C^{k}$ topology, for every $k\ge2$.
\end{conjecture}

Both conjectures seem difficult, and are likely to require new techniques for curvature flows in higher codimension. A more modest goal is to find conditions on the initial curve that control its behavior before the singular time; Theorem~\ref{thm:main} is a result of this kind.

\subsubsection{Twisted curves}\label{sec:twistedbg}
In~\cite{K12} we showed that a closed flow that is twisted on a final time interval $[t_0,\omega)$, that is, whose torsion is positive after its last inflection, must develop a Type~II singularity. In~\cite{K23} we introduced the curvature--torsion entropy $\int\kappa\log(\tau/\kappa^{2})\ds$ and showed that at a twisted singularity $\tau/\kappa^{2}$ must blow up along a sequence of points. In this paper we sharpen the analysis of~\cite{K23} to show that a twisted curve forms an inflection and untwists before its singular time (Theorem~\ref{thm:main}). This is consistent with the picture above, in which Type~II singularities are non-generic and shows that the hypothesis of ~\cite{K12} are never satisfied.

\subsection{Overview of the proof}\label{sec:strategy}

\subsubsection{An intrinsic point of view.}
 Since the avoidance principle fails in three-dimensional space, we have little control over the extrinsic geometry of the curve. Therefore, one guiding principle for this paper is to treat curve shortening flow as if it were an intrinsic geometric flow. In particular, all cutoff functions and localized estimates use distance along the curve.

\subsubsection{Curvature--torsion entropy}

The main functional in the proof is the curvature--torsion entropy 
\[ E=\int\kappa\log u\ds \]
where $u=\tau/\kappa^{2}$. It was introduced in~\cite{K23}, motivated by other entropy-type quantities in geometric flows, such as Huisken's monotonicity formula for mean curvature flow~\cite{Hu90}, Perelman's entropy for Ricci flow~\cite{Pe} and Hamilton's entropy $\int R\log R\,dA$ for the Ricci flow on surfaces~\cite{Ham88}.

Along the flow of a twisted curve, $E(t)\ge E(0)+\cD(t)-\II(t)$ (Lemma~\ref{lem:entropy}), where
\[
\cD(t)=\int_0^{t}\!\!\int\kappa(\partial_s\log\tau)^{2}\ds\,dr,\qquad\II(t)=\int_0^{t}\!\!\int\kappa\tau^{2}(\log u-2)^{+}\ds\,dr.
\]
We call these two quantities the \emph{Dirichlet term} and the \emph{weighted dissipation}, respectively. The weighted dissipation is the curvature dissipation $\kappa\tau^{2}$, weighted by $(\log u-2)^{+}$. It collects the only part of $E'$ that can be negative, which comes from where $u>e^{2}$. The total dissipation is the total curvature lost along the flow, so it is at most the initial total curvature $K_0$.

\subsubsection{Analysis of the entropy}

To prove Theorem~\ref{thm:main}, we suppose that the flow stays twisted up to its singular time $\omega$. This suffices: as long as $\kappa>0$, the torsion satisfies a linear parabolic equation, so its minimum stays positive, and twistedness can only be lost at an inflection (Lemma~\ref{lem:tau}). We let $\bar M_t$ be the largest value of $\kappa^{2}$ up to time $t$ (the maximal \emph{squared} curvature) and consider \emph{record times}: times $t$ at which $M_t=\bar M_t$. Record times exist arbitrarily close to $\omega$. The proof has three steps, which we outline here. 

\begin{enumerate}
\item \emph{Entropy drop.} The first part of the argument is to show that the curvature--torsion entropy must decrease rapidly at the record times. More precisely, for a record time $t$,  \[ E(t)\le-\frac1{336}\log\bar M_t+C. \]
Combined with $E(t)\ge E(0)+\cD(t)-\II(t)$, this gives \[\II(t)-\cD(t)\ge\frac1{336}\log\bar M_t-C, \]
where $C$ depends on the initial curve.
\item \emph{Reduction to super-flat points.} We then show that $\II$ can satisfy the previous inequality only if \emph{super-flat} points emerge. A super-flat point is a point where the curvature is below $\theta:=\bar M^{-N}$ (up to a factor $8$ in $\bar M$; Definition~\ref{def:superflat}), for an exponent $N$ chosen at the very end of the proof.
\item \emph{Dirichlet dominance at super-flat points.} The third step is to study the geometry of these super-flat points and show that their contribution to $\II$ is at most $\cD$ plus an error $o(\log\bar M)$ (\S\S\ref{sec:tour}--\ref{sec:accounting}; outlined in \S\ref{sec:step3}). Combined with Step~2, this gives $\II-\cD\le o(\log\bar M)$, which contradicts Step~1.
\end{enumerate}
Most of the estimates compare powers of $\bar M$. A quantity is \emph{polynomially small} if it is at least a fixed power $\bar M^{-A}$, and \emph{polynomially large} if it is at most $\bar M^{A}$, where $A$ does not depend on $N$ (see \S\ref{sec:conventions} for the precise convention).

\subsubsection{Complex curvature}

One of the key ideas in Step 3 is to combine curvature and torsion into a single complex-valued function. In a Bishop frame, we write the curvature vector as a complex function $\psi$; where $\kappa>0$, $\psi=\kappa e^{i\int\tau\,ds}$ (\S\ref{sec:complexprelim}).
This function was originally considered by Hasimoto~\cite{Ha}, who introduced it for the binormal (vortex filament) flow, where it turns the flow into the cubic nonlinear Schr\"odinger equation (see also McDonald~\cite{McD}, who studies planar curve shortening flow through the Schwarz function of the curve).

\subsubsection{Quantitative analyticity}\label{sec:analyticintro}
It is classical that curve shortening flow of a closed curve is real-analytic in space and time~\cite{An90}. The complex methods of Step~3 need a quantitative form. Informally, Theorem~\ref{thm:AN} says the following.
\begin{theorem}[Quantitative analyticity, informal version of Theorem~\ref{thm:AN}]
  Let a closed curve shortening flow in $\R^{3}$ satisfy $\kappa^{2}\le M$ on a time interval of length $3/M$. Near any point, and any time in the middle of that interval, the curvature $\psi$, written in arclength and in a Bishop frame, extends holomorphically to a polydisc in complex space--time of radius $c_0M^{-1/2}$ in space and $c_0M^{-1}$ in time, and is bounded there by $C_0M^{1/2}$. The constants $c_0$ and $C_0$ are universal; in particular, they do not depend on the length of the curve.
\end{theorem}

The independence of the length matters, because Step~3 works on scales far smaller than the curve. We prove it in Appendix~\ref{sec:analytic} by Kotschwar's method of factorial Bernstein estimates, which he introduced to prove time-analyticity of Ricci flow~\cite{Ko}\footnote{In his paper, Kotschwar remarks that his technique can be applied to mean curvature flow, so he was aware of this result. In order to formalize our results, it was necessary to carry out the details, which is why we include them in the paper.}. The core is a mixed estimate (Theorem~\ref{thm:mixed}): if $|k|^{2}\le M$ at a time $t_0$, then on a time interval of length $c_B/M$ every mixed derivative of the curvature vector satisfies
\[
|\nabla_t^{b}\nabla^{a}k|\le\sqrt{2M}\;a!\,b!\;16^{a}\,4096^{b}\,(t-t_0)^{-a/2-b}.
\]
For curves the argument is simpler than for Ricci flow, because the time derivative and the derivative along the curve commute up to a term of order zero.

\subsubsection{The analysis of super-flat points} \label{sec:step3}

After Steps~1 and~2, what remains is to show that, along record times, the weighted dissipation coming from super-flat points is at most the Dirichlet term, up to $o(\log\bar M)$. Given the complexity of this argument, we first carry it out for simplified models to communicate the main ideas and then prove the corresponding results for the flow (\S\ref{sec:models2flow}).

\begin{figure}[tbp]
\centering
\begin{tikzpicture}[x=1cm,y=1cm,every node/.style={font=\small},
  box/.style={draw,rounded corners,align=center,inner sep=4pt},
  q/.style={draw,align=center,inner sep=4pt}]
\node[box] (p) at (0,0) {a super-flat point};
\node[q] (q1) at (0,-1.3) {is the slope $|\psi_s|$ small?};
\node[box,fill=blue!6] (c1) at (5.2,-1.3) {non-degenerate near-miss:\\ $\cD$ dominates $\II$ (\S\ref{sec:tour})};
\node[q] (q2) at (0,-2.8) {is some $\psi^{(k)}$, $2\le k\le J$,\\ not small?};
\node[box,fill=red!6] (c2) at (5.2,-2.8) {degenerate near-miss: forms an\\ inflection soon after (\S\ref{sec:clusters})};
\node[box,fill=gray!10] (c3) at (0,-4.3) {flat stretch: rescale (\S\ref{sec:zoom})};
\draw[->] (p)--(q1);
\draw[->] (q1)--node[above]{\scriptsize no} (c1);
\draw[->] (q1)--node[right]{\scriptsize yes} (q2);
\draw[->] (q2)--node[above]{\scriptsize yes} (c2);
\draw[->] (q2)--node[right]{\scriptsize no} (c3);
\draw[->] (c3.west) -- ++(-1.2,0) |- node[pos=0.25,left,align=right]{\scriptsize start again\\[-2pt]\scriptsize at a smaller\\[-2pt]\scriptsize scale} (p.west);
\end{tikzpicture}
\caption{The three cases at a super-flat point, according to the first derivative of $\psi$ that is not small; here $J=3$. Only the first case needs the Dirichlet term.}\label{fig:cases}
\end{figure}
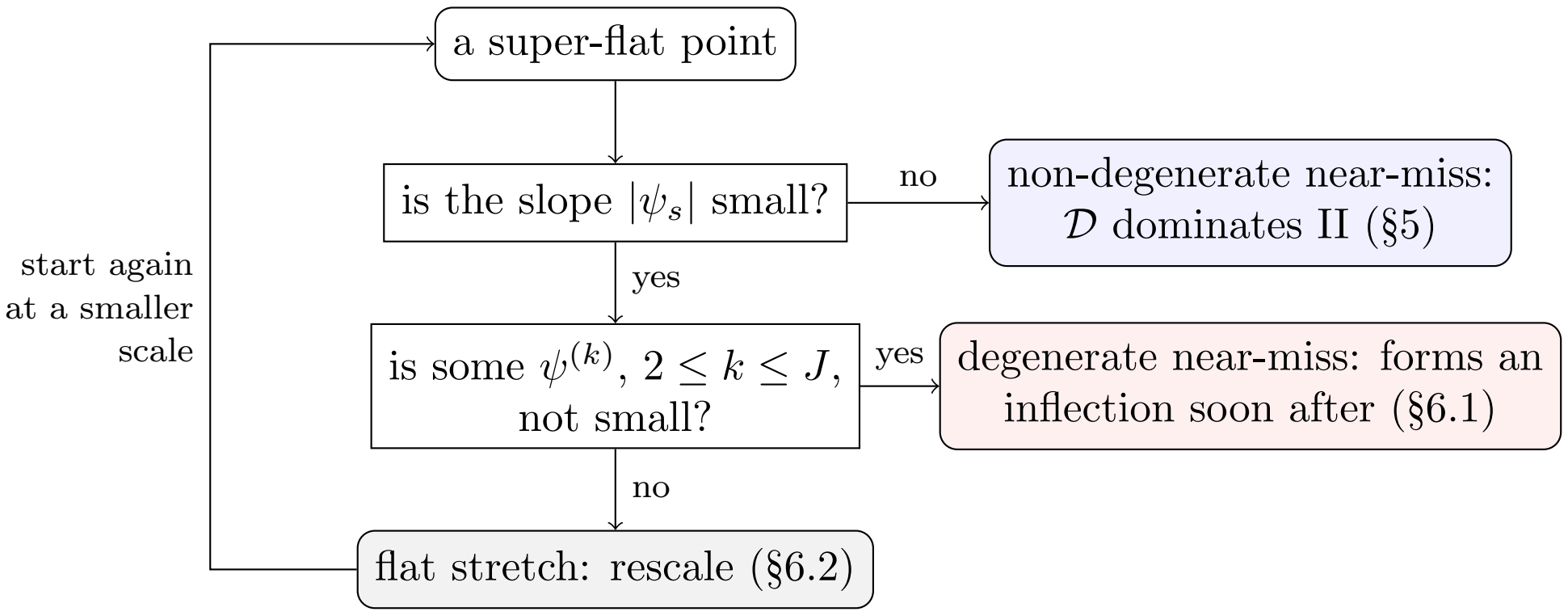

Near a super-flat point the curve almost has an inflection, which is a real zero of $\psi$. A point where $\kappa=|\psi|$ is tiny, but some derivative of $\psi$ is not, corresponds instead to complex zeros of $\psi$ just off the real axis. By Taylor's theorem and Rouch\'e's theorem, the number of these zeros is the order of the first derivative of $\psi$ that is not small, where ``small'' means below a fixed negative power of $\bar M$. This gives three cases (Figure~\ref{fig:cases}), each of which is handled differently.

\emph{A model for non-degenerate near-misses.}
Section~\ref{sec:tour} considers the simplest case, which is when the slope $b=|\psi_s|$ is not too small. In this case, the super-flat point lies within a short distance of a local minimum of $\kappa$ (Theorem~\ref{thm:windows}(a)). We call such a minimum a \emph{near-miss}, and its value $d = |\psi|$ the \emph{gap}. After a constant rotation of the frame, \[\psi\approx bs-id \] near the minimum. So $\psi$ has a single zero in the complexified arclength variable, at $s=id/b$, a distance $d/b$ above the real axis. 
In this case, the torsion is the Lorentzian
\[
\tau \approx \frac{bd}{b^{2}s^{2}+d^{2}},
\]
so the twist is concentrated on a \emph{core} $|s|\lesssim d/b$, where $u=\tau/\kappa^{2}\approx b/d^{3}$. At each time the core dissipates \[\int\kappa\tau^{2}\ds\approx2b \] at weight $\log u\approx3\log\frac1d$. So, at one time, its weighted dissipation is about 
\begin{equation} \II \approx 6b\log\frac1d . \label{eq:modelII} \end{equation}  Outside the core, 
\[ \partial_s\log\tau\approx-2/s \textrm{ and } \kappa\approx b|s|, \] so the Dirichlet density is $\kappa(\partial_s\log\tau)^{2}\approx4b/|s|$. Considering the region $d/b\le|s|\le\rho$, we have that
 \begin{equation} \cD \gtrsim 8b\log\frac{b\rho}d. \label{eq:modelD}  \end{equation} 
(In this model, $\II$ and $\cD$ denote the spatial integrals at one time, that is, rates per unit time.)
 
 When $b$ is not too small, we can compare~\eqref{eq:modelII} and~\eqref{eq:modelD} to see that the Dirichlet term dominates the weighted dissipation as soon as $\rho\gtrsim d^{1/4}$ (\S\ref{sec:modelsetup}). In the flow, there are some additional errors of order $b\log\bar M$, which make up the \emph{allowed loss} of \S\ref{sec:nmarcs}.

\emph{``All models are wrong, but some are useful.''}\footnote{George E.~P. Box.} This simple model may not be an accurate picture of a near-miss, so we must also handle the ways in which it can fail. The first way the model can fail is if the twist increases steeply away from the core. In this case, the torsion remains large, so its Dirichlet energy around the near-miss may be much smaller. A time at which $\II$ exceeds $\cD$ by more than an allowed loss is a \emph{deficit}.  

In the case of a deficit, the heat flow either causes the gap to vanish, which would be an inflection, or makes it double within a short time (\S\ref{sec:opening}). We then use the holomorphy in time to show that this cannot happen too frequently. The zero of $\psi$ is simple, so it moves holomorphically as time varies in a complex disc, and the squared gap is a holomorphic function of time. Jensen's formula bounds how often a holomorphic function can rapidly increase. So the deficit times have measure at most a polynomially large factor times $\theta^{1/2}=\bar M^{-N/2}$ (\S\ref{sec:rare}).

\emph{Degenerate near-misses: a cluster of zeros.} The second way that the model could fail is if the slope is very small. If this is the case but some higher derivative $\psi^{(k)}$, $2\le k\le J$, is not, then $\psi$ has a cluster of $k$ zeros near the point (\S\ref{sec:clusters}; we take $J=3$ throughout). While the flow is twisted, all of them lie above the real axis and to leading order the torsion is a sum of Lorentzians, one for each zero. The zeros move like interacting particles, as for the heat equation~\cite{dB,CSV,RT}. To leading order $\psi$ is a heat polynomial, whose zeros are spread out horizontally at earlier times and vertically at later times. So within a short time one of them crosses the real axis, and an inflection emerges (\S\ref{sec:clusters}, Theorem~\ref{thm:finite}). A twisted flow therefore has no degenerate near-misses.

\emph{Flat stretches: zooming in.}
The final way that the model could fail is for all the derivatives of $\psi$ up to order $J$ to be small. In this case, $\psi$ is small on a whole disc and we cannot use Taylor's theorem to control the locations of its zeros. To handle this possibility, we rescale. Dividing $\psi$ by its local amplitude, and stretching arclength by the local length scale, gives a function that solves an almost exact complex heat equation, and the first two cases apply to it at the smaller scale (\S\ref{sec:zoom}). Repeating this assigns to each super-flat point its \emph{own level}, the scale at which it stops being flat. Each zoom makes errors cheaper by a factor of about $\bar M^{-1}$ (\S\ref{sec:zoom}).

\emph{Three kinds of negligible error.} Each of these local arguments leaves error terms, and each error term is negligible for one of three reasons.
\begin{itemize}
\item \emph{Absorbed.} An error at most $C\log\bar M$ times the curvature dissipation in the core of a near-miss. The cores of distinct near-misses are disjoint, and near-misses with super-flat gaps occur only at late times, when little dissipation is left (\S\ref{sec:setting}). So the total is $O(\Theta\log\bar M)$ with $\Theta\to0$, which is $o(\log\bar M)$ (\S\ref{sec:modelgives}).
\item \emph{Rare.} An error that occurs only at deficit times. Their measure is at most a polynomially large factor times $\bar M^{-N/2}$, and $N$ is chosen last, so this is negligible (\S\ref{sec:rare}).
\item \emph{Deep.} An error at the $n$-th level of the zoom. Since each level is cheaper than the one before by a factor of about $\bar M^{-1}$, anything that costs a fixed power of $\bar M$ per window becomes negligible after a fixed number of levels (\S\ref{sec:zoom}).
\end{itemize}

\subsubsection{From models to the flow}\label{sec:models2flow}

Transferring these arguments to the flow requires additional machinery and considerably more notation. Near any point, we rescale $\psi$ to a \emph{normalized window}, in which it solves the heat equation up to small nonlinear terms. In the flow the model $\psi\approx bs-id$ is accurate only up to a \emph{horizon}, slightly shorter than the time $d^{1/2}$ of the model, and every model statement holds only up to errors. Section~\ref{sec:windows} collects the flow versions of the model results, with their errors, in a single \emph{Window Theorem}, proved in Appendix~\ref{app:windows}. Section~\ref{sec:descent} constructs the windows at every level of the zoom.

\emph{Accounting.} The models treat one near-miss at a time. Section~\ref{sec:accounting} adds up the local estimates over the whole curve, over time and over all levels, and proves the bound $\II-\cD\le o(\log\bar M)$ of Step~3. Two things need care. The bookkeeping must charge each super-flat point exactly once, and use each piece of the Dirichlet term at most once. Every super-flat point is either charged to a nearby near-miss, at that near-miss's own level, or is a \emph{leftover point}, charged at its own level. And every error term must be shown to be absorbed, rare or deep in the flow, not only in the models. For the leftover points this is a separate argument: they occur only at deep levels.

\subsection{Use of AI}\label{sec:ai}

This project started as an experiment in creating AI-generated mathematics. The paper was produced using AI over the course of about six months (primarily using Claude Opus 5.5). I posed the problem and proposed several ideas the final argument uses (e.g., considering the curvature--torsion entropy as a Lyapunov functional and keeping the Dirichlet term $\cD$ in its evolution). I also suggested a number of refinements and provided guidance for the model. However, the proof strategy itself, including the reduction to super-flat points and the analysis of near-misses, was found by the model largely autonomously.

 The final proof is not something I could have produced independently. In hindsight, the arguments in Sections \ref{sec:closing} and \ref{sec:superflat} use standard tools, but still require a considerable level of technical finesse. I had tried (and failed) to find such arguments previously, but there are a number of people who could have done so. 
 
 On the other hand, the results in Sections \ref{sec:tour}--\ref{sec:accounting} are more creative and novel in my opinion. Underpinning the considerable technicality is an elegant idea, which is to extend the curvature to a complex function and use results from complex analysis to control the flow. I can now see the foreshadowings for this in the literature (Hasimoto's complex curvature~\cite{Ha}, analyticity of the flow~\cite{An90,Ko}), but certainly would not have thought of it myself, to say nothing of the technical execution required to implement it. 
 
Despite its success in proving the result, AI proved much less capable of creating a readable paper. The model and I rewrote the document numerous times and I edited extensively to improve the clarity of the argument. Additionally, since AI models are trained on a large corpus of existing mathematics, it is difficult to understand how they are reasoning or to identify the mathematical references they are drawing from. For this reason, I repeatedly prompted the model to perform literature searches for its ideas and took an expansive approach to citing relevant work.\footnote{Essentially, I added a citation to anything the model identified as relevant (after ensuring that the reference was valid).} 

\subsection{Formal verification}\label{sec:lean}

The argument has been formalized in the Lean~4 proof assistant~\cite{dMU}, using the Mathlib library~\cite{mathlib}. The formalization proves that a closed curve shortening flow cannot stay twisted up to its singular time, which is the statement to which \S\ref{sec:proof} reduces Theorem~\ref{thm:main}; the minimum principle behind Lemma~\ref{lem:tau} is formalized separately, for an abstract linear parabolic equation, but is not connected to the flow. The formalization's hypotheses are standard properties of a smooth closed curve shortening flow, packaged as two Lean structures. The first, \texttt{OmegaFlow}, describes the speed, curvature, torsion and unit tangent of the flow in a material coordinate, with $\kappa>0$ and $\tau>0$ on $[0,\omega)$; their evolution equations~\eqref{F1}--\eqref{F2} and the evolution of $\partial_s\kappa$; the relation between the unit tangent and the curvature; the assumption that the curve is closed; and the blow-up of the curvature at $\omega$. The second, \texttt{SmoothRealisation}, says that on each compact time interval in $[0,\omega)$ these are the quantities of a smooth closed curve shortening flow in $\R^{3}$.\footnote{Formalizing the basic properties of curve shortening flow requires formalizing the standard regularity theory of parabolic equations. Given that there are no serious doubts about these, we decided to take them as hypotheses in Lean.} Everything else used in the proof is machine-checked, including the interior estimate on arcs (Proposition~\ref{prop:arc}), quantitative analyticity (Theorem~\ref{thm:AN}, through Theorem~\ref{thm:mixed}) and the estimates of Appendix~\ref{app:nagumo} (Lemma~\ref{lem:comb}, for all $l$, and Theorem~\ref{thm:nagumo}).
In a few places the formalization uses numerical constants different from those in the paper; for instance, it proves Theorem~\ref{thm:mixed} with a larger constant in the differential inequality of its proof, and shows only that a suitable $c_B$ exists. The formalization was written against an earlier version of this paper with the same mathematical content.

The formalization is publicly available~\cite{KLean}. Its main theorem, \texttt{Untwisting.\allowbreak false\_of\_\allowbreak smoothRealisation}, says that no \texttt{OmegaFlow} satisfies \texttt{SmoothRealisation}: no closed curve shortening flow stays twisted up to its singular time. The repository's documentation states both structures field by field. It also matches the results of this paper, by label and by their numbers in this version, to the corresponding Lean declarations and files, and lists every place where the formalization differs from the paper. The repository pins its versions of Lean and Mathlib, and gives instructions for building the project. On every change, an automated build checks the whole project and confirms that the main theorem depends only on the standard axioms \texttt{propext}, \texttt{Classical.choice} and \texttt{Quot.sound}.

\section{Preliminaries}\label{sec:prelim}

This section describes fundamental properties of curve shortening flow. Subsection \S\ref{sec:conventions} establishes notation and two conventions that are used throughout the paper. Subsections~\ref{sec:evolve}--\ref{sec:growth} provide standard calculations (tagged (F1)--(F7)) for how length, curvature and torsion evolve; Lemma~\ref{lem:tau} shows that twistedness can only be lost at an inflection. The remaining subsections introduce the complex curvature, the curvature--torsion entropy, and the tantrix.

\subsection{Notation and conventions}\label{sec:conventions}

Table~\ref{tab:quantities} lists the main quantities.

\begin{table}[tbp]\small
\centering
\renewcommand{\arraystretch}{1.15}
\begin{tabular}{>{\raggedright\arraybackslash}p{0.24\textwidth}>{\raggedright\arraybackslash}p{0.66\textwidth}}
\toprule
quantity & meaning\\\midrule
$\kappa,\ \tau$ & curvature and torsion (in a Frenet frame)\\
$K=\int\kappa\ds$ & total curvature; $K(t)$ at time $t$, with $K_0=K(0)$; $K(S)$ on a set $S\subset\gamma_t$; also the length of the tantrix $T$ on $\mathbb{S}^{2}$\\
$K_\omega$ & $\lim_{t\to\omega}K(t)$\\
$L$ & the length of $\gamma_t$, with $L_0=L(0)$\\
$v=\tau/\kappa$ & the geodesic curvature of the tantrix\\
$u=\tau/\kappa^{2}$ & the quantity in the curvature--torsion entropy (a length)\\
$\psi$ & the curvature vector in a parallel normal frame (the \emph{complex curvature}); $\psi=\kappa e^{i\vartheta}$ with $\vartheta_s=\tau$ where $\kappa>0$\\
$\zeta=\kappa^{2}\tau=\operatorname{Im}(\bar\psi\psi_s)$ & the \emph{twist density}; near a near-miss, its graph is the \emph{twist profile}\\
$\kappa\tau^{2}\ds\,dt$ & the \emph{curvature dissipation}: the measure whose total mass is the total curvature lost\\
$\Theta(r)$ & the total curvature still to be lost after time $r$: $K(r)-K_\omega$\\
$E=\int\kappa\log u\ds$ & the curvature--torsion entropy~\cite{K23}\\
$\cD$, $\II$ & the Dirichlet term, and the curvature dissipation weighted by $(\log u-2)^{+}$\\
$M_t$ & the maximum squared curvature at time $t$: $\max\kappa^{2}(\cdot,t)$\\
$\bar M_t$ & the maximum squared curvature up to time $t$: $\max_{r\le t}M_r$\\
$A$ & $\partial_s\log\kappa$ \\
$B$ & $\partial_s\log\tau$ \\
\bottomrule
\end{tabular}
\caption{The main quantities. }\label{tab:quantities}
\end{table}

We parametrize the flow as $\gamma: \mathbb{S}^{1} \times [0,\omega) \to \mathbb{R}^3$ and refer to the points $x\in \mathbb{S}^{1}$ as \emph{material points}. Here and below, $\partial_t$ always denotes the time derivative at a fixed material point.

Throughout, $C$ and $c$ denote positive constants that may change from line to line. The exponents of $\bar M$ ($P_j$, $N$, and so on) matter only from \S\ref{sec:windows} on (including Appendices~\ref{app:windows} and~\ref{app:levels}). The order in which they are chosen is explained in \S\ref{sec:proof} and recorded in Table~\ref{tab:constants} (Appendix~\ref{app:levels}).

\subsubsection{Polynomially large and small} A quantity $X$ is \emph{polynomially large} if $X\le C\bar M^{A}$, and \emph{polynomially small} if $X\ge c\bar M^{-A}$, where the exponent $A$ may depend on the exponents fixed earlier but \emph{not} on any later one. Note that ``polynomially small'' is a \emph{lower} bound: such a quantity may be small, but not smaller than a fixed power of $\bar M$.

The crucial exponent in the proof is the super-flat exponent $N$ of Step~2 (\S\ref{sec:strategy}), which is chosen last. Since no other exponent depends on it, $\bar M^{-N}$ can be taken to be smaller than every polynomially small quantity. From \S\ref{sec:windows} on, including Appendices~\ref{app:windows} and~\ref{app:levels}, the same terms are used with the parameter $\Gamma$ in place of $\bar M$. When the results are applied, $\Gamma=8\bar M_{t_*}$ for a record time $t_*$ (\S\ref{sec:setting}), so the two conventions agree.

\subsection{Basic evolution equations}\label{sec:evolve}

The flow shrinks an arclength element at the rate $\kappa^{2}$, so derivatives in time and in arclength do not commute:
\begin{equation}\label{F1}\tag{F1}
\partial_t(\ds)=-\kappa^{2}\ds,\qquad[\partial_t,\partial_s]=\kappa^{2}\partial_s .
\end{equation}
Where $\kappa>0$, the curvature and the torsion evolve by the following equations~\cite{Al}:
\begin{equation}\label{F2}\tag{F2}
\partial_t\kappa=\partial_s^{2}\kappa+\kappa^{3}-\kappa\tau^{2},\qquad
\partial_t\tau=\partial_s^{2}\tau+2A\,\partial_s\tau+\cV\tau,\quad\cV=2\kappa^{2}+2\partial_sA .
\end{equation}
The torsion equation is linear in $\tau$, but its coefficients $A=\partial_s\log\kappa$ and $\cV$ are singular where $\kappa=0$.

\begin{lemma}[Torsion stays positive while $\kappa>0$]\label{lem:tau}
Let $\gamma_t$ be a closed curve shortening flow on $[0,T]$ with $\kappa>0$ on $\mathbb{S}^{1}\times[0,T]$ and $\tau(\cdot,0)>0$. Then $\tau>0$ on $\mathbb{S}^{1}\times[0,T]$. Consequently, if a flow that is twisted at time $0$ stops being twisted before $\omega$, then at $T_{\rm tw}:=\sup\{t:\gamma\text{ is twisted on }[0,t]\}<\omega$ the curve has an inflection: $\kappa(x,T_{\rm tw})=0$ for some $x$.
\end{lemma}

\begin{proof}
The $\tau$-equation of \eqref{F2} is linear in $\tau$, and $\cV\ge-C$ on $\mathbb{S}^{1}\times[0,T]$, since $\kappa$ is bounded below there. At a spatial minimum, $\partial_t\tau_{\min}\ge\cV\tau_{\min}\ge-C\tau_{\min}$, by the maximum principle~\cite{PW}. Hence $\tau_{\min}(t)\ge\tau_{\min}(0)e^{-Ct}>0$ (compare~\cite[\S3]{K12}).

The second statement follows from the first, since twistedness is an open condition.
\end{proof}

\emph{Curvature dissipation.} By~\eqref{F1}--\eqref{F2},
\begin{equation}\label{eq:kappads}
\partial_t(\kappa\ds)=(\partial_s^{2}\kappa-\kappa\tau^{2})\ds,
\end{equation}
so
\[
K'(t)=-\int\kappa\tau^{2}\ds,\qquad\int_{r_1}^{r_2}\!\!\int\kappa\tau^{2}\ds\,dt=K(r_1)-K(r_2).
\]
We call $\kappa\tau^{2}\ds\,dt$ the \emph{curvature dissipation}, or simply the \emph{dissipation}. The dissipation after time $r$ is
\[
\Theta(r):=K(r)-K_\omega\le K_0,
\]
and $\Theta(r)\to0$ as $r\to\omega$.

\subsection{Arcs along the curve}\label{sec:arcsprelim}

For material points $x,y$, let $\dist_t(x,y)$ be the length of the shorter arc of $\gamma_t$ between them. Since lengths shrink,
\begin{equation}\label{F3}\tag{F3}
\dist_r(x,y)\ge\dist_t(x,y)\qquad\text{for }r\le t .
\end{equation}
For a material point $q$, let $s_q(\cdot,t)$ be the signed arclength from $q$ on $\gamma_t$. Let 
\[ I_t(q,\rho)=\{|s_q|<\rho\} \]
be the arc of radius $\rho$ about $q$ (which is well defined when $2\rho<L(t)$). By~\eqref{F3}, an arc of a fixed radius contains at least the same material points at later times: $I_r(q,\rho)\subset I_t(q,\rho)$ for $r\le t$. More precisely, at a fixed material point $x$,
\begin{equation}\label{F4}\tag{F4}
\partial_ts_q(x,t)=-\Delta,\qquad \Delta=\int_q^{x}\kappa^{2}\ds,
\end{equation}
with $\Delta$ signed like $s_q$.

By Fenchel's theorem~\cite{Fe},
\begin{equation}\label{F5}\tag{F5}
K\ge2\pi,\qquad L(t)\ge2\pi/\sqrt{M_t}.
\end{equation}

\subsection{Curvature growth and record times}\label{sec:growth}

The curvature cannot grow too fast. This is a standard argument (see, for example,~\cite{Al} or~\cite{Ma}; the maximum principle is as in~\cite{PW}).

Write $k=\kappa N=\gamma_{ss}$ for the curvature vector and $\nabla$ for the normal connection along $\gamma$. Then
\begin{align}
|\nabla k|^{2}&=(\partial_s\kappa)^{2}+\kappa^{2}\tau^{2},\label{F6}\tag{F6}\\
|\nabla^{2}k|^{2}&=(\partial_s^{2}\kappa-\kappa\tau^{2})^{2}+(2\tau\partial_s\kappa+\kappa\partial_s\tau)^{2},\notag\\
(\partial_t-\partial_s^{2})\kappa^{2}&=-2|\nabla k|^{2}+2\kappa^{4},\notag\\
(\partial_t-\partial_s^{2})|\nabla k|^{2}&=-2|\nabla^{2}k|^{2}+8\kappa^{2}(\partial_s\kappa)^{2}+6\kappa^{4}\tau^{2},\notag\\
|\partial_s|\nabla k|^{2}|&\le2|\nabla k||\nabla^{2}k|.\notag
\end{align}
These identities stay valid where $\kappa=0$. At a spatial maximum of $\kappa^{2}$, the equation for $\kappa^{2}$ gives $\partial_t\kappa^{2}\le2\kappa^{4}$. So $M'\le2M^{2}$ in the barrier sense, which gives
\begin{equation}\label{eq:growthbound}
M_t\le\frac{M_{t'}}{1-2M_{t'}(t-t')}\quad(t\ge t'),\qquad\text{and in particular}\qquad\omega-t\ge\frac1{2M_t}.
\end{equation}

Figure~\ref{fig:untwist} shows that $M_t$ need not be monotone and the curvature at a given time does not control the curvature earlier. Therefore, we use \emph{record times}: times $t$ with $M_t=\bar M_t$. For each integer $j>M_0$, the time
\begin{equation}\label{F7}\tag{F7}
 t_j=\inf\{t:M_t\ge j\}
\end{equation}
is a record time with $M_{t_j}=\bar M_{t_j}=j$, by continuity, and $t_j\uparrow\omega$.

\subsection{The complex curvature}\label{sec:complexprelim}

Twistedness and inflections concern curvature and torsion, but these quantities are poorly behaved when the curve is nearly straight. To handle this, we combine curvature and torsion into one smooth complex function: the curvature vector, written in a normal frame that does not twist.

\emph{The Bishop frame.} A normal frame $(e_1,e_2)$ along $\gamma_t$ is \emph{parallel} if moving along the curve does not rotate it about the tangent, that is, $\partial_se_j$ has no normal component. Then $\partial_se_j=-\langle k,e_j\rangle T$, where $k=\partial_s^{2}\gamma$ is the curvature vector. Such a frame is known as a \emph{Bishop frame}~\cite{Bi}; it exists along any smooth curve, even where $\kappa=0$. Furthermore, it is unique up to a rotation by a constant angle at each time. We always take $(T,e_1,e_2)$ positively oriented.

\emph{The complex curvature} is the curvature vector in a Bishop frame,
\[
\psi=\langle k,e_1\rangle+i\langle k,e_2\rangle .
\]
This is smooth in $(s,t)$. Where $\kappa>0$, $\psi=\kappa e^{i\vartheta}$ with $\vartheta$ the angle of $N$ in the frame, and since the frame does not rotate, $\partial_s\vartheta=\tau$.
The plane curve $s\mapsto\psi(s,t)$ is Bishop's \emph{normal development} of $\gamma_t$~\cite{Bi}. It determines the curve up to a rigid motion, and it passes through the origin exactly at the inflections. In terms of $\psi$,
\begin{align*}
\kappa&=|\psi|,\\
\tau&=\partial_s\arg\psi,\\
\zeta&:=\kappa^{2}\tau=\operatorname{Im}(\bar\psi\psi_s),\\
|\psi_s|^{2}&=(\partial_s\kappa)^{2}+\kappa^{2}\tau^{2}=|\nabla k|^{2}.
\end{align*}

\begin{remark} Traveling around a closed curve induces holonomy that rotates the Bishop frame by a fixed angle $\alpha$. Therefore, $\psi(x+L)=e^{i\alpha}\psi(x)$ so $\psi$ is more accurately described as a function on the universal cover. All our uses of $\psi$ are local on an arc, so this causes no difficulty. 
\end{remark}

\begin{lemma}[Intrinsic equation]\label{lem:intrinsic}
For a material coordinate $x$ with $ds=\nu\,dx$, fix a material point $x_0$. For a twisted flow, the phase of $\psi$ can be chosen, at each time, so that
\begin{equation}\label{eq:intrinsic}
\psi_t=\psi_{ss}+|\psi|^{2}\psi+i\varpi\psi,\qquad\partial_s\varpi=\zeta,\qquad\varpi(x_0,t)=0,\qquad\nu_t=-|\psi|^{2}\nu .
\end{equation}
Both sides are smooth functions of $\psi$ and its derivatives, so the equation also holds at isolated zeros of $\psi$. Conversely, if $\psi$ solves~\eqref{eq:intrinsic} with $|\psi|>0$, then $\kappa=|\psi|$ and $\tau=\partial_s\arg\psi$ satisfy~\eqref{F2}.
\end{lemma}

\begin{proof}
The last equation is \eqref{F1}. Write $\psi=\kappa e^{i\vartheta}$ and set
\[
\varpi:=\vartheta_t-2\tau\partial_s\log\kappa-\partial_s\tau .
\]
The real and imaginary parts of $e^{-i\vartheta}(\psi_t-\psi_{ss}-|\psi|^{2}\psi)$ are
\[
\kappa_t-\kappa_{ss}+\kappa\tau^{2}-\kappa^{3}\qquad\text{and}\qquad\kappa\big(\vartheta_t-2\tau\partial_s\log\kappa-\partial_s\tau\big)=\kappa\varpi .
\]
The first vanishes by \eqref{F2}. So $\psi$ solves the first equation of~\eqref{eq:intrinsic}. By \eqref{F1}, $\partial_s\vartheta_t=\partial_t\tau-\kappa^{2}\tau$. Using the $\tau$-equation of \eqref{F2},
\[
\partial_s\varpi=\partial_t\tau-\kappa^{2}\tau-\partial_s\big(2\tau A+\partial_s\tau\big)=\kappa^{2}\tau .
\]
Replacing $\vartheta$ by $\vartheta+\phi(t)$ changes $\varpi$ by $\phi'(t)$. So we can arrange $\varpi(x_0,t)=0$. The converse is the same computation read backward.
\end{proof}

\subsection{The curvature--torsion entropy}\label{sec:entropy}

\begin{lemma}[Entropy]\label{lem:entropy}
On a twisted flow, $E(t)$ satisfies
\[
E'(t)=\int\kappa B^{2}\ds+\int\kappa\tau^{2}(2-\log u)\ds .
\]
Consequently $E(t)\ge E(0)+\cD(t)-\II(t)$, where
\[
\cD(t)=\int_0^{t}\!\!\int\kappa B^{2}\ds\,dr,\qquad\II(t)=\int_0^{t}\!\!\int\kappa\tau^{2}(\log u-2)^{+}\ds\,dr .
\]
\end{lemma}

\begin{proof}
For any smooth $f$, \eqref{F1}, \eqref{F2} and two integrations by parts give
\[
\frac d{dt}\int f\kappa\ds=\int(\partial_tf+\partial_s^{2}f-\tau^{2}f)\kappa\ds .
\]
Take $f=\log u=\log\tau-2\log\kappa$. Using $\partial_s^{2}\tau/\tau=\partial_sB+B^{2}$ and $\partial_s^{2}\kappa/\kappa=\partial_sA+A^{2}$, a direct computation from \eqref{F2} gives
\[
(\partial_tf+\partial_s^{2}f-\tau^{2}f)\kappa=\kappa B^{2}+\kappa\tau^{2}(2-\log u)+\partial_s\big(2\kappa(B-A)\big).
\]
The last term integrates to zero.
\end{proof}

\subsection{The tantrix}\label{sec:tantrix}

The curvature--torsion entropy decomposes into two pieces with separate geometric meanings,
\[
E=\int\kappa\log\frac\tau\kappa\ds-\int\kappa\log\kappa\ds .
\]
 The second part, the \emph{curvature half}, measures how concentrated the curvature is. Up to sign, it is the direct analogue of Hamilton's entropy $\int R\log R\,dA$ for Ricci flow on surfaces~\cite{Ham88}.

\begin{figure}[tbp]
\centering
\begin{tikzpicture}[scale=1.0]
\draw[thick,blue] (-3,0) .. controls (-2,0.8) and (-0.25,1.0) .. (-0.25,0.5) -- (-0.25,-0.8) arc (180:360:0.25) -- (0.25,0.5) .. controls (0.25,1.0) and (2,0.8) .. (3,0);
\node[blue] at (-2.3,0.85) {\scriptsize $v$ small: gently curved};
\draw[<-] (-0.3,-1.0) -- (-1.2,-1.4) node[left,align=right]{\scriptsize near-miss: hairpin of\\[-2pt]\scriptsize radius $\approx d^{2}/b$, turning angle $\pi$};
\begin{scope}[xshift=6.3cm,yshift=-0.2cm]
\draw[thick,red] plot[domain=0:18.85,samples=300] ({0.07*\x+0.22*cos(\x r)-1},{0.22*sin(\x r)});
\node[red,align=center] at (0,-0.9) {\scriptsize a tight coil: $v$ large on much of its length};
\node[red,align=center] at (0,-1.25) {\scriptsize (limited by Proposition~\ref{prop:crossing})};
\end{scope}
\end{tikzpicture}
\caption{Pieces of a tantrix on $\mathbb{S}^{2}$, drawn flat. Left: a twisted curve's tantrix turns gently except at near-misses, where it makes a hairpin. Right: a tantrix that is strongly curved on a lot of its length must coil tightly. The flow allows only a little total curvature of this kind (Proposition~\ref{prop:crossing}).}\label{fig:tantrix}
\end{figure}
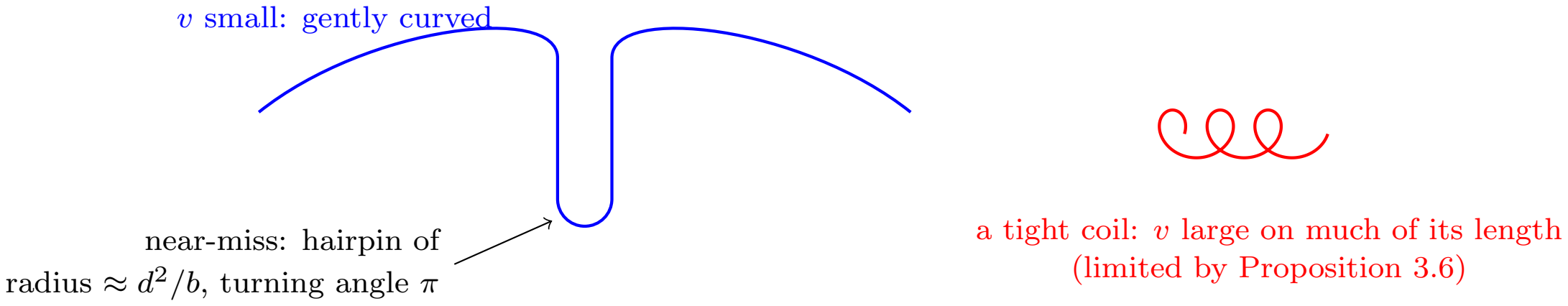

The first part, the \emph{tantrix half}, is scale invariant and can be understood in terms of the tangent indicatrix (or tantrix) of the curve. For a spatial curve $\gamma_t$, the tantrix is the unit tangent $T=\partial_s\gamma$, viewed as a closed curve on the unit sphere $\mathbb{S}^{2}$. Since $|\partial_sT|=\kappa$, its arclength element is $\kappa\ds$. So the total curvature $K(S)$ of a set $S\subset\gamma_t$ is the length of the corresponding piece of the tantrix. By the Frenet equations, the tantrix has \emph{geodesic curvature} $v=\tau/\kappa$, with unit normal $\mathbf b$ in $\mathbb{S}^{2}$. From this perspective:
\begin{enumerate}
\item the curve is twisted exactly when its tantrix is a regular spherical curve with positive geodesic curvature;
\item at a near-miss with gap $d$ and slope $b=|\psi_s|$ the tantrix slows to speed $d$ and makes a sharp U-turn. In the model $\psi=bs-id$ of \S\ref{sec:modelsetup}, the geodesic curvature peaks at $b/d^{2}$, and the tantrix turns through an angle $\pi$ on a length of order $d^{2}/b$. A near-miss is a \emph{hairpin} of radius about $d^{2}/b$ on the sphere (Figure~\ref{fig:tantrix}).
\end{enumerate}

\section{The entropy drop}\label{sec:closing}

In this section, we show that $\II-\cD\ge\frac1{336}\log\bar M-C$ (Lemma~\ref{lem:closing}) at record times. The crux of this argument is showing that the tantrix has large curvature only for a small amount of its total length. To do so, we apply a point picking argument (\S\ref{sec:bumps}) to show that near every point where $\kappa\tau$ is large there is, at a slightly earlier time, an arc carrying a definite amount of total curvature (a \emph{bump}) and that this bump persists to the record time (\S\ref{sec:turning}). 
Next, we apply a counting argument that compares the number of bumps against the total curvature of the set on which the tantrix is strongly curved (\S\ref{sec:crossing}).
After doing so, we show that the curvature half of the entropy is large at record times and dominates the tantrix half (Lemma~\ref{lem:record}).

\subsection{The interior estimate on arcs}\label{sec:arcest}

Many of the results in this section rely on an \emph{interior estimate on arcs}, which is a local form of the Bernstein--Shi estimates. 
  Such results are well known in the literature (see, for example, Shi~\cite{Sh} and Ecker--Huisken~\cite{EH}; the global version we use is Theorem~\ref{thm:IE}). However, the standard version assumes a bound for the curvature on the whole curve whereas we need a local version on arcs of the curve. We postpone the proof to Appendix~\ref{sec:analytic}. 

\begin{proposition}[Interior estimate on arcs]\label{prop:arc}
Let $p$ be a material point, $t_1>0$ and $\Lambda>0$. Assume $t_1\ge\frac18\Lambda^{-2}$, and $L(r)>2\Lambda^{-1}$ for $r\le t_1$. If $\kappa\le\Lambda$ on $I_r(p,\Lambda^{-1})$ for every $r\in[t_1-\frac18\Lambda^{-2},t_1]$, then $|\nabla k|(p,t_1)\le42\Lambda^{2}$. In particular $|\partial_s\kappa|\le42\Lambda^{2}$ and $\kappa\tau\le42\Lambda^{2}$ at $(p,t_1)$. (The length condition can be dropped if arcs are taken on the periodic lift.)
\end{proposition}

\subsection{Point picking: large twist forces a curvature bump}\label{sec:bumps}

The interior estimate says that the curvature in a parabolic neighborhood controls its derivative, and hence $\kappa\tau\le|\nabla k|$. Read in reverse: if $\kappa\tau$ is large at a point, then the curvature cannot stay small, relative to $\sqrt{\kappa\tau}$, on a whole parabolic neighborhood of that point. The goal of this subsection is to upgrade the  statement ``somewhere the curvature is at least of order $\sqrt{\kappa\tau}$'' to ``there is an arc on which the curvature is at least of order $\sqrt{\kappa\tau}$, long enough to carry a definite amount of total curvature''. Such an arc is a \emph{bump}.

\begin{definition}[Bump]\label{def:bump}
Let $\lambda>0$. A \emph{bump of height $\lambda$} at time $r$ is an arc $I_r(q,\rho)$ with $\rho=\frac1{1344\lambda}$ on which $\kappa\ge\frac12\lambda$. Its total curvature is at least $2\rho\cdot\frac12\lambda=\frac1{1344}$, whatever $\lambda$ is.
\end{definition}

Note that the height of a bump is a local scale that can be much smaller than the maximum $\sqrt{M_t}$ of the curvature on the curve.

\begin{lemma}[Bumps]\label{lem:bumps}
Let $Q=\kappa\tau(p,t)>0$ and set $\Lambda=(Q/84)^{1/2}$. Assume $t\ge\Lambda^{-2}$ and $L(t)>8\Lambda^{-1}$. Then there are a time $t_0\in[t-\Lambda^{-2},t]$ and a point $q_0\in I_t(p,4\Lambda^{-1})$ such that
\[
\kappa_0:=\kappa(q_0,t_0)>\Lambda/\sqrt2,
\]
and the arc $I_{t_0}(q_0,\rho_0)$, with $\rho_0=1/(1344\kappa_0)$, is a bump of height $\kappa_0$.
\end{lemma}

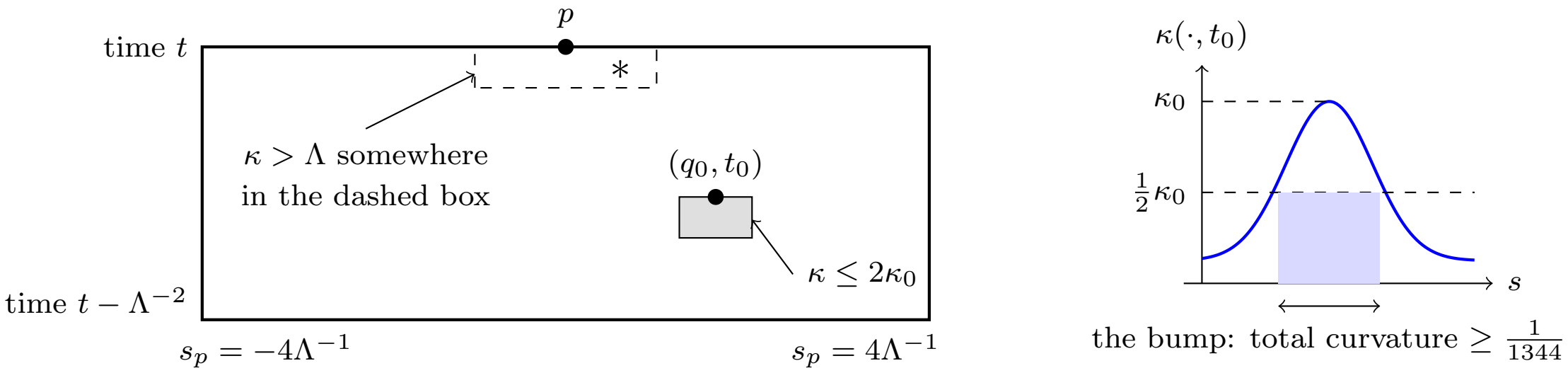
\begin{figure}[tbp]
\centering
\begin{tikzpicture}[scale=0.85]
\draw[thick] (-4,-3) rectangle (4,0);
\node[left] at (-4,0) {\scriptsize time $t$};
\node[left] at (-4,-2.8) {\scriptsize time $t-\Lambda^{-2}$};
\node[below] at (-3.3,-3) {\scriptsize $s_p=-4\Lambda^{-1}$};
\node[below] at (3.3,-3) {\scriptsize $s_p=4\Lambda^{-1}$};
\fill (0,0) circle (2.5pt); \node[above] at (0,0.05) {\scriptsize $p$};
\draw[dashed] (-1,-0.45) rectangle (1,0);
\draw (0.6,-0.25) node {$\ast$};
\draw[<-] (-1,-0.3) -- (-2.2,-0.9) node[below,align=center]{\scriptsize $\kappa>\Lambda$ somewhere\\[-2pt]\scriptsize in the dashed box};
\fill[gray!25] (1.25,-2.1) rectangle (2.05,-1.65); \draw (1.25,-2.1) rectangle (2.05,-1.65);
\fill (1.65,-1.65) circle (2.5pt); \node[above] at (1.65,-1.62) {\scriptsize $(q_0,t_0)$};
\draw[<-] (2.05,-1.9) -- (2.5,-2.5) node[right]{\scriptsize $\kappa\le2\kappa_0$};
\begin{scope}[xshift=8.4cm,yshift=-2.6cm]
\draw[->] (-1.6,0)--(1.8,0) node[right]{\scriptsize $s$};
\draw[->] (-1.4,0)--(-1.4,2.4) node[above]{\scriptsize $\kappa(\cdot,t_0)$};
\draw[thick,blue] plot[domain=-1.4:1.6,samples=100] (\x,{0.25+1.75*exp(-2.2*\x*\x)});
\draw[dashed] (-1.4,2)--(0,2); \node[left] at (-1.4,2) {\scriptsize $\kappa_0$};
\draw[dashed] (-1.4,1)--(1.6,1); \node[left] at (-1.4,1) {\scriptsize $\frac12\kappa_0$};
\fill[blue!15] (-0.56,0) rectangle (0.56,1); \draw[<->] (-0.56,-0.25)--(0.56,-0.25);
\node[below] at (0,-0.25) {\scriptsize the bump: total curvature $\ge\frac1{1344}$};
\end{scope}
\end{tikzpicture}
\caption{The point-picking argument of Lemma~\ref{lem:bumps}. Left: the parabolic box around $(p,t)$ (space horizontally, time vertically). Large $\kappa\tau$ at $p$ forces $\kappa>\Lambda$ somewhere in the dashed box ($\ast$). The point $(q_0,t_0)$ maximizes $\kappa$ times the distance to the boundary of the large box, and the curvature is at most $2\kappa_0$ in the gray box around it. Right: the interior estimate at that scale turns this into a bump of definite total curvature.}\label{fig:pointpick}
\end{figure}

\begin{proof}

We use Proposition~\ref{prop:arc} in reverse, then Hamilton's point picking~\cite{Ham95} (see also Perelman~\cite{Pe}), then Proposition~\ref{prop:arc} forward (Figure~\ref{fig:pointpick}).

Read in reverse, Proposition~\ref{prop:arc} (whose other hypotheses hold since $t\ge\Lambda^{-2}$ and $L(r)\ge L(t)$) gives $r_1\in[t-\frac18\Lambda^{-2},t]$ and $x_1\in I_{r_1}(p,\Lambda^{-1})$ with $\kappa(x_1,r_1)>\Lambda$, since otherwise $Q\le42\Lambda^2=Q/2$.
Let $I=I_t(p,4\Lambda^{-1})$ be a fixed set of material points, and consider times $r\in[t-\Lambda^{-2},t]$. For a material point $x\in\bar I$ let $\delta(x,r)$ be the length, at time $r$, of the arc inside $I$ from $x$ to the nearer end of $I$. Distances shrink in time~\eqref{F3}, so $\delta(x,r)\ge\delta(x,t)$. We define the \emph{parabolic distance to the boundary} of the box $\bar I\times[t-\Lambda^{-2},t]$ as
\[
\mathfrak d(x,r)=\min\Big\{\delta(x,r),\ \sqrt{8\,(r-t+\Lambda^{-2})}\Big\},
\]
which vanishes on the bottom and on the sides of the box. Then, we consider the cut-off curvature
\[ f=\kappa\,\mathfrak d.\]

Note that the point $x_1$ lies in $I_t(p,\Lambda^{-1})$, since arcs about $p$ accumulate material points as time goes on~\eqref{F3}. So  \[ \delta(x_1,r_1)\ge\delta(x_1,t)\ge3\Lambda^{-1}. \] Since $r_1\ge t-\frac18\Lambda^{-2}$, the time term is 
\[ \sqrt{8(r_1-t+\Lambda^{-2})}\ge\sqrt7\,\Lambda^{-1}. \] Hence $f(x_1,r_1)>\Lambda\cdot\sqrt7\,\Lambda^{-1}>2$, so 
$f$ cannot be small on the entire box.

Let $f$ attain its maximum $f_0$ at $(q_0,t_0)$. We write $\kappa_0=\kappa(q_0,t_0)$ and $\mathfrak d_0=\mathfrak d(q_0,t_0)$. Then $\kappa_0\mathfrak d_0=f_0>2$. Since $\mathfrak d_0\le\sqrt8\,\Lambda^{-1}$, this gives $\kappa_0>\Lambda/\sqrt2$. It also gives $\frac1{\kappa_0}<\frac12\mathfrak d_0$, so a direct check using~\eqref{F3} gives $\mathfrak d\ge\frac12\mathfrak d_0$ on the neighborhood below, so $f\le f_0$ yields
\begin{equation}\label{eq:doubling}
\kappa(q,r)\le2\kappa_0\qquad\text{for }q\in I_{t_0}\big(q_0,\tfrac3{8\kappa_0}\big),\ r\in\big[t_0-\tfrac1{128\kappa_0^{2}},t_0\big].
\end{equation}

This is the curvature hypothesis of Proposition~\ref{prop:arc}, but now at the scale $\Lambda'=4\kappa_0$, with time window $[t_0-\frac1{128\kappa_0^{2}},t_0]$ and arcs of radius $\frac1{4\kappa_0}$. Indeed, let $y\in I_{t_0}(q_0,\frac1{8\kappa_0})$. For $r$ in the window,
\[
I_r\big(y,\tfrac1{4\kappa_0}\big)\subset I_{t_0}\big(y,\tfrac1{4\kappa_0}\big)\subset I_{t_0}\big(q_0,\tfrac3{8\kappa_0}\big),
\]
so $\kappa\le2\kappa_0\le\Lambda'$ there by~\eqref{eq:doubling}.

Since $\mathfrak d_0^{2}\le8(t_0-t+\Lambda^{-2})$ and $t\ge\Lambda^{-2}$, we have $t_0\ge\frac18\mathfrak d_0^{2}>\frac1{2\kappa_0^{2}}$, which exceeds $\frac18\Lambda'^{-2}$. And $L(r)\ge L(t)>8\Lambda^{-1}>2\Lambda'^{-1}$, since $\kappa_0>\Lambda/\sqrt2$. So the proposition gives
\[
|\partial_s\kappa|(y,t_0)\le42\Lambda'^{2}=672\kappa_0^{2}\qquad\text{for }y\in I_{t_0}\big(q_0,\tfrac1{8\kappa_0}\big).
\]

Finally, this derivative bound stops $\kappa$ from falling far below $\kappa_0$ close to $q_0$. On the arc $I_{t_0}(q_0,\rho_0)$, with $\rho_0=\frac1{1344\kappa_0}<\frac1{8\kappa_0}$, it gives $\kappa\ge\kappa_0-672\kappa_0^{2}\rho_0=\frac12\kappa_0$. So this arc is a bump of height $\kappa_0$.
\end{proof}

\subsection{Persistence of curvature: the bumps survive}\label{sec:turning}

Lemma~\ref{lem:bumps} gives a bump at a time $t_0$ slightly \emph{earlier} than the time $t$ we care about, and we need its curvature to remain present at time $t$.

\begin{lemma}[Persistence of total curvature]\label{lem:persist}
Let $q$ be a material point and $R>0$, and suppose $2R<L(r)$ for $r\in[r_1,r_2]$. Measure the total curvature near $q$ with the weight $\varphi=1-s_q^{2}/R^{2}$, where $s_q$ is signed arclength from $q$:
\[
\Pi(r)=\int_{I_r(q,R)}\varphi\,\kappa\ds .
\]
Then
\[
\Pi(r_2)\ \ge\ \Pi(r_1)\ -\ \frac2{R^{2}}\int_{r_1}^{r_2}K(r)\,dr\ -\ \Theta_q,
\]
where
\[
\Theta_q=\int_{r_1}^{r_2}\!\!\int_{I_r(q,R)}\kappa\tau^{2}\ds\,dr
\]
is the curvature dissipation inside the window.
\end{lemma}

\begin{proof}
At each time the window $I_r(q,R)$ is an arc whose endpoints are the two points at arclength $\pm R$ from $q$. These move with time, but the integrand $\varphi\kappa$ vanishes there, so the motion of the endpoints contributes nothing to $\Pi'$. Differentiating under the integral sign at fixed material points, and using~\eqref{eq:kappads},
\begin{equation}\label{eq:persist-three}
\Pi'(r)=\underbrace{\int\partial_t\varphi\,\kappa\ds}_{\text{drift}}\ +\ \underbrace{\int\varphi\,\partial_s^{2}\kappa\ds}_{\text{diffusion}}\ -\ \underbrace{\int\varphi\,\kappa\tau^{2}\ds}_{\text{dissipation}},
\end{equation}
all integrals over $I_r(q,R)$.

The drift term is non-negative. Indeed, by~\eqref{F4}, $\partial_ts_q=-\Delta$, where $\Delta=\int_q^{x}\kappa^{2}\ds$ has the sign of $s_q$. So material points move toward $q$, and the weight at a fixed material point can only increase:
\[
\partial_t\varphi=\frac{2s_q\Delta}{R^{2}}\ge0 .
\]
For the diffusion term, with $\ell=s_q$, integrate by parts twice, using $\varphi(\pm R)=0$ and $\varphi''=-2/R^2$:
\[
\int_{-R}^{R}\varphi\,\partial_\ell^{2}\kappa\,d\ell=\frac2R\big(\kappa(R)+\kappa(-R)\big)-\frac2{R^{2}}\int_{-R}^{R}\kappa\,d\ell\ \ge\ -\frac2{R^{2}}\,K(r).
\]
Finally, $0\le\varphi\le1$, so the dissipation term is at most the curvature dissipation in the window. Hence
\[
\Pi'(r)\ \ge\ -\frac2{R^{2}}K(r)-\int_{I_r(q,R)}\kappa\tau^{2}\ds,
\]
and integrating from $r_1$ to $r_2$ gives the lemma.
\end{proof}

Set $R=A_*\Lambda^{-1}$ with $A_*=\sqrt{8064K_0}$, so that the leakage $\frac2{R^{2}}K_0\Lambda^{-2}$ over time $\Lambda^{-2}$ is at most $\frac1{4032}$.

\begin{corollary}[Bumps survive]\label{cor:survive}
Let $\Lambda>0$, and put $R=A_*\Lambda^{-1}$. Suppose that at time $t_0$ there is a bump of height $\lambda>\Lambda/\sqrt2$ centered at a material point $q$ (Definition~\ref{def:bump}). Let $t\in[t_0,t_0+\Lambda^{-2}]$, and suppose $2R<L(r)$ for $r\in[t_0,t]$. Then the weighted total curvature $\Pi$ of Lemma~\ref{lem:persist}, centered at $q$ with radius $R$, satisfies
\[
\Pi(t)\ \ge\ \tfrac1{2017}-\Theta_q,
\]
where $\Theta_q$ is the curvature dissipation inside the window over $[t_0,t]$.
\end{corollary}

\begin{proof}
\emph{At time $t_0$.} The bump is the arc $I_{t_0}(q,\rho)$ with $\rho=\frac1{1344\lambda}<\frac{\sqrt2}{1344\Lambda}\le\frac R{1344}$, because $A_*\ge\sqrt2$ (recall $K_0\ge2\pi$). On this arc the weight $1-s_q^{2}/R^{2}$ is at least $1-1344^{-2}$, and the bump's total curvature is at least $\frac1{1344}$. So $\Pi(t_0)\ge(1-1344^{-2})\frac1{1344}$.

\emph{At time $t$.} By Lemma~\ref{lem:persist} on $[t_0,t]$, with leakage at most $\frac1{4032}$,
\[
\Pi(t)\ \ge\ (1-1344^{-2})\tfrac1{1344}-\tfrac1{4032}-\Theta_q\ \ge\ \tfrac1{2017}-\Theta_q.
\]
\end{proof}

(Small curvature scales, where $2R<L$ fails, are set aside in the proof of Proposition~\ref{prop:crossing}.)

\subsection{The crossing estimate}\label{sec:crossing}

We now bound the total curvature in the region where the tantrix (\S\ref{sec:tantrix}) is strongly curved, that is, where $v=\tau/\kappa$ is large. This forces the tantrix half $\int\kappa\log v$ of the entropy to be small.

For a general spherical curve, no such bound holds. A curve can wind many times around a tiny circle in a tight coil, and be strongly curved along its whole length.

\begin{proposition}[Crossing estimate: a strongly curved tantrix carries little total curvature]\label{prop:crossing}
There is a constant $C_\times$, depending only on $K_0$, such that for every $t\in(0,\omega)$ at which the curve is twisted, and every $V\ge1$,
\[
\int_{\{v\ge V\}}\kappa\log v\ds\ \le\ C_\times\,\frac{(1+\log V)\big(1+\log^{+}(M_ttV)+L_0/\sqrt t\big)}{\sqrt V}.
\]
\end{proposition}

Twistedness at time $t$ is used only so that $v=\tau/\kappa$ is defined everywhere.

\begin{figure}[tbp]
\centering
\begin{tikzpicture}[scale=0.95]
\draw[thick] (-6,0)--(6,0) node[right]{\scriptsize $\gamma_t$};
\foreach \c in {-4,0,4} {
  \fill[gray!20] (\c-1.6,0) rectangle (\c+1.6,1.3);
  \draw[thick,blue] plot[domain=\c-1.6:\c+1.6,samples=60] (\x,{0.1+1.0*exp(-6*(\x-\c-0.3)*(\x-\c-0.3))});
  \fill[red] (\c-0.4,0) circle (2.2pt);
  \draw[<->] (\c-1.6,-0.35)--(\c+1.6,-0.35);
}
\node[below] at (-4,-0.35) {\scriptsize radius $R$ about $q_1$};
\node[below] at (0,-0.35) {\scriptsize about $q_2$};
\node[below] at (4,-0.35) {\scriptsize about $q_3$};
\node[red,above left] at (-4.4,0) {\scriptsize $p_1$};
\node[red,above left] at (-0.4,0) {\scriptsize $p_2$};
\node[red,above left] at (3.6,0) {\scriptsize $p_3$};
\end{tikzpicture}
\caption{The counting in Proposition~\ref{prop:crossing}. Well-separated points $p_i$ of the strongly curved set $S$ (red) each have a bump (blue) nearby, found slightly earlier and still present at time $t$. The bumps lie in disjoint windows (gray), so there are $O(K_0)$ of them.}\label{fig:counting}
\end{figure}
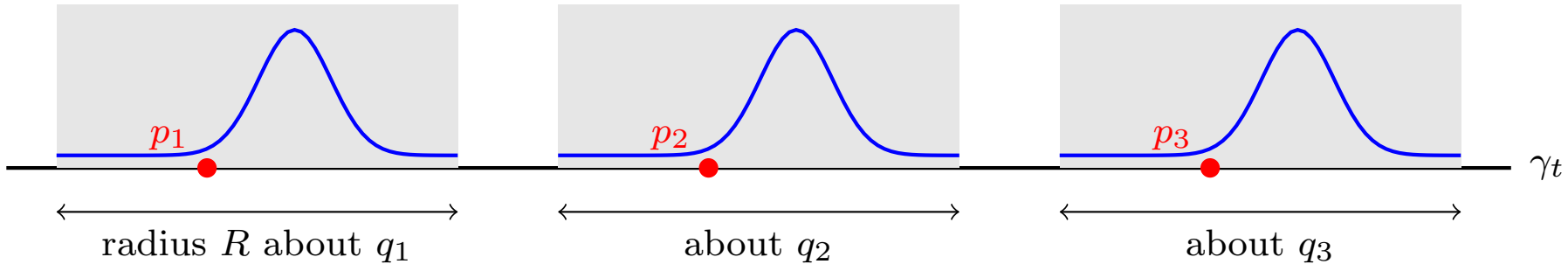

\begin{proof}
Throughout, $t$ is fixed and all sets are subsets of $\gamma_t$. We first fix $V\ge1$ and prove the \emph{band bound}
\begin{equation}\label{eq:band}
\int_{\{V\le v<2V\}}\kappa\ds\ \le\ \frac{C_1\big(1+\frac12\log_2^{+}(M_ttV/84)\big)+C_2(1+L_0/\sqrt t)}{\sqrt V},
\end{equation}
where $A_*=\sqrt{8064K_0}$ is the constant of Corollary~\ref{cor:survive} and
\[
C_1=16136\sqrt{84}\,(A_*+4)K_0,\qquad C_2=\sqrt{84}\,\big(1+2(A_*+8)\big).
\]
At the end, we sum over the bands $2^{j}V\le v<2^{j+1}V$.

\emph{Splitting by curvature.} Lemma~\ref{lem:bumps} and Corollary~\ref{cor:survive} need the bump to be found after time $0$ and the persistence window to fit on the curve, so they apply only where the curvature is not too small. We therefore set aside the points of small curvature. Put
\[
k_*=\max\Big\{\sqrt{\frac{84}{tV}},\ \frac{2\sqrt{84}\,(A_*+8)}{L(t)\sqrt V}\Big\},\qquad k_i=2^{i}k_*\quad(i=0,1,2,\dots),
\]
and for each $i$ let
\[
S_i=\big\{x\in\gamma_t:\ V\le v(x)<2V,\ \ k_i\le\kappa(x)<2k_i\big\}.
\]
Every point of the band $\{V\le v<2V\}$ has either $\kappa<k_*$ or $\kappa\in[k_i,2k_i)$ for exactly one $i$. Since $\kappa\le\sqrt{M_t}$ and $k_*\ge\sqrt{84/(tV)}$, only the indices with
\[
2^{i}\le\frac{\sqrt{M_t}}{k_*}\le\sqrt{\frac{M_ttV}{84}}
\]
occur, and there are at most $1+\frac12\log_2^{+}(M_ttV/84)$ of them. The points with $\kappa<k_*$ have total curvature at most $k_*L(t)\le k_*L_0$. Hence
\begin{equation}\label{eq:cross-split}
\int_{\{V\le v<2V\}}\kappa\ds\ \le\ \frac{\sqrt{84}\,\big(L_0/\sqrt t+2(A_*+8)\big)}{\sqrt V}\ +\sum_{i:\,k_i\le\sqrt{M_t}}K(S_i),
\end{equation}
and the first term is at most $C_2(1+L_0/\sqrt t)/\sqrt V$. So the band bound follows once we show that $K(S_i)\le C_1/\sqrt V$ for each $i$.

Fix one index, write $k=k_i\ge k_*$ and $S=S_i$, and set
\[
\Lambda_0=k\sqrt{V/84},\qquad R=A_*\Lambda_0^{-1},\qquad\Delta_0=2(R+4\Lambda_0^{-1}).
\]
Here $\Delta_0$ is a separation large enough that two persistence windows cannot overlap. The two terms in $k_*$ give $\Lambda_0^{-2}\le t$ and $\Lambda_0^{-1}\le L(t)/(2(A_*+8))$. Hence $2R<L(t)\le L(r)$ for $r\le t$, and $8\Lambda_0^{-1}<L(t)$. We bound $K(S)$ by counting a set of well-separated points of $S$ in two ways.

\emph{The covering bound.} Let $p_1,\dots,p_{\mathcal N}$ be a maximal $\Delta_0$-separated subset of $S$ (along $\gamma_t$). Then $S$ is covered by the $\mathcal N$ arcs $I_t(p_i,\Delta_0)$, each of length at most $2\Delta_0$, and $\kappa<2k$ on $S$. Since $\Lambda_0^{-1}=\sqrt{84}/(k\sqrt V)$, the scale cancels:
\begin{equation}\label{eq:cross-cover}
K(S)\ \le\ 4k\Delta_0\,\mathcal N\ =\ \frac{8\sqrt{84}\,(A_*+4)}{\sqrt V}\,\mathcal N .
\end{equation}

\emph{The packing bound.} We show that $\mathcal N\le2017K_0$: each chosen point has its own bump, and these bumps sit in disjoint windows (Figure~\ref{fig:counting}). Fix $i$. At $p_i$ we have $Q=\kappa\tau=\kappa^{2}v\ge k^{2}V=84\Lambda_0^{2}$, so the scale $\Lambda=(Q/84)^{1/2}$ of Lemma~\ref{lem:bumps} at $p_i$ is at least $\Lambda_0$. The hypotheses of the lemma hold, since $\Lambda^{-2}\le\Lambda_0^{-2}\le t$ and $8\Lambda^{-1}\le8\Lambda_0^{-1}<L(t)$. So there are a time $t_i\in[t-\Lambda_0^{-2},t]$ and a bump at that time, of height more than $\Lambda_0/\sqrt2$, centered at a material point $q_i\in I_t(p_i,4\Lambda_0^{-1})$. Let $\Pi_i$ be the weighted total curvature of Lemma~\ref{lem:persist} centered at $q_i$ with radius $R$, and let $\Theta_i$ be the curvature dissipation inside its window over $[t_i,t]$. Corollary~\ref{cor:survive}, with $\Lambda=\Lambda_0$, gives
\begin{equation}\label{eq:cross-survive}
\Pi_i(t)+\Theta_i\ \ge\ \tfrac1{2017}.
\end{equation}
The windows of different points are disjoint. Indeed, for $i\ne j$,
\[
\dist_t(q_i,q_j)\ \ge\ \dist_t(p_i,p_j)-8\Lambda_0^{-1}\ \ge\ \Delta_0-8\Lambda_0^{-1}=2R ,
\]
and by~\eqref{F3} the same holds at every time $r\le t$. So, at time $t$, the $\Pi_i(t)$ are bounded by the total curvatures of disjoint arcs of $\gamma_t$, and $\sum_i\Pi_i(t)\le K(t)$. Likewise, the $\Theta_i$ count curvature dissipation in disjoint windows during $[t-\Lambda_0^{-2},t]$, so $\sum_i\Theta_i\le K(t-\Lambda_0^{-2})-K(t)$. Summing~\eqref{eq:cross-survive} over $i$,
\[
\frac{\mathcal N}{2017}\ \le\ \sum_i\big(\Pi_i(t)+\Theta_i\big)\ \le\ K(t-\Lambda_0^{-2})\ \le\ K_0 .
\]
Together with~\eqref{eq:cross-cover}, this gives $K(S)\le C_1/\sqrt V$, and the band bound~\eqref{eq:band} follows.

\emph{Summing over the bands.} Apply~\eqref{eq:band} to the bands $\{2^jV\le v<2^{j+1}V\}$, on which $\log v\le(j+1)(1+\log V)$. With $X=1+\log^{+}(M_ttV)+L_0/\sqrt t$, the $j$-th band contributes at most $(C_1+C_2)(j+1)^2X(1+\log V)/(2^{j/2}\sqrt V)$, and $\sum_j(j+1)^2 2^{-j/2}<68$. This gives the proposition with $C_\times=68\,(C_1+C_2)$.
\end{proof}

\subsection{The entropy drop at record times}\label{sec:closingstep}
Proposition~\ref{prop:crossing} bounds the tantrix half from above. It remains to bound the curvature half $\int\kappa\log\kappa$ from below, and for this we use record times.

\begin{lemma}[Record times]\label{lem:record}
At a record time $t$ with $m=M_t=\bar M_t\ge1/(8t)$, there is an arc of $\gamma_t$ of total curvature at least $\frac1{84}$ on which $\kappa\ge\frac12\sqrt m$.
\end{lemma}

\begin{proof}
Since $t$ is a record time, $\kappa\le\sqrt{M_r}\le\sqrt m$ on all of $\gamma_r$ for every $r\le t$. We now apply the interior estimate (Proposition~\ref{prop:arc}) with $\Lambda=\sqrt m$, at every point of $\gamma_t$ (the side conditions hold by assumption and~\eqref{F5}). So $|\partial_s\kappa|\le42m$ on $\gamma_t$.

At a point $p$ with $\kappa(p,t)=\sqrt m$, this gives $\kappa\ge\frac12\sqrt m$ on $I_t(p,\frac1{84\sqrt m})$, an arc of total curvature at least $\frac1{84}$.
\end{proof}

We call such an arc a \emph{plateau}. (Near a Type~II singularity, Altschuler's blow-up analysis~\cite{Al} gives more precise information about the geometry of the plateau around an essential sequence, but we do not need it.)

\begin{lemma}[Entropy drop]\label{lem:closing}
Let the flow be twisted on $[0,\omega)$. There is $C$ such that at every record time $t$ with $m=\bar M_t$ sufficiently large,
\[
\II(t)-\cD(t)\ \ge\ \tfrac1{336}\log m-C .
\]
\end{lemma}

\begin{proof}
Throughout, $t$ is a record time and $m=M_t=\bar M_t$. Constants $C$ depend only on the initial curve.

We first check that record times with large $m$ are not early. Fix $t_1\in(0,\omega)$. If $m>\max_{[0,t_1]}M$, then $t>t_1$. We assume this, and also $m\ge\max\{4,1/(8t_1)\}$. Then $m\ge1/(8t)$, so Lemma~\ref{lem:record} applies, and $L_0/\sqrt t\le L_0/\sqrt{t_1}$ is bounded.

Let $\mathcal P$ be the plateau of Lemma~\ref{lem:record}. On $\mathcal P$ we have $\kappa\ge\frac12\sqrt m\ge1$, since $m\ge4$, so $\kappa\log\kappa\ge\kappa\log\frac{\sqrt m}2\ge0$ there, and $\mathcal P$ contributes at least $\frac1{84}\log\frac{\sqrt m}2$ to $\int\kappa\log\kappa\ds$. Off $\mathcal P$ we only use $x\log x\ge-1/e$, on a set of length at most $L_0$. Hence
\begin{equation}\label{eq:closing-curv}
\int\kappa\log\kappa\ds\ \ge\ \tfrac1{84}\log\tfrac{\sqrt m}2-\tfrac{L_0}e\ =\ \tfrac1{168}\log m-C .
\end{equation}
By the decomposition of \S\ref{sec:tantrix} and Lemma~\ref{lem:entropy}, together with~\eqref{eq:closing-curv}, and absorbing $E(0)$ into $C$,
\begin{equation}\label{eq:closing-lower}
\int\kappa\log v\ds\ \ge\ \cD(t)-\II(t)+\tfrac1{168}\log m-C .
\end{equation}

For $V\ge1$, splitting at $v=1$ and $v=V$ and using Proposition~\ref{prop:crossing} on $\{v\ge V\}$,
\begin{equation}\label{eq:closing-upper}
\int\kappa\log v\ds\ \le\ K_0\log V+C_\times\,\frac{(1+\log V)\big(1+\log^{+}(mtV)+L_0/\sqrt t\big)}{\sqrt V}.
\end{equation}
Now take $V=m^{1/(336K_0)}$, so that $K_0\log V=\frac1{336}\log m$. Since $\log V\le\log m$, $\log^{+}(mtV)\le2\log m+\log^{+}\omega$ and $L_0/\sqrt t\le L_0/\sqrt{t_1}$, the numerator of the error term grows at most like $(\log m)^{2}$, while $\sqrt V=m^{1/(672K_0)}$ grows like a power of $m$. So the error term is bounded, and
\[
\int\kappa\log v\ds\ \le\ \tfrac1{336}\log m+C .
\]
Combining with~\eqref{eq:closing-lower} gives the lemma.
\end{proof}

\section{Super-flat points}\label{sec:superflat}

In this section, we show that points that are not super-flat contribute only $o(\log\bar M)$ to $\II$ (Lemma~\ref{lem:budget}). Since Lemma~\ref{lem:closing} says that $\II$ must exceed the Dirichlet term by about $\frac1{336}\log\bar M$ at record times, the excess must come from points with extremely small curvature.

\begin{definition}[Super-flat points]\label{def:superflat}
Fix an exponent $N\ge1$. For $t\in(0,\omega)$, the \emph{super-flat threshold} at time $t$ is
\[
\theta_t=(8\bar M_t)^{-N}.
\]
A point $(x,r)$ with $r\le t$ is \emph{super-flat} (relative to $t$) if $\kappa(x,r)<\theta_t$.
\end{definition}

The exponent $N$ is chosen at the very end of the proof (\S\ref{sec:proof}). The threshold is attached to the time $t$ at which we look, and it is applied at all earlier times $r\le t$. The factor $8$ matches the parameter $\Gamma:=8\bar M_{t_*}$ used from \S\ref{sec:setting} on, so that the threshold $\theta=\Gamma^{-N}$ there is exactly $\theta_{t_*}$.

\begin{lemma}[Dissipation at points that are not super-flat]\label{lem:budget}
Fix $N\ge1$. Let $\II^{\ge}(t)$ be the part of $\II(t)$ coming from points that are not super-flat relative to $t$:
\[
\II^{\ge}(t)=\int_0^{t}\!\!\int_{\{\kappa(\cdot,r)\ge\theta_t\}}\kappa\tau^{2}\,(\log u-2)^{+}\ds\,dr .
\]
Then $\II^{\ge}(t)=o(\log\bar M_t)$ as $t\to\omega$.
\end{lemma}

\begin{proof}
Since $\bar M_t\to\infty$ as $t\to\omega$, we may assume throughout that $\bar M_t\ge8$.

We first show that $\kappa\tau$ is controlled after a short initial time. Let $r_*=1/(8M_0)$, which is less than $\omega$ since $\omega\ge1/(2M_0)$ (\S\ref{sec:growth}). We claim that
\begin{equation}\label{eq:kt-bound}
\kappa\tau\ \le\ 42\bar M_r\qquad\text{on }\gamma_r,\ \text{for every }r\in[r_*,\omega).
\end{equation}
Indeed, apply Proposition~\ref{prop:arc} at time $r$, at any point, with $\Lambda=\sqrt{\bar M_r}$. By the definition of $\bar M_r$, $\kappa\le\Lambda$ on all of $\gamma_{r'}$ for every $r'\le r$. The side conditions hold: $r\ge r_*\ge\frac18\Lambda^{-2}$, since $\bar M_r\ge M_0$, and $L(r')\ge L(r)\ge2\pi/\sqrt{M_r}>2\Lambda^{-1}$ for $r'\le r$ by~\eqref{F5}.

So at points that are not super-flat, the weight is at most a multiple of $\log\bar M_t$. Indeed, let $r\in[r_*,t]$ and $\kappa(x,r)\ge\theta_t$. By~\eqref{eq:kt-bound},
\[
\log u=\log(\kappa\tau)+3\log\tfrac1\kappa\ \le\ \log(42\bar M_t)+3N\log(8\bar M_t)\ \le\ (1+6N)\log\bar M_t+4 ,
\]
and the weight $(\log u-2)^{+}$ obeys the same bound. It remains to show that this weight multiplies only a vanishing amount of curvature dissipation. Fix $r_1\in[r_*,\omega)$, and take $t>r_1$. On the compact time interval $[0,r_1]$ the flow is smooth and twisted, so $U_1=\max u$ over $\mathbb{S}^{1}\times[0,r_1]$ is finite. There the weight is at most $\log^{+}U_1$, and the total curvature dissipation is at most $K_0$. After $r_1$, the weight is at most $(1+6N)\log\bar M_t+4$, and the curvature dissipation is the tail $\Theta(r_1)$. Hence
\[
\II^{\ge}(t)\ \le\ K_0\log^{+}U_1+\Theta(r_1)\big((1+6N)\log\bar M_t+4\big).
\]
Since $r_1$ is arbitrary and $\Theta(r_1)\to0$, this gives $\II^{\ge}(t)=o(\log\bar M_t)$.
\end{proof}

The rest of the paper proves that, along record times $t_*\to\omega$,
\begin{equation}\label{eq:goal}
\II(t_*)-\cD(t_*)\ \le\ o(\log\bar M_{t_*}),
\end{equation}
contradicting Lemma~\ref{lem:closing}. By Lemma~\ref{lem:budget}, only the super-flat points remain to be considered.

\section{The model of a near-miss}\label{sec:tour}

This section treats the first case of Figure~\ref{fig:cases}, in which there is a non-degenerate super-flat point. We study it in a model problem, the \emph{linear model}, where everything can be computed. The main result of this analysis is Corollary~\ref{cor:modelrare}, which shows that in the model, the times at which the weighted dissipation dominates the Dirichlet term by a large amount (i.e., the deficits) are very short so that their total contribution is negligible.

\subsection{Near-misses}\label{sec:model}

\begin{definition}[Near-miss vocabulary]\label{def:nearmiss}
Fix a time $t$ and a strict positive local minimum $p$ of $\kappa$ on $\gamma_t$. Set $p$ at $s=0$. The \emph{gap} is $d=\kappa(p)$ and the \emph{slope} is $b=|\psi_s(p)|$. The point $p$ is a \emph{near-miss} if $d$ is small, and a \emph{non-degenerate} near-miss if, in addition, $b$ is not small.

The \emph{valley} of the near-miss is the largest interval around $p$ on which $\kappa$ increases away from $p$. Its \emph{core} is the part $|s|\le d/b$, where the torsion spike lives, and the \emph{doubled core} is $|s|\le2d/b$. Its two \emph{sides} are the rest of the valley.

The \emph{twist profile} is $\zeta=\kappa^{2}\tau=\operatorname{Im}(\bar\psi\psi_s)$ on the valley, and its \emph{core value} is $\zeta(p)=bd$. Its \emph{even part}
\[
\zeta_e(s)=\tfrac12\big(\zeta(s)+\zeta(-s)\big)
\]
is defined on the largest symmetric interval about $p$ inside the valley.
\end{definition}

\emph{Normal form.} Since $p$ minimizes $\kappa^{2}=|\psi|^{2}$, we have $\operatorname{Re}(\bar\psi\psi_s)=0$ at $p$, so $\psi_s(p)$ is perpendicular to $\psi(p)$. Rotating the parallel frame, we may take $\psi(0)=-id$. Then $\psi_s(0)=\pm b$, and twistedness, $\tau(p)=\operatorname{Im}(\bar\psi\psi_s)/d^{2}>0$, forces $\psi_s(0)=b$.

\subsection{The linear model}\label{sec:modelsetup}

Near a non-degenerate near-miss in normal form, $\psi$ is small, so by Lemma~\ref{lem:intrinsic} it solves the heat equation $\psi_t=\psi_{ss}$ up to cubic terms. To first order $\psi\approx bs-id$. The linear model keeps the in-plane part $X=bs$, which is a stationary solution of the heat equation, and lets the out-of-plane part $Y$ evolve by the heat equation. In the flow this holds up to errors that stay small over a short time, the \emph{horizon} (Lemma~\ref{lem:lin}).

In the rest of this section we take the slope to be $b=1$, so that $X=s$. Since the model is linear, dividing $\psi$ by $b$ leaves $\tau$ unchanged, divides $\kappa$ and the gap by $b$, multiplies $\cD$ and $\II$ by $1/b$, and shifts the weight $\log u$ by $2\log b$. (In the flow the cubic term is not invariant under this, so \S\ref{sec:windows} keeps $b$, and the shift produces terms of size $b(1+|\log b|)$ in the allowed loss.) With $b=1$, the core is $|s|\le d$ and the core value of the profile is $d$.

\begin{definition}[The linear model]\label{def:linmodel}
The \emph{linear model} with gap $d>0$ is $\psi=X+iY$ with $X=s$, where $Y(s,t)$ and $Y_s(s,t)$ have polynomial growth in $s$, $Y$ solves $Y_t=Y_{ss}$ for $s\in\R$ and $0\le t\le e^{2}d^{1/2}$, and has $Y(0,0)=-d$ and $Y_s(0,0)=0$ (the normal form). It is \emph{twisted at time $0$} if $\zeta>0$ on $\R$ at time $0$. Its \emph{gap} at time $t$ is $g(t)=-Y(0,t)$.
\end{definition}
In the linear model,
\[
\kappa^{2}=s^{2}+Y^{2}\ \ge\ s^{2},\qquad\zeta=\operatorname{Im}(\bar\psi\psi_s)=sY_s-Y,\qquad\tau=\zeta/\kappa^{2}.
\]
Write $Y=Y_e+Y_o$ for the even and odd parts in $s$. Then $\zeta=(sY_e'-Y_e)+(sY_o'-Y_o)$, where the first bracket is even and the second odd. So the even part of the profile is $\zeta_e=sY_e'-Y_e$, and if the model is twisted then
\[
\zeta_e>0\qquad\text{and}\qquad\zeta(\pm s)<2\zeta_e(s).
\]
The heat flow preserves parity and $Y_o(0,t)=0$, so $g(t)=-Y_e(0,t)$ sees only the even part. At time $0$ the point $s=0$ is a critical point of $\kappa$ with value $d$, and a strict minimum when $d|Y_{ss}(0,0)|<1$, since $\partial_s^{2}\kappa^{2}=2-2dY_{ss}$ there. At later times $|g(t)|$ is the value of $\kappa$ at the material point $0$. (In the flow the minimum drifts; Lemma~\ref{lem:lin}.)

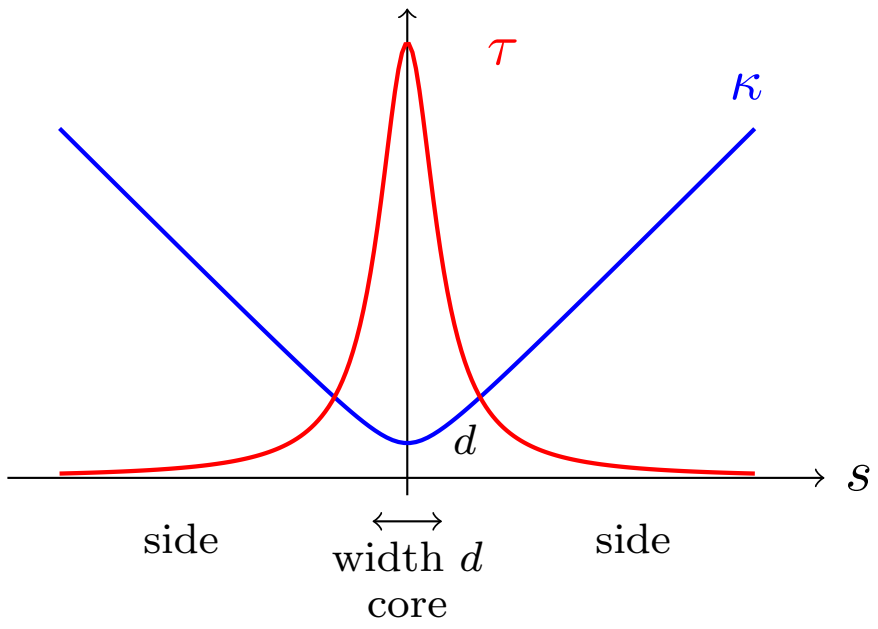
\begin{figure}[tbp]
\centering
\begin{tikzpicture}[scale=1.15]
\draw[->] (-2.3,0)--(2.4,0) node[right]{$s$};
\draw[->] (0,-0.1)--(0,2.7);
\draw[thick,blue] plot[domain=-2:2,samples=120] (\x,{sqrt(\x*\x+0.04)});
\node[blue] at (1.95,2.25) {$\kappa$};
\draw[thick,red] plot[domain=-2:2,samples=200] (\x,{0.1/(\x*\x+0.04)});
\node[red] at (0.55,2.45) {$\tau$};
\draw[<->] (-0.2,-0.25)--(0.2,-0.25) node[midway,below]{\scriptsize width $d$};
\node at (0.33,0.22) {\scriptsize $d$};
\node at (0,-0.75) {\scriptsize core};
\node at (-1.3,-0.35) {\scriptsize side}; \node at (1.3,-0.35) {\scriptsize side};
\end{tikzpicture}
\caption{A non-degenerate near-miss: the curvature has a sharp V-shaped minimum $d$ (the gap), and the torsion is a Lorentzian of width $d$ and mass $\pi$. The core is where the torsion spike lives; the sides of the valley lie on either side of it.}\label{fig:nearmiss}
\end{figure}

\emph{A near-miss in the model.} The simplest linear model is the stationary one, $Y\equiv-d$:
\[
\psi=s-id,\qquad\kappa=\sqrt{s^{2}+d^{2}},\qquad\tau=\frac d{s^{2}+d^{2}} .
\]
The curvature has a V-shaped minimum $d$. The torsion is a Lorentzian of height $1/d$, width $d$ and mass $\pi$: as $s$ crosses the core, the curvature vector passes the origin at distance $d$ and sweeps out a half-turn (Figure~\ref{fig:nearmiss}). The profile is constant, $\zeta=d$, and the normal development is the horizontal line $Y=-d$. (By a theorem of Bishop~\cite{Bi}, near its core the model near-miss lies on a sphere of radius $1/d$.) In this case, the weighted dissipation and the Dirichlet term can be computed exactly.

\begin{proposition}[The model near-miss]\label{prop:model}
Let $\psi=s-id$ on $|s|\le\ell$, put $x_1=\ell/d$, and let $\cD_1$ and $\II_1$ be the integrals of $\kappa(\partial_s\log\tau)^{2}$ and of $\kappa\tau^{2}(\log u-2)^{+}$ over $|s|\le\ell$. Then
\[
\cD_1=8\Big(\operatorname{arcsinh}x_1-\frac{x_1}{\sqrt{1+x_1^{2}}}\Big).
\]
As $d\to0$, with $\ell$ fixed,
\[
\II_1=6\log\frac1d-(12-8\log2)+o(1),\qquad\cD_1-\II_1=2\log\frac{\ell^{4}}d+4+o(1).
\]
\end{proposition}

\begin{proof}
Here $\kappa^{2}=s^{2}+d^{2}$ and $\zeta=d$, so $\tau=d/\kappa^{2}$, $u=d/\kappa^{4}$ and $\partial_s\log\tau=-2s/\kappa^{2}$. Substitute $s=dx$, so that $\kappa=d\sqrt{1+x^{2}}$. Then
\[
\kappa(\partial_s\log\tau)^{2}\ds=\frac{4x^{2}\,dx}{(1+x^{2})^{3/2}},\qquad\kappa\tau^{2}\ds=\frac{dx}{(1+x^{2})^{3/2}},\qquad\log u=3\log\frac1d-2\log(1+x^{2}).
\]
For the Dirichlet term,
\[
\int_{-x_1}^{x_1}\frac{x^{2}\,dx}{(1+x^{2})^{3/2}}=2\Big(\operatorname{arcsinh}x_1-\frac{x_1}{\sqrt{1+x_1^{2}}}\Big),
\]
and $\operatorname{arcsinh}x_1=\log(2x_1)+o(1)$ as $x_1\to\infty$.

For the weighted dissipation, note that the weight $(\log u-2)^{+}$ vanishes for $|x|\ge x_0:=(e^{2}d^{3})^{-1/4}$, and $x_0<x_1$ once $d$ is small. Two integrals are needed:
\[
\int_{\R}\frac{dx}{(1+x^{2})^{3/2}}=2,\qquad\int_{\R}\frac{\log(1+x^{2})}{(1+x^{2})^{3/2}}\,dx=4(1-\log2).
\]
For the second, substitute $x=\tan\varphi$ and use $\int_0^{\pi/2}\cos\varphi\log\cos\varphi\,d\varphi=\log2-1$. Replacing $\int_{|x|<x_0}$ by $\int_{\R}$ changes $\II_1$ by $O(\log\tfrac1d\cdot x_0^{-2})=o(1)$, since the weight is at most $3\log\frac1d$. Hence $\II_1=2\big(3\log\frac1d-2\big)-8(1-\log2)+o(1)$. Subtracting gives the last formula.
\end{proof}

\emph{The $d^{1/4}$ rule.} By Proposition~\ref{prop:model}, the Dirichlet term collected out to distance $\ell$ overtakes the weighted dissipation, $\cD_1>\II_1$, as soon as $\ell\gtrsim d^{1/4}$ (the eight-against-six count of \S\ref{sec:step3}). For a general linear model, whether the $d^{1/4}$ rule holds depends on the shape of its twist profile $\zeta$ between the core and the distance $d^{1/4}$. The rest of this section considers that shape.

\subsection{Deficits and the model theorem}\label{sec:modelchain}

When the profile is not constant, the $d^{1/4}$ rule can fail. We call a failure by more than a fixed amount a \emph{deficit}. Definition~\ref{def:deficit} makes this precise, together with the two notions used to rule deficits out: a large rise of the profile, and a doubling of the gap.

\begin{definition}[Deficit, large rise and doubling, in the linear model]\label{def:deficit}
In the linear model with gap $d$, fix a threshold $\theta$ with $2d\le\theta\le\frac12$ and $\theta^{2}\log\frac1d\le1$, and let $I^{\theta}$ be the component of $\{\kappa<\theta\}$ containing $0$ at time $0$, the \emph{super-flat part} of the near-miss. Put
\[
\II_{\rm loc}=\int_{I^{\theta}}\kappa\tau^{2}(\log u-2)^{+}\ds,\qquad\cD_{\rm loc}=\int_{|s|\le e\,d^{1/4}}\kappa(\partial_s\log\tau)^{2}\ds,
\]
both at time $0$. The near-miss has a \emph{deficit} if $\II_{\rm loc}-\cD_{\rm loc}>45$. The profile has a \emph{large rise at scale $\rho$} if $\zeta_e\ge20d$ on all of $\{\rho\le|s|\le e\rho\}$ at time $0$. The gap \emph{doubles} if $g(h)>2d$ for some $h\in(0,e^{2}d^{1/2}]$, that is, if it more than doubles within time $e^{2}d^{1/2}$; we call this a \emph{doubling}.
\end{definition}
Since $\kappa\ge|s|$, the set $I^{\theta}$ lies in $\{|s|<\theta\}$.

Consider a twisted linear model whose gap is small and whose out-of-plane part bends slowly: $d\le10^{-5}$, and $|Y_{ss}|\le1$ on $|s|\le\frac12$ at time $0$. The argument is a chain of three implications.
\begin{itemize}
\item[(S)] \emph{Static: a deficit needs a large rise.} If the profile has no large rise at scale $d^{1/4}$, then $\cD_{\rm loc}\ge\II_{\rm loc}-45$: there is no deficit (Proposition~\ref{prop:modelstatic}, \S\ref{sec:static4}).
\item[(D)] \emph{Dynamic: a large rise moves the gap.} If the gap stays in $(0,2d]$ at the times $d^{1/2}$ and $e^{2}d^{1/2}$, then there is no large rise at scale $d^{1/4}$ (Lemma~\ref{lem:norise}, \S\ref{sec:opening}). So after a large rise the gap either closes, which is an inflection, or doubles.
\item[(R)] \emph{Rarity: the gap rarely doubles.} If the squared gap is holomorphic and bounded in time, then the times shortly before a doubling have small measure. Each doubling completes an upcrossing, and Jensen's formula bounds the number of upcrossings (Lemma~\ref{lem:fastrare} and Corollary~\ref{cor:modelrare}, \S\ref{sec:rare}).
\end{itemize}
Theorem~\ref{thm:model} combines (S) and (D) at one time, together with the static bounds on the core (Lemma~\ref{lem:corebound}). Corollary~\ref{cor:modelrare} adds (R): in a twisted flow a deficit is followed by a doubling, so deficits occupy little time.

\begin{theorem}[Model theorem]\label{thm:model}
Consider the linear model with gap $d\le10^{-5}$, twisted at time $0$, with $|Y_{ss}|\le1$ on $|s|\le\frac12$ at time $0$. Let $\theta$, $I^{\theta}$, $\II_{\rm loc}$ and $\cD_{\rm loc}$ be as in Definition~\ref{def:deficit}.
\begin{enumerate}[label=(\alph*)]
\item \emph{Static bounds.} $\II_{\rm loc}\le6\log\frac1d+3$, and the doubled core dissipates $\int_{|s|\le2d}\kappa\tau^{2}\ds\ge\frac32$.
\item \emph{No deficit without a doubling.} If $g>0$ on $[0,e^{2}d^{1/2}]$ and the gap does not double, then $\cD_{\rm loc}\ge6\log\frac1d-42$. Hence $\cD_{\rm loc}-\II_{\rm loc}\ge-45$: there is no deficit.
\end{enumerate}
\end{theorem}

The hypothesis $|Y_{ss}|\le1$ says that the out-of-plane part bends at most at unit rate, which makes the core look like the model near-miss. In the flow it is the bound on $\psi_{ss}$ in a normalized window (\S\ref{sec:windows}).

\subsection{The static bound: no large rise, no deficit}\label{sec:static4}

In Proposition~\ref{prop:model}, the coefficient on the Dirichlet term is eight whereas the coefficient on the weighted dissipation is six. Here we use that idea more carefully. By Cauchy--Schwarz, the Dirichlet term on each side is bounded below in terms of the values of $\tau$ at its two ends. At the inner end, $\tau$ is large because of the core. So everything rests on the outer ends: \emph{at some distance $\rho\gtrsim d^{1/4}$, the profile must come back to within a bounded factor of its core value, on both sides.} Since $\zeta(\pm\rho)<2\zeta_e(\rho)$, it is enough that its even part does, which is to say that there is no large rise at scale $d^{1/4}$. The following example shows that this condition is needed.

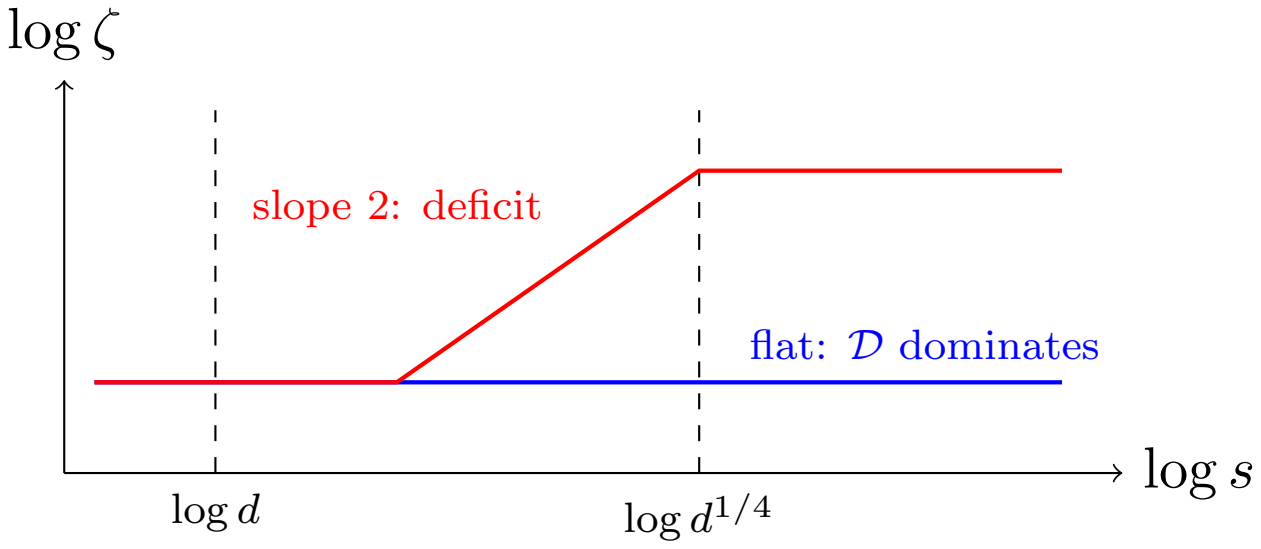
\begin{figure}[tbp]
\centering
\begin{tikzpicture}[scale=1.0]
\draw[->] (0,0)--(7,0) node[right]{$\log s$};
\draw[->] (0,0)--(0,2.6) node[above]{$\log\zeta$};
\draw[dashed] (1,0)--(1,2.4); \node[below] at (1,0) {\scriptsize $\log d$};
\draw[dashed] (4.2,0)--(4.2,2.4); \node[below] at (4.2,0) {\scriptsize $\log d^{1/4}$};
\draw[thick,blue] (0.2,0.6)--(6.6,0.6); \node[blue,right] at (4.4,0.85) {\scriptsize flat: $\cD$ dominates};
\draw[thick,red] (0.2,0.6)--(2.2,0.6)--(4.2,2.0)--(6.6,2.0); \node[red,left] at (3.3,1.75) {\scriptsize slope $2$: deficit};
\end{tikzpicture}
\caption{The twist profile in logarithmic variables. With $q=\log\zeta$ and $\kappa\approx s$, the Dirichlet density per unit of $\log s$ is $(q'-2)^{2}$, where $q'=dq/d\log s$. Each unit of $\log s$ on which $\zeta$ is flat contributes $4$ to $\cD$. A rise of slope $2$, that is $\zeta\propto s^{2}$, contributes nothing. A deficit needs such a rise to start inside $d^{1/4}$.}\label{fig:logslope}
\end{figure}

\emph{Example: a large rise causes a deficit.} Take
\[
\psi=s+i(-d+\alpha s^{2}),\qquad\alpha>0,\qquad\text{so that}\qquad\zeta=d+\alpha s^{2}.
\]
The profile stays at its core value out to the distance $\ell_\alpha=\sqrt{d/\alpha}$, and beyond it rises like $s^{2}$. On the range $\ell_\alpha\ll s\ll1/\alpha$, where $\kappa\approx s$, the torsion $\tau=\zeta/\kappa^{2}\approx\alpha$ is constant. There the sides are helical, $\log\tau$ is flat, and they contribute nothing to $\cD_1$ (Figure~\ref{fig:logslope}). So $\cD_1\approx8\log\frac{\ell_\alpha}d$. If $\ell_\alpha\ll d^{1/4}$, this is much smaller than $6\log\frac1d$: a deficit. The profile then has a large rise at scale $d^{1/4}$. Twistedness does not rule this out, since $\zeta>0$. Section~\ref{sec:opening} shows that it cannot last.

\begin{lemma}[Cauchy--Schwarz on an interval]\label{lem:CS}
On an interval $[y_1,y_2]$ on which $\kappa,\tau>0$,
\[
\int_{y_1}^{y_2}\kappa(\partial_s\log\tau)^{2}\ds\ \ge\ \frac{\big(\log\tau(y_1)-\log\tau(y_2)\big)^{2}}{\int_{y_1}^{y_2}ds/\kappa}.
\]
\end{lemma}
This is Cauchy--Schwarz applied to $\int_{y_1}^{y_2}\partial_s\log\tau\ds$.

\begin{lemma}[Core bounds]\label{lem:corebound}
In the linear model with gap $d\le10^{-5}$, twisted at time $0$, with $|Y_{ss}|\le1$ on $|s|\le\frac12$ at time $0$, and with $\theta$, $I^{\theta}$ as in Definition~\ref{def:deficit}, at time $0$:
\begin{enumerate}[label=(\roman*)]
\item $\II_{\rm loc}\le6\log\frac1d+3$;
\item $\int_{|s|\le2d}\kappa\tau^{2}\ds\ge\frac32$;
\item $\tau(\pm d)\ge\frac1{4d}$.
\end{enumerate}
\end{lemma}

\begin{proof}[Proof of Lemma~\ref{lem:corebound}]
Put $\cL=\log\frac1d$ and $\eta_c=\cL^{2}d$. For $d\le10^{-5}$ the numerical inequalities below are a direct computation. By the normal form, $Y_s(0)=0$; and $\partial_s\zeta=sY_{ss}$. So Taylor's theorem and $|Y_{ss}|\le1$ give, for $|s|\le\frac12$,
\[
|Y(s)+d|\le\tfrac12s^{2},\qquad|\zeta(s)-d|\le\tfrac12s^{2},\qquad\kappa\ge|s| .
\]

\emph{The near zone $|s|\le\cL d$.} (It contains the core and the doubled core.) Here $|Y+d|\le\frac12\eta_c d$, so $(1-\eta_c)d^{2}\le Y^{2}\le(1+\eta_c)^{2}d^{2}$ and $(1-\eta_c)d\le\zeta\le(1+\eta_c)d$. Hence
\[
(1-\eta_c)(s^{2}+d^{2})\le\kappa^{2}\le(1+\eta_c)^{2}(s^{2}+d^{2}),
\]
and so $\kappa\tau^{2}=\zeta^{2}/\kappa^{3}$ is within a factor $1\pm5\eta_c$ of the model value $d^{2}/(s^{2}+d^{2})^{3/2}$. At $s=\pm d$ this gives $\tau=\zeta/\kappa^{2}\ge(1-\eta_c)/(2(1+\eta_c)^{2}d)\ge\frac1{4d}$, which is (iii). Comparing with the model, $\int_{|s|\le2d}\kappa\tau^{2}\ds\ge(1-5\eta_c)\frac4{\sqrt5}\ge\frac32$, which is (ii). For (i), the weight satisfies
\[
\log u=\log\zeta-4\log\kappa\ \le\ \log\big((1+\eta_c)d\big)-2\log\big((1-\eta_c)d^{2}\big)\ <\ 3\cL+2,
\]
so $(\log u-2)^{+}\le3\cL$. As $\int_{\R}d^{2}(s^{2}+d^{2})^{-3/2}ds=2$, the near zone contributes at most $3\cL\cdot2(1+5\eta_c)=6\cL+30\cL^{3}d\le6\cL+0.5$ to $\II_{\rm loc}$.

\emph{The tail $\cL d<|s|<\theta$.} Since $I^{\theta}\subset\{|s|<\theta\}$, it remains to bound the part of $\II_{\rm loc}$ with $\cL d<|s|<\theta$. There $\zeta\le d+\frac12s^{2}$ and $\kappa\ge|s|$, so
\[
\kappa\tau^{2}=\frac{\zeta^{2}}{\kappa^{3}}\le\frac{2d^{2}}{|s|^{3}}+\frac{|s|}2,\qquad u=\frac\zeta{\kappa^{4}}\le\max\Big(\frac{2d}{s^{4}},\frac1{s^{2}}\Big)\le\max\Big(\frac2{\cL^{4}d^{3}},\frac1{\cL^{2}d^{2}}\Big),
\]
so again $(\log u-2)^{+}\le3\cL$. The tail therefore contributes at most
\[
3\cL\Big(\int_{|s|>\cL d}\frac{2d^{2}}{|s|^{3}}\ds+\int_{|s|<\theta}\frac{|s|}2\ds\Big)=\frac6\cL+\frac32\theta^{2}\cL\le0.53+1.5,
\]
using $\theta^{2}\cL\le1$. Adding the near zone and the tail gives (i).
\end{proof}

\begin{lemma}[One side of the core]\label{lem:flank}
In the linear model with gap $d\le10^{-5}$, twisted at time $0$, with $|Y_{ss}|\le1$ on $|s|\le\frac12$ at time $0$, let $\rho\ge13d$. If $\zeta(\rho)<40d$ at time $0$, then
\[
\int_d^{\rho}\kappa(\partial_s\log\tau)^{2}\ds\ \ge\ 4\log\frac\rho d-21,
\]
and likewise on $[-\rho,-d]$ if $\zeta(-\rho)<40d$.
\end{lemma}

\begin{proof}
Put $\Xi=\log(\rho/d)$. Since $\kappa\ge s$, we have $\int_d^{\rho}ds/\kappa\le\Xi$. By Lemma~\ref{lem:corebound}(iii), $\tau(d)\ge\frac1{4d}$, and $\tau(\rho)=\zeta(\rho)/\kappa(\rho)^{2}\le\zeta(\rho)/\rho^{2}<40d/\rho^{2}$. So across the side $\log\tau$ falls by at least $2\Xi-\log160$, which is positive since $\rho/d\ge13>\sqrt{160}$. By Lemma~\ref{lem:CS}, the integral is at least $(2\Xi-\log160)^{2}/\Xi\ge4\Xi-4\log160$, and $4\log160<20.31$. The other side is the same, using $\tau(-d)\ge\frac1{4d}$.
\end{proof}

\begin{proposition}[No large rise, no deficit]\label{prop:modelstatic}
Consider the linear model with gap $d\le10^{-5}$, twisted at time $0$, with $|Y_{ss}|\le1$ on $|s|\le\frac12$ at time $0$, and let $\theta$, $\II_{\rm loc}$ and $\cD_{\rm loc}$ be as in Definition~\ref{def:deficit}. If $\zeta_e(\rho)<20d$ for some $\rho\in[d^{1/4},e\,d^{1/4}]$, then
\[
\cD_{\rm loc}\ \ge\ 6\log\frac1d-42,\qquad\text{so}\qquad\cD_{\rm loc}-\II_{\rm loc}\ \ge\ -45 .
\]
In particular, a deficit forces a large rise at scale $d^{1/4}$.
\end{proposition}

\begin{proof}
Since the model is twisted, $\zeta(\pm\rho)<2\zeta_e(\rho)<40d$. Also $\rho/d\ge d^{-3/4}\ge13$. So Lemma~\ref{lem:flank} applies on $[d,\rho]$ and on $[-\rho,-d]$, which lie in $\{|s|\le e\,d^{1/4}\}$, and gives
\[
\cD_{\rm loc}\ \ge\ 2\Big(4\log\frac\rho d-21\Big)\ \ge\ 2\Big(4\log\frac{d^{1/4}}d-21\Big)=6\log\frac1d-42 .
\]
By Lemma~\ref{lem:corebound}(i), $\II_{\rm loc}\le6\log\frac1d+3$, which gives the second inequality.
\end{proof}

\subsection{The dynamic bound: no doubling, no large rise}\label{sec:opening}

Throughout this subsection we work in the linear model (Definition~\ref{def:linmodel}).

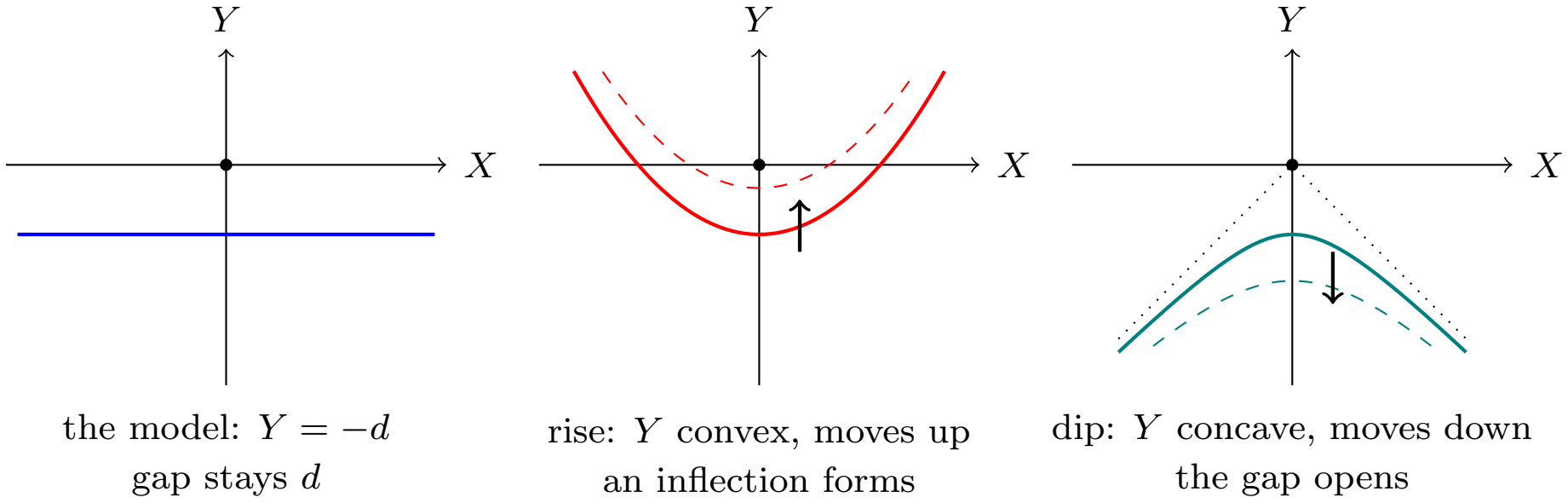
\begin{figure}[tbp]
\centering
\begin{tikzpicture}[scale=0.9]
\begin{scope}
\draw[->] (-1.9,0)--(1.9,0) node[right]{\scriptsize $X$}; \draw[->] (0,-1.9)--(0,1.0) node[above]{\scriptsize $Y$};
\fill (0,0) circle (1.5pt);
\draw[thick,blue] (-1.8,-0.6)--(1.8,-0.6);
\node[align=center] at (0,-2.5) {\scriptsize the model: $Y=-d$\\[-2pt]\scriptsize gap stays $d$};
\end{scope}
\begin{scope}[xshift=4.6cm]
\draw[->] (-1.9,0)--(1.9,0) node[right]{\scriptsize $X$}; \draw[->] (0,-1.9)--(0,1.0) node[above]{\scriptsize $Y$};
\fill (0,0) circle (1.5pt);
\draw[thick,red] plot[domain=-1.6:1.6,samples=60] (\x,{-0.6+0.55*\x*\x});
\draw[dashed,red] plot[domain=-1.35:1.35,samples=60] (\x,{-0.2+0.55*\x*\x});
\draw[->,thick] (0.35,-0.75)--(0.35,-0.3);
\node[align=center] at (0,-2.5) {\scriptsize rise: $Y$ convex, moves up\\[-2pt]\scriptsize an inflection forms};
\end{scope}
\begin{scope}[xshift=9.2cm]
\draw[->] (-1.9,0)--(1.9,0) node[right]{\scriptsize $X$}; \draw[->] (0,-1.9)--(0,1.0) node[above]{\scriptsize $Y$};
\fill (0,0) circle (1.5pt);
\draw[dotted] (-1.5,-1.5)--(0,0)--(1.5,-1.5);
\draw[thick,teal] plot[domain=-1.5:1.5,samples=60] (\x,{-0.6*sqrt(1+\x*\x/0.36)});
\draw[dashed,teal] plot[domain=-1.2:1.2,samples=60] (\x,{-sqrt(1.0+\x*\x)});
\draw[->,thick] (0.35,-0.75)--(0.35,-1.2);
\node[align=center] at (0,-2.5) {\scriptsize dip: $Y$ concave, moves down\\[-2pt]\scriptsize the gap opens};
\end{scope}
\end{tikzpicture}
\caption{The normal development $\psi=X+iY$, with $X=s$, in the three model cases; the origin is marked. The gap is the distance from the origin to the bottom of the normal development. Under the heat flow $Y_t=Y_{ss}$, a convex normal development moves up and forms an inflection, and a concave one moves down (a dip opens the gap). Dashed: the normal development a little later.}\label{fig:psipaths}
\end{figure}

\emph{The profile and the dynamics of the gap.} Call the values of the profile above its core value $d$ \emph{rises}, and those below it \emph{dips}. The following two identities describe the motions of $\zeta$ and $Y$ in the linear model:
\begin{equation}\label{eq:mechanism}
\partial_s\zeta=s\,Y_{ss},\qquad\partial_tY=Y_{ss}.
\end{equation}
The first says that, moving away from the core, the profile rises exactly where the graph of $Y$ is convex, and dips where it is concave. The second says that the heat flow moves $Y$ up where its graph is convex and down where it is concave. Since $g=-Y(0,t)$, a rise pushes the gap down and a dip pushes it up, and a feature at distance $s$ reaches the core after a time of order $s^{2}$ (Figure~\ref{fig:psipaths}).

\emph{Example 1: a rise closes the gap.} For the normal development $Y=-d+\alpha s^{2}$ of the deficit example in \S\ref{sec:static4}, the heat flow gives $g(t)=d-2\alpha t$, so the gap closes at time $\frac12\ell_\alpha^{2}$: an inflection. In particular, a rise that starts inside $d^{1/4}$, as in that example, produces an inflection within time $\frac12d^{1/2}$, so in a twisted flow it must be offset by something.

\emph{Example 2: a dip opens the gap.} The only thing that can offset a rise is a dip (Lemma~\ref{lem:futuregap} below makes this exact). Twistedness limits how deep a dip can be, since $\zeta>0$. The deepest dip at scale $r$ is one in which $\zeta$ drops from $d$ to nearly $0$ beyond distance $r$. For example,
\[
Y=-d\sqrt{1+s^{2}/r^{2}},\qquad\zeta=\frac d{\sqrt{1+s^{2}/r^{2}}}.
\]
The normal development is a hyperbola whose asymptotes pass through the origin: far out it moves almost radially, so $\tau\approx0$. Now $Y$ is concave, so the heat flow pushes it down and the gap opens. Since $|Y|\ge d|s|/r$, the heat flow makes the gap exceed $2d$ by time about $r^{2}$.

The next lemma is the exact accounting behind this, and Lemma~\ref{lem:norise} turns it into a statement about one window of scales.

\begin{lemma}[Future-gap formula]\label{lem:futuregap}
In the linear model,
\[
g(h)=d-\int_{\R}\frac{\zeta_e(s)-d}{s^{2}}\,\Phi_h(s)\,ds,\qquad\Phi_h(s)=\sqrt{h/\pi}\;e^{-s^{2}/4h},
\]
where $\zeta_e$ is the even part of the profile at time $0$.
\end{lemma}

\begin{proof}
Let $p_h(s)=(4\pi h)^{-1/2}e^{-s^{2}/4h}$ be the heat kernel. The odd part of $Y$ does not affect $Y(0,h)$, so $g(h)=-\int p_h\,Y_e(\cdot,0)$. Put $W=(\zeta_e-d)/s^{2}$. The function $(Y_e+d)/s$ vanishes at $s=0$, since $Y_e$ is even with $Y_e(0)=-d$, and its derivative is $(sY_e'-Y_e-d)/s^{2}=W$. So $Y_e(s,0)=-d+s\int_0^{s}W$. Hence
\[
g(h)=-\int p_h\,Y_e(\cdot,0)=d-\int p_h(s)\,s\int_0^{s}W(z)\,dz\,ds .
\]
Exchange the order of integration: for $z>0$, $\int_z^{\infty}sp_h(s)\,ds=2hp_h(z)=\Phi_h(z)$, and the same holds for $z<0$ by symmetry.
\end{proof}

So the gap after time $h$ is $d$, minus the rises and plus the dips over the scales $|s|\lesssim\sqrt h$, each weighted by $1/s^{2}$.

\emph{Isolating one window of scales.} We want to show that a large rise at scale $\sqrt h$ forces the gap to leave $(0,2d]$ by time $e^{2}h$. Lemma~\ref{lem:futuregap} at a single time does not give this. If $0<g(h)\le2d$, it says only that the integral of $W=(\zeta_e-d)/s^{2}$ against $\Phi_h$ lies between $-d$ and $d$. That integral collects all the scales $|s|\lesssim\sqrt h$ at once, so a large rise at scale $\sqrt h$ could be offset by dips at smaller scales, where the weight $1/s^{2}$ is larger.

\begin{figure}[tbp]
\centering
\begin{tikzpicture}[x=1.1cm,y=2.2cm]
\draw[->] (-3.2,0)--(2.4,0) node[right]{\scriptsize $\log s-\log\sqrt h$};
\draw[->] (-3,-0.05)--(-3,1.15);
\draw[thick,blue] plot[domain=-3:2.2,samples=150] (\x,{exp(-exp(2*\x)/4)});
\node[blue,above] at (-1.8,1.0) {\scriptsize one average: Gaussian cutoff at $\sqrt h$};
\draw[thick,red] plot[domain=-3:2.2,samples=150] (\x,{exp(-exp(2*\x-2)/4)-exp(-exp(2*\x)/4)});
\node[red,align=left,anchor=west] at (-2.9,0.72) {\scriptsize difference of two:\\[-2pt]\scriptsize one window of scales};
\end{tikzpicture}
\caption{The Gaussian cutoffs of Lemmas~\ref{lem:futuregap} and~\ref{lem:norise}, in the variable $\log(s/\sqrt h)$. Blue: the cutoff $e^{-s^{2}/4h}$ in one average; it keeps every scale below $\sqrt h$. Red: the difference $\mathcal K$ of the cutoffs at the times $e^{2}h$ and $h$, a difference of Gaussians; it isolates the window $\sqrt h\le s\le e\sqrt h$.}\label{fig:kernel}
\end{figure}
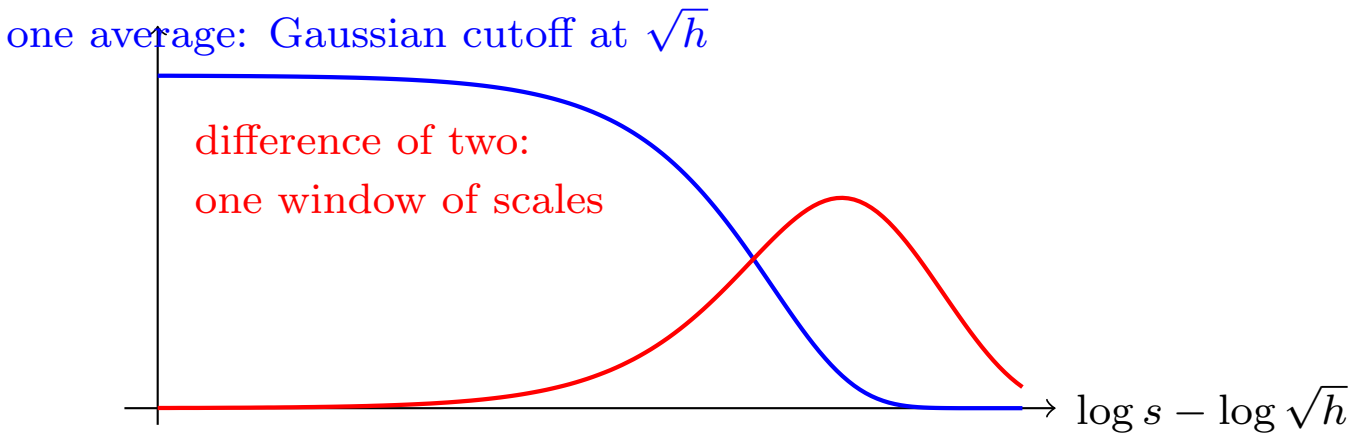

To remove the smaller scales, we apply the formula at the two times $h$ and $e^{2}h$ and subtract. Up to the factors $\sqrt{h'/\pi}$, the difference is the integral of $W$ against
\[
\mathcal K(s)=e^{-s^{2}/4e^{2}h}-e^{-s^{2}/4h}.
\]
For $|s|\ll\sqrt h$ both exponentials are close to $1$ and cancel, and for $|s|\gg e\sqrt h$ both are negligible, so $\mathcal K$ is concentrated on the window $\sqrt h\le|s|\le e\sqrt h$ (Figure~\ref{fig:kernel}). If the gap stays in $(0,2d]$ at both times, the integral of $W$ against $\mathcal K$ is at most of order $d/\sqrt h$. Dips cannot offset a rise in this integral: since $\zeta_e>0$, every dip has $W\ge-d/s^{2}$, and against $\mathcal K$ these contribute at most $(1-e^{-1})\,d\sqrt{\pi/h}$. A large rise across the window, on the other hand, makes the integral larger than its bound. This is Lemma~\ref{lem:norise}.

The kernel $\mathcal K$ is a difference of two Gaussians, the heat-semigroup form of a Littlewood--Paley piece; differences of the heat extension at comparable times are the classical way to measure smoothness at one scale, going back to Taibleson~\cite{Tai}.

\begin{lemma}[No large rise]\label{lem:norise}
In the linear model, twisted at time $0$, let $0<h\le d^{1/2}$, and suppose that $0<g(h')\le2d$ for $h'=h$ and $h'=e^{2}h$. Then $\zeta_e(s)<20d$ at some $s$ with $\sqrt h\le|s|\le e\sqrt h$, at time $0$. That is, the profile has no large rise at scale $\sqrt h$.
\end{lemma}

\begin{proof}
Put $W=(\zeta_e-d)/s^{2}$, $\mathcal A(h')=\int W(s)e^{-s^{2}/4h'}ds$, and
\[
\mathcal K(s)=e^{-s^{2}/4e^{2}h}-e^{-s^{2}/4h}\ \ge0 .
\]
By Lemma~\ref{lem:futuregap}, $g(h')=d-\sqrt{h'/\pi}\,\mathcal A(h')$. Since $0<g(h')\le2d$, we have $|d-g(h')|\le d$, so $|\mathcal A(h')|\le d\sqrt{\pi/h'}$. The kernel $\mathcal K$ is the window of Figure~\ref{fig:kernel}, and
\[
\Big|\int W\mathcal K\,ds\Big|=|\mathcal A(e^{2}h)-\mathcal A(h)|\le(1+e^{-1})\,d\sqrt{\pi/h}.
\]
Split $W=W^{+}-W^{-}$ into its positive and negative parts. Since $\zeta_e>0$, we have $W^{-}\le d/s^{2}$, and $\int\mathcal K\,s^{-2}ds=(1-e^{-1})\sqrt{\pi/h}$. So
\[
\int W^{+}\mathcal K\,ds\ \le\ \Big|\int W\mathcal K\,ds\Big|+\int W^{-}\mathcal K\,ds\ \le\ 2\sqrt\pi\,\frac d{\sqrt h}\ <\ 3.55\,\frac d{\sqrt h}.
\]
Now suppose that $\zeta_e\ge20d$, that is $W\ge19d/s^{2}$, on all of $\{\sqrt h\le|s|\le e\sqrt h\}$. In the variable $|s|/\sqrt h$, the kernel $\mathcal K$ increases up to about $3.04$, so on this range
\[
\mathcal K\ \ge\ \mathcal K(\sqrt h)=e^{-1/4e^{2}}-e^{-1/4}>0.1879,\qquad\text{and}\qquad\int_{\sqrt h\le|s|\le e\sqrt h}\frac{ds}{s^{2}}=\frac{2(1-e^{-1})}{\sqrt h}>\frac{1.264}{\sqrt h}.
\]
So $\int W^{+}\mathcal K\,ds>19\cdot0.1879\cdot1.264\,d/\sqrt h>4.5\,d/\sqrt h$, which contradicts the previous bound.
\end{proof}

Lemma~\ref{lem:modelwindow} in Appendix~\ref{app:windows} is the same statement with error terms, in the form used in the flow.

\begin{proof}[Proof of Theorem~\ref{thm:model}]
Part (a) is Lemma~\ref{lem:corebound}(i),(ii). For (b), take $h=d^{1/2}$. Since $g>0$ on $[0,e^{2}h]$ and the gap does not double, $0<g\le2d$ at the times $h$ and $e^{2}h$. So Lemma~\ref{lem:norise} gives $\rho\in[d^{1/4},e\,d^{1/4}]$ with $\zeta_e(\rho)<20d$, and Proposition~\ref{prop:modelstatic} gives $\cD_{\rm loc}\ge6\log\frac1d-42$ and $\cD_{\rm loc}-\II_{\rm loc}\ge-45$.
\end{proof}

\subsection{The gap rarely doubles}\label{sec:rare}

It remains to show that the gap cannot keep doubling.

\emph{Counting doublings.} Each doubling completes an \emph{upcrossing}, a passage from one level to a higher one; the term is inspired by Doob's upcrossing inequality for martingales~\cite[Ch.~VII]{Do}. Smoothness alone does not bound the number of upcrossings; holomorphy in time does, through Jensen's formula~\cite{Je} (see~\cite[Ch.~5]{Ah}, \cite[Ch.~15]{Ru}), the classical way of counting the zeros of a holomorphic function by its growth. A closed curve shortening flow with bounded curvature extends holomorphically in time (Theorem~\ref{thm:AN}), and the squared gap of a near-miss, a critical value of $\kappa^{2}=\psi\psi^{*}$, is then holomorphic in time as well, as long as the minimum stays non-degenerate (Lemma~\ref{lem:holo}).

\begin{lemma}[Jensen's bound]\label{lem:jensen}
Let $G$ be holomorphic on $D(z_0,2R)$ with $|G-m|\le\mathcal M$ there and $|G(z_0)-m|\ge\mu>0$. Then $G-m$ has at most $\log(\mathcal M/\mu)/\log2$ zeros in $D(z_0,R)$, counted with multiplicity.
\end{lemma}

This is the standard consequence of Jensen's formula on $D(z_0,2R)$~\cite[Ch.~5]{Ah}.

Fix $\theta\in(0,1]$ and the levels $\lambda_k=\theta2^{-k/2}$, $k\ge-1$, so that $\lambda_{k-1}=\sqrt2\,\lambda_k$. In Doob's terminology, an \emph{upcrossing} of $[\lambda_k,\lambda_{k-1}]$ by a positive function $g$ is an interval $[\sigma_-,\sigma_+]$ with $g(\sigma_-)=\lambda_k$, $g(\sigma_+)=\lambda_{k-1}$ and $\lambda_k<g<\lambda_{k-1}$ on $(\sigma_-,\sigma_+)$.

\begin{lemma}[Doublings are rare]\label{lem:fastrare}
Let $r_0>0$ and $\mathcal M\ge1$, and let $H\colon(0,\theta]\to(0,r_0]$ be non-decreasing. Let $I$ be a real interval of length at most $2r_0$, and $I^{+}=I+[0,r_0]$. Let $g$ be a positive continuous function on $I^{+}$ whose square extends to a holomorphic function $G$ on the $6r_0$-neighborhood of $I^{+}$ in $\C$, with $|G|\le\mathcal M$ there. For $k\ge0$, let $E_k$ be the set of $\sigma\in I$ with $\lambda_{k+1}<g(\sigma)\le\lambda_k$ such that
\[
g(\sigma+h)>2g(\sigma)\qquad\text{for some }h\in\big(0,H(g(\sigma))\big].
\]
Then
\[
|E_k|\ \le\ \Big(\log_2\frac{8\mathcal M}{\theta^{2}}+k\Big)\,H(\lambda_k).
\]
\end{lemma}

\begin{proof}
\emph{From a doubling to an upcrossing.} Let $\sigma\in E_k$, with $h$ as in the definition. Then $g(\sigma)\le\lambda_k$ and $g(\sigma+h)>2g(\sigma)>2\lambda_{k+1}=\lambda_{k-1}$. Let $\sigma_+$ be the first time after $\sigma$ at which $g=\lambda_{k-1}$, and $\sigma_-$ the last time in $[\sigma,\sigma_+]$ at which $g=\lambda_k$. By continuity, $[\sigma_-,\sigma_+]$ is an upcrossing, contained in $[\sigma,\sigma+h]\subset I^{+}$; here $\sigma+h\in I^{+}$ because $h\le H\le r_0$. Its length is at most $h\le H(g(\sigma))\le H(\lambda_k)$, since $H$ is non-decreasing, and $\sigma\in[\sigma_+-H(\lambda_k),\sigma_+]$. Let $\mathcal U$ be the set of upcrossings of $[\lambda_k,\lambda_{k-1}]$ in $I^{+}$. We have shown
\[
E_k\ \subset\ \bigcup_{[\sigma_-,\sigma_+]\in\mathcal U}[\sigma_+-H(\lambda_k),\sigma_+],\qquad\text{so}\qquad|E_k|\le\#\mathcal U\cdot H(\lambda_k).
\]

\emph{Counting upcrossings.} Distinct upcrossings are disjoint, and each contains a real zero of $G-m_k$, where $m_k=\frac12(\lambda_k^{2}+\lambda_{k-1}^{2})$; so $\mathcal U$ is finite. We may assume $\mathcal U\neq\emptyset$; let $z_0$ be the leftmost left endpoint. All the zeros lie in $[z_0,z_0+3r_0)$, since $I^{+}$ has length at most $3r_0$. Apply Lemma~\ref{lem:jensen} on $D(z_0,6r_0)$, which lies in the $6r_0$-neighborhood of $I^{+}$, with $R=3r_0$. There
\[
|G-m_k|\le\mathcal M+m_k\le\mathcal M+\tfrac32\theta^{2}\le\tfrac52\mathcal M,\qquad|G(z_0)-m_k|=m_k-\lambda_k^{2}=\tfrac12\lambda_k^{2}=\theta^{2}2^{-k-1}.
\]
So
\[
\#\mathcal U\ \le\ \log_2\Big(\frac{\frac52\mathcal M\cdot2^{k+1}}{\theta^{2}}\Big)\ \le\ \log_2\frac{8\mathcal M}{\theta^{2}}+k. \qedhere
\]
\end{proof}

\begin{corollary}[Deficits are rare, in the model]\label{cor:modelrare}
Let $\theta\in(0,1]$, $\mathcal M\ge1$ and $r_0\ge e^{2}\theta^{1/2}$, and let $I$, $I^{+}$, $g$ and $G=g^{2}$ be as in Lemma~\ref{lem:fastrare}. Let $\mathcal S\subset I$ be a measurable set of times $\sigma$ at which $g(\sigma)<\theta$ and the gap doubles: $g(\sigma+h)>2g(\sigma)$ for some $h\in(0,e^{2}g(\sigma)^{1/2}]$. Then
\[
\int_{\mathcal S}\Big(6\log\frac1{g(\sigma)}+3\Big)\,d\sigma\ \le\ 2\cdot10^{4}\,\theta^{1/2}\log_2^{2}\frac{8\mathcal M}{\theta^{2}} .
\]
\end{corollary}

\begin{proof}
Apply Lemma~\ref{lem:fastrare} with $H(\lambda)=e^{2}\lambda^{1/2}\le r_0$; every $\sigma\in\mathcal S$ lies in some $E_k$ with $k\ge0$. With $L=\log_2(8\mathcal M/\theta^{2})$, on $E_k$ the integrand is at most $5(L+k)$, and $|E_k|\le(L+k)e^{2}\theta^{1/2}2^{-k/4}$ by Lemma~\ref{lem:fastrare}. Summing over $k$ gives the bound.
\end{proof}

The corollary applies to deficits as follows. Suppose that at each time $\sigma\in I$ the near-miss is described by a linear model with gap $g(\sigma)<\theta\le10^{-5}$ that satisfies the hypotheses of Theorem~\ref{thm:model}. By Theorem~\ref{thm:model}(b), read in reverse, every deficit time lies in a set $\mathcal S$ as in the corollary. By Theorem~\ref{thm:model}(a), the weighted dissipation at a deficit is at most $6\log\frac1{g(\sigma)}+3$. So the total weighted dissipation at deficits, over the interval $I$, is $O\big(\theta^{1/2}\log^{2}\frac{\mathcal M}\theta\big)$.

\subsection{Insights from the model}\label{sec:modelgives}

Two kinds of error remain after Theorem~\ref{thm:model} and Corollary~\ref{cor:modelrare}, and the model shows both are negligible.

\emph{A bounded loss is affordable.} Even when there is no deficit, Theorem~\ref{thm:model} allows $\cD_{\rm loc}$ to fall short of $\II_{\rm loc}$ by up to $45$ at each time. Part~(a) is what makes this affordable: per unit time, the doubled core of the near-miss dissipates total curvature at rate at least $\frac32$, so the loss is at most $30$ times the dissipation in the core. The cores of distinct near-misses are disjoint. So, summed over near-misses and integrated over time, the losses are at most a constant times the curvature dissipation after the first time $r_\theta$ at which a super-flat point exists (\S\ref{sec:setting}). This is the tail $\Theta(r_\theta)$, which tends to $0$ as $\theta\to0$. In the flow this is Proposition~\ref{prop:charged} with Lemma~\ref{lem:slopes}.

\emph{The deficits are negligible.} Since $\theta=(8\bar M)^{-N}$ with $N$ chosen last and there are polynomially many windows, deficits are \emph{rare} in the sense of \S\ref{sec:step3}.

\emph{In the flow.} Theorem~\ref{thm:model}(b) becomes Proposition~\ref{prop:noopen}, and Corollary~\ref{cor:modelrare} becomes Proposition~\ref{prop:deficit}, with the squared gap holomorphic by Lemma~\ref{lem:holo}, doubling time the horizon $H(\lambda)=\lambda^{1/2}\Gamma^{-C_*}$, and $r_0=\Gamma^{-C_4}$; the condition $H\le r_0$ is $N\ge2C_4$.

\section{Degenerate near-misses and flat stretches}\label{sec:degenerate}

This section treats cases~2 and~3 of Figure~\ref{fig:cases}: points where the slope is small too. Unlike \S\ref{sec:tour}, it is an informal guide; the rigorous versions are Theorem~\ref{thm:finite} in Appendix~\ref{app:windows} and \S\ref{sec:descent}. Instead of the Dirichlet term, we use the zeros of $\psi$ continued to complex $s$, and their motion under the heat flow.

\subsection{Degenerate near-misses: zeros cross the axis}\label{sec:clusters}

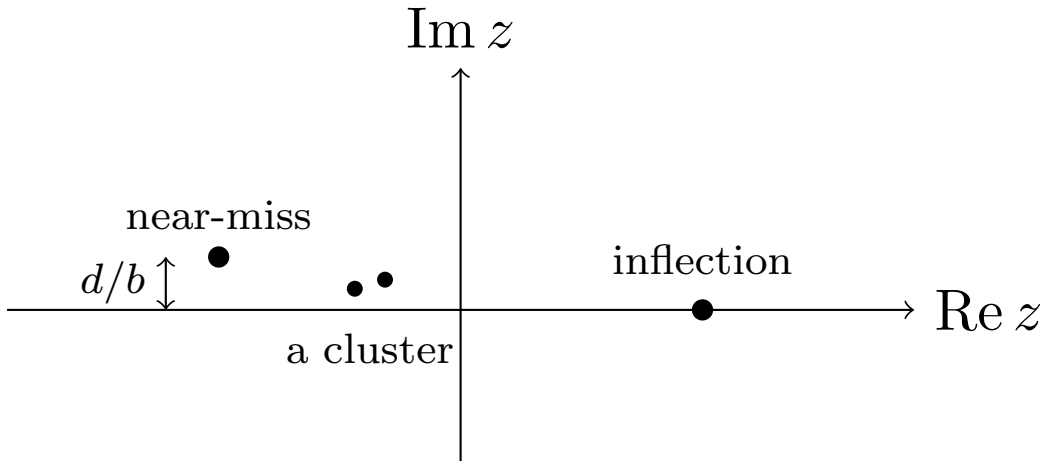
\begin{figure}[tbp]
\centering
\begin{tikzpicture}[scale=1.0]
\draw[->] (-3,0)--(3,0) node[right]{$\operatorname{Re}z$};
\draw[->] (0,-1)--(0,1.6) node[above]{$\operatorname{Im}z$};
\fill (-1.6,0.35) circle (2pt); \node[above] at (-1.6,0.4) {\scriptsize near-miss};
\draw[<->] (-1.95,0)--(-1.95,0.35); \node[left] at (-1.95,0.18) {\scriptsize $d/b$};
\fill (1.6,0) circle (2pt); \node[above] at (1.6,0.1) {\scriptsize inflection};
\fill (-0.7,0.14) circle (1.5pt); \fill (-0.5,0.2) circle (1.5pt);
\node[below] at (-0.6,-0.02) {\scriptsize a cluster};
\end{tikzpicture}
\caption{Zeros of the complexified curvature $\psi$ near the real axis: a non-degenerate near-miss, a cluster, and an inflection.}\label{fig:zeros}
\end{figure}

\emph{Near-misses are complex zeros.} The curve is real-analytic, so $\psi$ extends to a holomorphic function of complex $s$ near the real axis (Theorem~\ref{thm:AN}). Near a point, write $\psi=\phi\prod_j(s-z_j)$, with $\phi$ non-vanishing and $z_j=x_j+iy_j$. Since $\tau=\partial_s\arg\psi$,
\[
\tau=\sum_j\frac{y_j}{(s-x_j)^{2}+y_j^{2}}+\partial_s\arg\phi\qquad\text{on the real axis.}
\]
Each zero contributes a Lorentzian, positive if the zero is above the axis and negative if it is below. This gives a dictionary between the curve and the zeros of $\psi$ (Figure~\ref{fig:zeros}). A near-miss with gap $d$ and slope $b$ is a zero at height about $d/b$ above the real axis, and its torsion spike is the Lorentzian of that zero, of mass $\pi$. A degenerate near-miss is a cluster of several zeros, and an inflection is a zero on the axis. Twistedness implies, in particular, that the zeros very near the axis lie above it. So the question whether an inflection forms becomes the question whether a zero of $\psi$ reaches the real axis.

\begin{figure}[tbp]
\centering
\begin{tikzpicture}[scale=1.1]
\draw[->] (-2.6,0)--(3.0,0) node[right]{\scriptsize $\operatorname{Re}s$};
\draw[->] (0,-1.0)--(0,2.0) node[above]{\scriptsize $\operatorname{Im}s$};
\draw[thick,blue,->] (-1.8,0.8)--(-0.05,0.8);
\draw[thick,blue,->] (1.8,0.8)--(0.05,0.8);
\draw[thick,red,->] (0,0.8)--(0,1.7);
\draw[thick,red,->] (0,0.8)--(0,-0.75);
\fill[blue] (-1.8,0.8) circle (2pt); \fill[blue] (1.8,0.8) circle (2pt);
\fill (0,0.8) circle (1.5pt);
\fill[red] (0,0) circle (2pt);
\node[below] at (-1.8,0.72) {\scriptsize earlier: side by side};
\node[above left] at (-0.05,0.85) {\scriptsize collide};
\node[right,align=left] at (0.15,0.42) {\scriptsize crosses the axis:\\[-2pt]\scriptsize an inflection};
\node[right] at (0.15,-0.7) {\scriptsize later: one above, one below};
\end{tikzpicture}
\caption{Two zeros of $\psi$ near the real axis under the heat flow. They approach each other horizontally (blue), collide, and separate vertically (red), and the lower one crosses the axis. On the curve, two near-misses merge into a degenerate one, and an inflection forms soon after.}\label{fig:merge}
\end{figure}
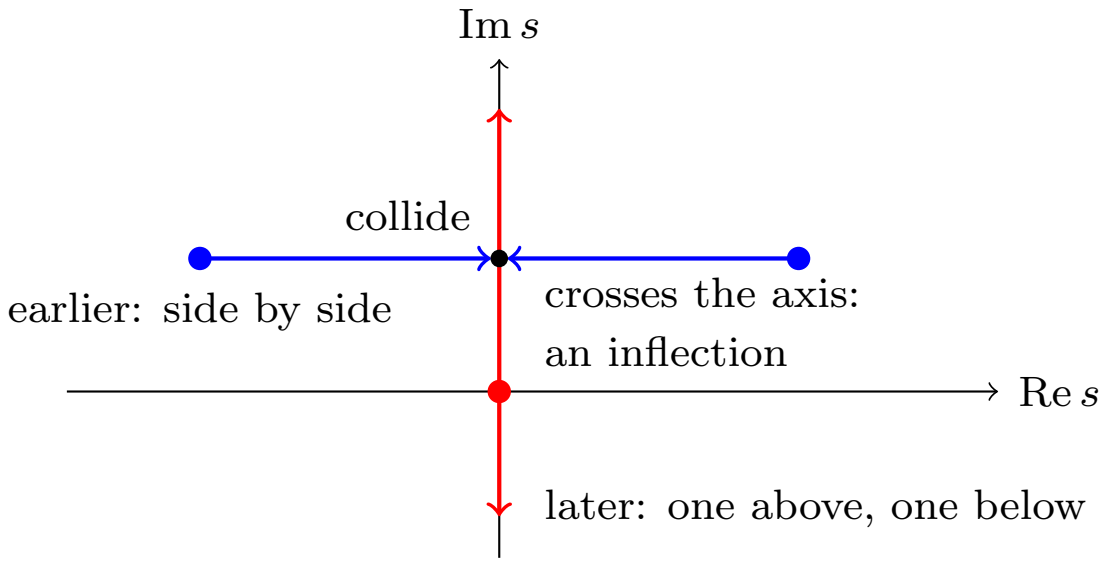

\emph{How the zeros move.} Near a cluster, $\psi$ is close to a solution of the heat equation $\psi_t=\psi_{ss}$. The zeros of a polynomial solution of $u_t=u_{ss}$ move by
\[
\dot z_j=-2\sum_{l\ne j}\frac1{z_j-z_l}.
\]
Therefore, the zeros move like interacting particles: this is the first-order rational Calogero--Moser system~\cite{Ca,Mo,CC}. Two zeros on a horizontal line attract each other, and two zeros on a vertical line repel. Forward in time, horizontal separations shrink, zeros collide, and colliding zeros leave vertically, one moving up and one moving down (Figure~\ref{fig:merge}). The centroid $c=\frac1k\sum_j z_j$ is fixed and $\sum_j(z_j-c)^{2}$ decreases at rate $2k(k-1)$, so horizontal spread is converted into vertical spread. A cluster of zeros just above the axis must therefore, after a time comparable to the square of its size, put a zero on the axis and then below it. On the curve, nearby near-misses merge into a degenerate one, and soon afterwards an inflection forms.

These dynamics are classical. Run backward in time, the same flow pushes zeros onto the real axis. This was used by de Bruijn to study the reality of the zeros of Fourier transforms~\cite{dB}. Furthermore, the equations of motion above (with the opposite sign) were used in the work of Csordas, Smith and Varga~\cite{CSV} and of Rodgers and Tao~\cite{RT} on the de Bruijn--Newman constant. This is the complex counterpart of Sturm's principle~\cite{An88}. In curve shortening, that principle limits the number of self-intersections~\cite{An91b}. Here $\psi$ has no real zeros at all, and the complex picture shows how a real zero is born: two complex zeros meet and one of them is pushed onto the axis. The self-similar solutions $z_j(t)=\sqrt{-2t}\,h_j$ of the particle system are the configurations with $h_j=2\sum_{l\ne j}1/(h_j-h_l)$, which is Stieltjes' electrostatic characterization of the zeros of the Hermite polynomial $\mathrm{He}_k$~\cite[\S6.7]{Sz}.

\emph{From polynomials to the flow.} The particle picture assumes that $\psi$ is a polynomial with known zeros. In the flow, we know only the derivatives of $\psi$ at one point and one time. So suppose that at a real point $p$ and time $0$, the derivatives $\psi,\dots,\psi^{(k-1)}$ are tiny but $\psi^{(k)}=k!\,a$ is not. Then near $(p,0)$, $\psi$ is close to $a$ times the \emph{heat polynomial} $H_k$: the solution of the heat equation that equals $(s-p)^{k}$ at time $0$. For $k=2$ it is $(s-p)^{2}+2t$, with zeros $p\pm\sqrt{-2t}$. In general, at time $-T$ the zeros of $H_k$ are the $k$ real zeros of the Hermite polynomial $\mathrm{He}_k$, scaled by $\sqrt{2T}$ and centered at $p$, and at time $+T$ they are the same numbers times $i\sqrt{2T}$ (Lemma~\ref{lem:hermite}). So they lie on the real axis at time $-T$. At time $+T$ they lie on a vertical line, and one of them is a distance of order $\sqrt T$ below the axis.

We compare $\psi$ with this polynomial both backward and forward in time. If $T$ is large compared with the square of the cluster radius, then on the scale $\sqrt T$ the error is small compared with the polynomial itself (Lemma~\ref{lem:heatpoly}). So by Rouch\'e's theorem the zeros of $\psi$ lie close to those of the polynomial. At time $-T$, $\psi$ has $k$ zeros close to the real axis and far apart. None of them is on the axis, which would be an inflection, and none is just below it: at $s=x_j$ such a zero would contribute $-1/|y_j|$ to $\tau$, which dominates everything else (Lemma~\ref{lem:horiz}), so $\tau$ would be negative there. So all of them are above the axis. At time $+T$, one zero of $\psi$ is far below the axis. The zeros stay in a fixed disc for all intermediate times (Rouch\'e again) and move continuously, so at some time in between one of them lies on the axis. That is an inflection. So, \emph{if the flow is twisted on the whole window $[-T,T]$, and $\psi,\dots,\psi^{(k-1)}$ are small at a point, then $\psi^{(k)}$ is small there too.}

The window has to be chosen with care. $T$ must be large compared with the square of the cluster radius, so that the polynomial dominates; but it must also be small, so that the next Taylor term of $\psi$, and the nonlinear terms of the equation, stay negligible on the scale $\sqrt T$. A flow that is twisted up to its singular time has room for such a window, since $\omega-t\ge1/(2M_t)$ (\S\ref{sec:growth}).

The quantitative statement is Theorem~\ref{thm:finite}. There ``$\psi^{(j)}$ is small'' means $|\psi^{(j)}|<\bar M^{-P_j}$ in suitable units, for a decreasing hierarchy of exponents $P_1>P_2>\dots$: lower derivatives must be much smaller than higher ones, so that the first derivative that is not small dominates the cluster, and the two-sided window above exists. The conclusion is that every super-flat point either has slope at least a fixed negative power of $\bar M$, so that the non-degenerate theory applies, or is \emph{flat}, meaning that $\psi$ and its first $J=3$ derivatives are all tiny.

\subsection{Flat stretches: zoom in}\label{sec:zoom}

At a flat point, $\psi$ and its first $J=3$ derivatives are all tiny. Then $\psi$ is tiny on a whole disc around the point, and we can zoom in. This subsection explains the zoom step in outline; Section~\ref{sec:descent} carries it out with all the numbers (\S\ref{sec:zoomstep}).

\emph{The disc.} In window units, if $|\psi^{(j)}|/j!\le\bar M^{-J}$ at the point for $0\le j\le J$, then Taylor's theorem and the Cauchy estimates give $|\psi|\le\varepsilon:=3\bar M^{-J}$ on the disc of radius $1/(2\bar M)$ around it. The amplitude drops by a factor of about $\bar M^{-J}$, while the length scale drops only by about $\bar M^{-1}$.

\emph{The rescaled picture.} Divide $\psi$ by $\varepsilon$, and rescale lengths by $w$ and times by $w^{2}$, where $w$ is half the radius of the disc (the other half is used up by the descent in time; \S\ref{sec:zoomstep}). The equation of Lemma~\ref{lem:intrinsic} becomes the heat equation plus terms that are multiples of the rescaled $\psi$, with the small coefficient $\eta=\varepsilon^{2}w^{2}$ (Lemma~\ref{lem:scaling}). The arguments of \S\S\ref{sec:tour}--\ref{sec:degenerate} used only this structure. For this reason \S\ref{sec:windows} proves everything once, for the class $\fE(\eta)$ of such normalized equations.

\emph{Two complications.} However, the analysis is not entirely scale-invariant, and zooming in brings two complications. The first is the weight: since $u=\hat u/(\varepsilon^{2}w)$, where hats denote rescaled quantities,
\[
\log u=\log\hat u+\Sigma,\qquad\Sigma=2\log\tfrac1\varepsilon+\log\tfrac1w .
\]
After $n$ zooms, $\Sigma_n\le4nJ\log\bar M$ (Lemma~\ref{lem:weight}), so each level costs a logarithm.

The second is time. Holomorphy in time is not a property of the local equation (Appendix~\ref{app:nagumo}); in the zoomed window it is inherited from the closed flow (Theorem~\ref{thm:AN}). But smallness of $\psi$ at one time persists only for a fraction of order $1/(J\log\Gamma)$ of the natural time scale $w^{2}$ (Lemma~\ref{lem:time}), so a zoomed window is shorter in time, by a logarithmic factor.

\emph{Zooming is affordable.} Both costs are only logarithmic, and each zoom gains a power of $\bar M$ in return. A zoom divides the amplitude of $\psi$ by about $\bar M^{J}$, but lengths only by about $\bar M$. By scaling, the weighted dissipation and the Dirichlet energy in a window are proportional to amplitude times length (Lemma~\ref{lem:scaling}), while the number of windows needed to cover the curve over a fixed time grows like $(\text{length})^{-3}$. So the most that a whole level can contribute is proportional to amplitude divided by length squared, and each zoom multiplies this by about $\bar M^{2-J}=\bar M^{-1}$. This beats the logarithm that the weight gains at each level. As a result, only the near-misses at the first few levels need the Dirichlet term, while at deep levels crude bounds suffice: errors there are \emph{deep}, in the sense of \S\ref{sec:step3}. Section~\ref{sec:zoomstep} makes this precise, and \S\ref{sec:accounting} uses it to discard everything that happens at deep levels.

\section{Normalized windows and the Window Theorem}\label{sec:windows}

This section states the near-miss theory of \S\S\ref{sec:tour}--\ref{sec:degenerate} for the flow, in normalized windows, with errors (Theorem~\ref{thm:windows}).

\subsection{Glossary}\label{sec:glossary}

Table~\ref{tab:glossary} recalls the terms of \S\S\ref{sec:windows}--\ref{sec:accounting} whose definitions are far from where they are used.
\begin{table}[tbp]
\centering\small
\renewcommand{\arraystretch}{1.15}
\begin{tabular}{>{\raggedright\arraybackslash}p{0.22\textwidth}>{\raggedright\arraybackslash}p{0.55\textwidth}>{\raggedright\arraybackslash}p{0.13\textwidth}}
\toprule
term & meaning & where\\\midrule
super-flat & $\kappa<\theta=\Gamma^{-N}$, below every polynomially small quantity & Def.~\ref{def:superflat}\\
hierarchy; flat & exponents $P_1>P_2>P_3$, $N_0'$ as in Thm.~\ref{thm:windows}(d); at a point: $|\partial_\xi^{j}\psi|<\Gamma^{-P_j}$ for $j=1,2,3$ & \S\ref{sec:windowthm}\\
level, own level & the scale at which a point is seen; the first level at which it is not flat & \S\ref{sec:descent}\\
regular, moderate, flat at level $n$ & the trichotomy of Thm.~\ref{thm:windows}(d) in a level-$n$ window & Def.~\ref{def:types}\\
super-flat at level $n$ & $\hat\kappa_n<\Gamma^{-N}$ & \S\ref{sec:arcs9}\\
charged minimum; charging arc $\cA(q)$; Dirichlet arc; leftover point & a super-flat local minimum that is regular at its own level; its monotone arc at that level, where its $\II$ is charged; where its $\cD$ is collected; a super-flat point in no charging arc & Def.~\ref{def:arcs}\\
absorbed, rare, deep & the three ways in which an error term is negligible & \S\ref{sec:step3}\\
cell & a space--time box small enough to lie in one window & Lem.~\ref{lem:cells}\\
\bottomrule
\end{tabular}
\caption{Glossary of the terms used in \S\S\ref{sec:windows}--\ref{sec:accounting}.}\label{tab:glossary}
\end{table}

\subsection{The class $\fE(\eta)$}\label{sec:class}

A normalized window is the rescaled complexified curvature of a piece of the flow (Lemma~\ref{lem:scaling}); $\psi^*$ continues $\bar\psi$, $\nu$ is the arclength speed of the material coordinate $\xi$, $\varpi$ is the gauge term of Lemma~\ref{lem:intrinsic}, and $\eta=\varepsilon^2w^2$ measures the nonlinearity.

Fix a large parameter $\Gamma\ge2$.

\begin{definition}[Normalized window]\label{def:window}
Let $0\le\eta\le1$ and $\hat T\in[1/(300\log\Gamma),1]$, with $\eta\hat T\le\frac1{45}$. A \emph{normalized window} is a quadruple $(\psi,\psi^{*},\nu,\varpi)$ of holomorphic functions on $\hat U=D(0,1)\times D(0,\hat T)$, in the variables $(\xi,\sigma)$, with the following properties.
\begin{enumerate}[label=(W\arabic*)]
\item\label{W1} \emph{Real structure.} $\psi^{*}(\xi,\sigma)=\overline{\psi(\bar\xi,\bar\sigma)}$, and $\nu,\varpi$ are real at real points.
\item\label{W2} \emph{Bounds and normalization.} $|\psi|,|\psi^{*}|\le3$ on $\hat U$, $\nu(\cdot,0)\equiv1$, and $\varpi(0,\cdot)\equiv0$.
\item\label{W3} \emph{The system.}
\[
\psi_\sigma=\nu^{-2}\psi_{\xi\xi}-\nu^{-3}\nu_\xi\psi_\xi+\eta(\psi\psi^{*}+i\varpi)\psi,\qquad\nu_\sigma=-\eta\psi\psi^{*}\nu,\qquad\varpi_\xi=\tfrac1{2i}(\psi^{*}\psi_\xi-\psi\psi^{*}_\xi).
\]
\item\label{W4} \emph{Twistedness.} At real points, $\psi\ne0$ and $\operatorname{Im}(\bar\psi\psi_\xi)>0$.
\end{enumerate}
We write $\fE(\eta)$ for the class of normalized windows with parameter $\eta$.
\end{definition}

\emph{Real quantities.} At real points we use arclength $s$, with $ds=\nu\,d\xi$. Inside a window we write the curvature quantities without hats:
\[
\kappa=|\psi|,\quad\zeta=\operatorname{Im}(\bar\psi\,\partial_{s}\psi),\quad\tau=\zeta/\kappa^{2},\quad u=\tau/\kappa^{2},\quad B=\partial_{s}\log\tau .
\]
By Lemma~\ref{lem:intrinsic}, these are the curvature quantities of a twisted curve shortening flow. Hats appear only when a window is obtained by rescaling a flow (Lemma~\ref{lem:scaling}, and \S\S\ref{sec:descent}--\ref{sec:accounting}); there they distinguish the window's quantities from those of the original flow.

\emph{Bounds.} By \ref{W2} and \ref{W3},
\[
|\nu-1|\le e^{9\eta|\sigma|}-1\le e^{1/5}-1<\tfrac14 .
\]
Cauchy estimates~\cite{Ah} on polydiscs of radii $(\frac12,\frac12\hat T)$ give, on $\hat U_{1/2}:=D(0,\frac12)\times D(0,\frac12\hat T)$,
\[
|\partial_\xi^{j}\partial_\sigma^{l}\psi|\le3\cdot2^{j}j!\,2^{l}l!\,\hat T^{-l}\le C_{j,l}(300\log\Gamma)^{l},
\]
and similarly for $\nu$ and, on a slightly smaller polydisc, for $\varpi$. We fix universal constants $\hat A_1$ and $\hat A_3$ bounding $|\partial_{s}\psi|$ and $|\partial_{s}^{3}\psi|$ at real points of $\hat U_{1/2}$, and one constant $\hat A_2\ge\max(1,8\hat A_1)$ that bounds $|\partial_{s}^{2}\psi|$ there. In particular every slope $b=|\partial_{s}\psi|$ satisfies $b\le\hat A_2/8$, and $\zeta=\operatorname{Im}(\bar\psi\,\partial_s\psi)\le\hat A_1\kappa$, so that $u=\zeta/\kappa^{4}\le\hat A_1/\kappa^{3}$.

\emph{Convention.} In this section and in Appendix~\ref{app:windows}, $\pp$ denotes any quantity bounded by $C\Gamma^{C}$, where $C$ depends only on the exponent $P$ of the statement at hand. It never depends on $N$. Note $(300\log\Gamma)^{l}\le\pp$. Remark~\ref{rem:pp} lists where these factors come from.

\begin{lemma}[Scaling]\label{lem:scaling}
Let $\psi$ be the complex curvature of a curve shortening flow. Suppose it is written in a material coordinate $x$ that is arclength at time $t_c$, with the gauge $\varpi(x_c,\cdot)=0$, and suppose it extends holomorphically to $D(x_c,w)\times D(t_c,w^{2}\hat T)$ with $|\psi|,|\psi^{*}|\le3\varepsilon$ there. Put
\[
\hat\psi(\xi,\sigma)=\varepsilon^{-1}\psi(x_c+w\xi,\ t_c+w^{2}\sigma),\qquad\hat\nu=\nu(x_c+w\xi,t_c+w^{2}\sigma),\qquad\hat\varpi=\varepsilon^{-2}\varpi(x_c+w\xi,t_c+w^{2}\sigma).
\]
Then $(\hat\psi,\hat\psi^{*},\hat\nu,\hat\varpi)$ satisfies \ref{W1}--\ref{W3} with $\eta=\varepsilon^{2}w^{2}$. It also satisfies \ref{W4} if the flow is twisted.

At real points we have
\[
\kappa=\varepsilon\hat\kappa,\qquad\tau=\hat\tau/w,\qquad u=\frac{\hat u}{\varepsilon^{2}w},\qquad B=\hat B/w,\qquad|\partial_s\psi|=\frac\varepsilon w|\partial_{\hat s}\hat\psi|,
\]
\[
\kappa\tau^{2}\ds=\frac\varepsilon w\hat\kappa\hat\tau^{2}d\hat s,\qquad\kappa B^{2}\ds=\frac\varepsilon w\hat\kappa\hat B^{2}d\hat s,\qquad dt=w^{2}d\sigma .
\]
Consequently, for any region $R$ of real space--time and its image $\hat R$,
\[
\iint_R\kappa\tau^{2}(\log u-2)^{+}\le\varepsilon w\iint_{\hat R}\hat\kappa\hat\tau^{2}\big((\log\hat u-2)^{+}+\Sigma^{+}\big),\qquad\iint_R\kappa B^{2}=\varepsilon w\iint_{\hat R}\hat\kappa\hat B^{2},
\]
where $\Sigma=2\log\frac1\varepsilon+\log\frac1w$.
\end{lemma}

\begin{proof}
Substitute $\psi=\varepsilon\hat\psi$, $s=w\hat s$ and $t=w^{2}\sigma$ into~\eqref{eq:intrinsic}. Since $\zeta=(\varepsilon^{2}/w)\hat\zeta$, we get $\varpi=\varepsilon^{2}\hat\varpi$. The cubic term, the gauge term and the $\nu$-equation all acquire the factor $w^{2}\varepsilon^{2}$. The real identities follow from $\tau=\zeta/\kappa^{2}$.
\end{proof}

\subsection{Near-misses and their arcs}\label{sec:nmarcs}

\emph{Morse minima.} Call a strict local minimum $p$ of $\kappa$ \emph{Morse} if $\partial_s^{2}\kappa^{2}(p)>0$; it persists by the implicit function theorem, as a family $p(t')$, and its \emph{gap at time $t'$} is $g(t')=\kappa(p(t'),t')$.

The intervals on which $\kappa$ increases away from distinct minima cannot overlap. This real-variable fact, about a single time, is used both inside one window (Lemma~\ref{lem:arc}(d)) and across windows of very different sizes (\S\ref{sec:arcs9}).

\begin{lemma}[Disjoint monotone intervals]\label{lem:disjointarcs}
At a fixed time, let $q\ne q'$ be local minima of $\kappa$, and let $I\ni q$ and $I'\ni q'$ be intervals on which $\kappa$ is strictly increasing in the distance to $q$, respectively to $q'$. Then $I$ and $I'$ meet at most in an endpoint. In particular, if $I=\{|s-q|\le\ell\}$ and $I'=\{|s-q'|\le\ell'\}$, then $|q-q'|\ge\max(\ell,\ell')$.
\end{lemma}

\begin{proof}
Neither minimum can be interior to the other's interval, and on a common open subinterval of $(q,q')$, $\kappa$ would be both increasing and decreasing.
\end{proof}

Fix an exponent $P\ge1$. The Window Theorem, and the near-miss lemmas of Appendix~\ref{app:windows}, concern a minimum of the following kind.
\begin{itemize}
\item[(NM)] A normalized window is given. $\sigma_0$ is a real time with $|\sigma_0|\le\hat T/4$. $q$ is a real local minimum of $\kappa(\cdot,\sigma_0)$ with $|q|\le\frac14$, slope $b:=|\partial_{s}\psi(q,\sigma_0)|\ge\Gamma^{-P}$, and gap $d:=\kappa(q,\sigma_0)\le\Gamma^{-N}$.
\end{itemize}
Here $N\ge N(P)$ and $\Gamma\ge\Gamma_0(P,N)$ are large. By Lemma~\ref{lem:arc}, $q$ is a Morse minimum with monotone arc of radius $\ell=b/(4\hat A_2)$. Put
\[
\cL=\log\tfrac1d,\qquad \mathfrak h=d^{1/2}\Gamma^{-C_*},
\]
where $C_*=P+C_{\mathfrak h}$, with $C_{\mathfrak h}$ a universal constant fixed in \S\ref{sec:lin}. The time $\mathfrak h$ is the \emph{horizon}: the time over which the model of \S\ref{sec:opening} is accurate. Given a threshold $\theta\in[d,\Gamma^{-N}]$, define the \emph{local integrals}
\[
\II_{\rm loc}=\int_{I^{\theta}_q}\kappa\tau^{2}(\log u-2)^{+}ds,\qquad\cD_{\rm loc}=\int_{|s-q|\le \mathfrak h^{1/2}}\kappa B^{2}ds,
\]
where $I^{\theta}_q$ is the component of $\{\kappa(\cdot,\sigma_0)<\theta\}$ containing $q$. By Lemma~\ref{lem:arc}(b), $I^{\theta}_q\subset\{|s-q|<2\theta/b\}$, which lies well inside the monotone arc.

Compared with Definition~\ref{def:deficit}, $\cD_{\rm loc}$ is collected out to $\mathfrak h^{1/2}$ rather than $e\,d^{1/4}$.

\emph{The allowed loss and deficits.} Deficits are measured against an \emph{allowed loss} $C_3b\log\Gamma$, with
\[
C_3=C_3(P)=8P+4C_*+9 .
\]
It is small against $\II_{\rm loc}\approx6b\cL$, since $\cL\ge N\log\Gamma$. Given a threshold $\theta$, a minimum as in (NM) with gap $d<\theta$ is a \emph{deficit} if
\[
\II_{\rm loc}-\cD_{\rm loc}>C_3b\log\Gamma,
\]
with the local integrals formed with $\theta$.

\begin{remark}[A coincidence at the $d^{1/4}$ scale]\label{rem:quarter}
There are two seemingly unrelated exponents that happen to coincide and this ends up playing a crucial role in the argument. The first comes from the entropy. By the eight-against-six count of \eqref{eq:modelII} and \eqref{eq:modelD}, the Dirichlet term collected out to distance $\ell$ dominates the weighted dissipation once
\[
8b\log\frac{b\ell}{d}\ \ge\ 6b\log\frac1d,\qquad\text{that is, once}\qquad \ell\gtrsim d^{1/4}.
\]
The second comes from the flow. The linear model is accurate only while the coupling between the in-plane and out-of-plane parts, which is of order $h^{2}$ after time $h$, stays below the gap (Lemma~\ref{lem:lin}). So it is accurate up to times $h\approx d^{1/2}$, and over such times the heat flow sees distances up to $h^{1/2}\approx d^{1/4}$.

These two scales agree to leading order. If the entropy instead needed the Dirichlet term out to distance $d^{\alpha}$ with $\alpha<\frac14$, the errors would be a factor $d^{\alpha-1/4}$ and the argument would fail. At present this agreement appears to be a fortuitous coincidence and we do not know whether a deeper reason connects the two.
\end{remark}

\subsection{The Window Theorem}\label{sec:windowthm}

The following statement is the main interface between the local theory and the global argument of \S\S\ref{sec:descent}--\ref{sec:accounting}. (The global argument also uses the window bounds $\hat A_1,\hat A_2$ of \S\ref{sec:class}, the horizon $\mathfrak h$, and Lemma~\ref{lem:arc} directly.)

In the applications, $P=P_1$.

Part (d) does not involve $P$ or $N$. It uses instead a \emph{hierarchy}: exponents $P_1>P_2>P_3$ and $N_0'$ with
\[
P_1\ge2P_2+C^{\rm fin},\qquad P_2\ge2P_3+C^{\rm fin},\qquad N_0'\ge4P_2+C^{\rm fin},
\]
where $C^{\rm fin}$ is a universal constant. Relative to a hierarchy, a real point $p$ is \emph{flat} if $|\partial_\xi^{j}\psi(p,0)|<\Gamma^{-P_j}$ for $j=1,2,3$.

\begin{theorem}[Window Theorem]\label{thm:windows}
Let $P\ge1$. There are $N(P)$ and $C_5=C_5(P)$ such that, if $N\ge N(P)$ and $\Gamma\ge\Gamma_0(P,N)$, the following hold in every normalized window, at real points with $|\xi|\le\frac18$ and real times with $|\sigma|\le\hat T/8$.
\begin{enumerate}[label=(\alph*)]
\item \emph{Monotone arcs.} Let $x$ have slope $\beta>0$ and $\kappa(x)<\beta^{2}/(32\hat A_2)$. Then $x$ lies within distance $2\kappa(x)/\beta$ of a Morse minimum $q$, with slope $b_q\ge\beta/2$ and $\kappa\le\kappa(x)$ between $x$ and $q$. On the \emph{monotone arc} $|s-q|\le\ell_q:=b_q/(4\hat A_2)$, $\kappa$ is strictly increasing in $|s-q|$, and $\kappa\ge\frac78b_q|s-q|$. The monotone arcs of two distinct such minima meet at most in an endpoint. So an interval of length $1$ contains at most $4\hat A_2/b_0$ such minima with $b_q\ge b_0$.
\item \emph{Static bounds.} Let $q$ be a local minimum with gap $d$ and slope $b$, where $d<b^{2}/(32\hat A_2)$. Then its monotone arc dissipates at most $40\,b$. If moreover $d\le b^{4}/(10^{5}\hat A_2^{2})$, which holds for every minimum as in (NM), then its doubled core dissipates at least $1.5\,b$:
\[
\int_{|s-q|\le\ell_q}\kappa\tau^{2}\ds\ \le\ 40\,b,\qquad\int_{|s-q|\le2d/b}\kappa\tau^{2}\ds\ \ge\ 1.5\,b .
\]
If $q$ is as in (NM), then for every threshold $\theta\in[d,\Gamma^{-N}]$,
\[
\II_{\rm loc}\ \le\ 6b\cL+2b\log^{+}b+2b .
\]
\item \emph{Deficits are rare.} Let $\theta\in[\Gamma^{-N-1},\Gamma^{-N}]$. Then
\[
\int_{-\hat T/8}^{\hat T/8}\ \sum_{q\text{ a deficit at time }\sigma}\II_{\rm loc}(q,\sigma)\,d\sigma\ \le\ \Gamma^{C_5}N^{2}\theta^{1/2}.
\]
\item \emph{No finite-order degeneracy.} Fix a hierarchy, and let $\Gamma$ be large depending on it. At the central time $\sigma=0$, every point $p$ with $\kappa(p)<\Gamma^{-N_0'}$ either has slope $|\partial_\xi\psi(p,0)|\ge\Gamma^{-P_1}$ or is flat.
\end{enumerate}
\end{theorem}

The constants do not depend on $\eta\in[0,1]$, which enters only through the condition $\eta\hat T\le\frac1{45}$ in the definition of a window. Two further constants enter the proof but not the statement. The exponent $C_*$ of the horizon enters through $C_3=8P+4C_*+9$. The exponent $C_4$ of the radius of the Jensen discs in the proof of (c) enters only through the requirement $N(P)\ge2C_4$.

\subsection{How the Window Theorem is proved}\label{sec:howproved}

The proof is in Appendix~\ref{app:windows}. Each part makes one model of \S\ref{sec:tour} rigorous (Table~\ref{tab:howproved}).
\begin{table}[tbp]\small
\centering
\renewcommand{\arraystretch}{1.2}
\begin{tabular}{>{\raggedright\arraybackslash}p{0.2\textwidth}>{\raggedright\arraybackslash}p{0.42\textwidth}>{\raggedright\arraybackslash}p{0.3\textwidth}}
\toprule
part & model in \S\ref{sec:tour} & lemmas\\\midrule
(a) monotone arcs & the V-shaped minimum (Figure~\ref{fig:nearmiss}) & Lemma~\ref{lem:arc}\\
(b) static bounds & Proposition~\ref{prop:model}, Lemma~\ref{lem:corebound} & Lemma~\ref{lem:static}\\
(c) deficits are rare & Theorem~\ref{thm:model} (Proposition~\ref{prop:modelstatic}, Lemmas~\ref{lem:flank}, \ref{lem:futuregap}, \ref{lem:norise}), Lemmas~\ref{lem:jensen} and~\ref{lem:fastrare}, Corollary~\ref{cor:modelrare} (\S\ref{sec:rare}) & Lemmas~\ref{lem:recentre}, \ref{lem:lin}, \ref{lem:parity}, \ref{lem:modelwindow}, \ref{lem:window}, \ref{lem:static}(ii), Proposition~\ref{prop:noopen}; Lemma~\ref{lem:holo}, Proposition~\ref{prop:deficit}\\
(d) no finite-order degeneracy & clusters of zeros (\S\ref{sec:clusters}) & Lemmas~\ref{lem:hermite}--\ref{lem:horiz}, Theorem~\ref{thm:finite}\\
\bottomrule
\end{tabular}
\caption{The four parts of the Window Theorem, the models of \S\ref{sec:tour} and~\S\ref{sec:clusters} that they make rigorous, and the lemmas of Appendix~\ref{app:windows} that prove them.}\label{tab:howproved}
\end{table}

Three ingredients go beyond the models: \emph{recentering} a near-miss in a smaller window (Lemma~\ref{lem:recentre}); the \emph{horizon} $\mathfrak h$, beyond which the coupling of the in-plane and out-of-plane parts is no longer negligible against the gap (Lemma~\ref{lem:lin}); and \emph{parity} (Lemma~\ref{lem:parity}).

\section{Windows at every scale}\label{sec:descent}

\begin{figure}[ht]
\centering
\begin{tikzpicture}[scale=1.0]
\draw (0,0) rectangle (8,3); \node[anchor=north west] at (0,3) {\small level $0$: length $w_0\sim\Gamma^{-1/2}$};
\draw (2.5,0.35) rectangle (6.5,2.3); \node[anchor=north west] at (2.5,2.3) {\small level $1$: length $w_1=w_0/(4\Gamma)$};
\draw (3.6,0.55) rectangle (5.4,1.55); \node[anchor=north west] at (3.6,1.55) {\scriptsize level $2$};
\fill (4.5,0.8) circle (1.5pt); \node[right] at (4.55,0.8) {\scriptsize $x$};
\end{tikzpicture}
\caption{The descent, schematically (not to scale): a flat point $x$ is seen in nested windows. Each zoom divides lengths by $4\Gamma$ and the amplitude of $\psi$ by $\Gamma^{J}/3$, from $\varepsilon_0\sim\Gamma^{1/2}$ at level~$0$; in its own normalization every window has amplitude at most~$3$. The own level of $x$ is the first level at which it is not flat.}\label{fig:levels}
\end{figure}
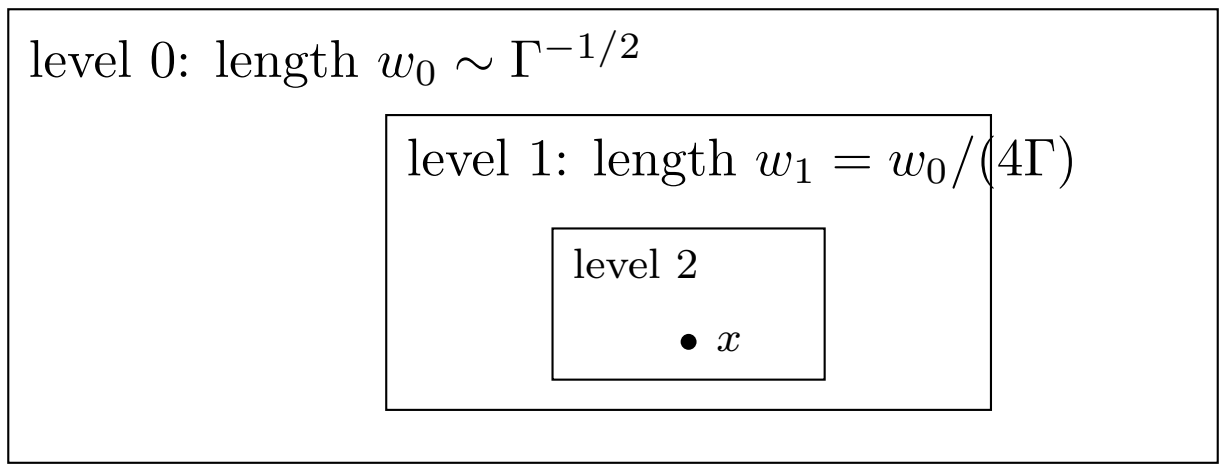

The Window Theorem applies in any normalized window. This section builds the windows to which it is applied, at a sequence of scales called \emph{levels}, following the zoom of \S\ref{sec:zoom}. At level~$0$ every point has a window, of the size given by the curvature bound. At a flat point we zoom in and obtain a window at level~$1$, in which the amplitude of $\psi$ is smaller by a factor of about $\Gamma^{J}$ and lengths are smaller by about $\Gamma$; and so on (Figure~\ref{fig:levels}). This is a stopping-time construction across scales, of the kind used in the corona decompositions of David and Semmes~\cite{DS}: one descends until flatness fails, and the stopping level is the point's \emph{own level}.

Section~\ref{sec:accounting} uses three facts from this section. Every point at a relevant time has an own level, at which it is regular or moderate (Lemma~\ref{lem:assign}). At level~$n$ the weight $\log u$ is shifted by at most $4nJ\log\Gamma$ (Lemma~\ref{lem:weight}). And the most that a whole level can contribute to $\II$ or $\cD$ falls by a factor $48/\Gamma$ from one level to the next~\eqref{eq:costfactor}. The routine lemmas are proved in Appendix~\ref{app:levels}.

\subsection{Setting}\label{sec:setting}

From now on the flow is assumed twisted on $[0,\omega)$. Fix a record time $t_*$ and put $\Gamma:=8\bar M_{t_*}$. Since $\log\Gamma=\log\bar M_{t_*}+\log8$, the two are interchangeable inside $o(\log\bar M_{t_*})$. By~\eqref{eq:growthbound},
\[
\kappa^{2}\le\Gamma\quad\text{on }[0,t_*+3.5/\Gamma],\qquad\omega-t_*\ge\frac1{2\bar M_{t_*}}=\frac4{\Gamma}.
\]
The super-flat threshold is $\theta=\Gamma^{-N}$, which is $\theta_{t_*}$ of Definition~\ref{def:superflat}; the exponent $N$ is fixed in \S\ref{sec:proof}.

Let $r_\theta$ be the first time at which $\min\kappa<\theta$. Since $\kappa$ is bounded below on compact subintervals of $[0,\omega)$, $r_\theta\to\omega$ as $t_*\to\omega$. In particular $r_\theta\ge3/\Gamma$ for $t_*$ close to $\omega$, and $\Theta(r_\theta)\to0$. Super-flat points (at real space--time points) therefore occur only at times in $[r_\theta,t_*]$. All windows below are centered at times in $[2/\Gamma,t_*+2/\Gamma]$.

In \S\S\ref{sec:descent}--\ref{sec:accounting} and Appendix~\ref{app:levels}, $\pp$ denotes a quantity bounded by $C\Gamma^{C}$, with $C$ independent of $N$. This is the convention of \S\ref{sec:windows}, except that $C$ may now also depend on $\omega$, $L_0$ and the exponents fixed before $N$.

\subsection{Levels}\label{sec:levels}

On $[0,t_*+3.5/\Gamma]$ we have $\kappa\le\Gamma^{1/2}$, so Theorem~\ref{thm:AN}, with its constants $c_0$ and $C_0$, gives holomorphy on polydiscs of radius $c_0\Gamma^{-1/2}$ in space and $c_0\Gamma^{-1}$ in time, with $|\psi|\le C_0\Gamma^{1/2}$. This fixes the scale of level~$0$. Here $J=3$ is the flatness order of \S\ref{sec:zoom}; we keep the letter $J$ to show where it enters.

\begin{definition}[Level data]\label{def:levels}
Put $\varepsilon_0=\max(1,C_0/3)\,\Gamma^{1/2}$ and $w_0=c_0\Gamma^{-1/2}$, and for $n\ge0$
\[
\varepsilon_{n+1}=3\Gamma^{-J}\varepsilon_n,\qquad w_{n+1}=\frac{w_n}{4\Gamma}.
\]
Put $T_n=\hat T_nw_n^{2}$, where $\hat T_0=1$ and $\hat T_n=1/(100J\log\Gamma)$ for $n\ge1$. Let $(x,t)$ be real, and use as material coordinate the arclength at time $t$, with the gauge $\varpi(x,\cdot)=0$. A \emph{level-$n$ polydisc} around $(x,t)$ is $D(x,w_n)\times D(t,T_n)$, provided $\psi,\psi^{*}$ extend holomorphically to it with $|\psi|,|\psi^{*}|\le3\varepsilon_n$.
\end{definition}

For $\Gamma$ large, $\varepsilon_n,w_n\le1$ when $n\ge1$; and $\varepsilon_n\ge\Gamma^{-nJ}$ for all $n$, since $\varepsilon_0\ge1$. The time radius shrinks by a logarithmic factor at the first zoom and then scales like $w_n^{2}$; the logarithm comes from the descent in time (Lemma~\ref{lem:time}).

At a real point, the normalized curvature and derivatives at level $n$ are
\[
\hat\kappa_n=\kappa/\varepsilon_n,\qquad|\partial_\xi^{j}\hat\psi_n|=(w_n^{j}/\varepsilon_n)\,|\partial_s^{j}\psi|\quad\text{at the center time}.
\]
They depend only on $(\varepsilon_n,w_n)$, not on the center of the polydisc. So we may speak of the normalized quantities of a point at level $n$ whenever it has some level-$n$ polydisc. Whether it has one depends on the point.

Every point at a time in $[2/\Gamma,t_*+2/\Gamma]$ has a level-$0$ polydisc (Lemma~\ref{lem:level0}). By Lemma~\ref{lem:scaling} with $(\varepsilon,w,\hat T)=(\varepsilon_n,w_n,\hat T_n)$, each level-$n$ polydisc normalizes to a window in $\fE(\eta_n)$, where $\eta_n=\varepsilon_n^{2}w_n^{2}$. The product $\varepsilon_nw_n$ decreases with $n$. Shrinking $c_0$ if necessary, we may assume $\eta_0=\max(1,C_0/3)^{2}c_0^{2}\le\frac1{45}$, so the condition $\eta\hat T\le\frac1{45}$ of Definition~\ref{def:window} holds at every level. Since the Window Theorem is uniform in $\eta$, one set of constants, those at $P=P_1$ (\S\ref{sec:ownlevel}), serves at every level.

\subsection{One zoom step}\label{sec:zoomstep}

A point $x$ is \emph{$\Gamma^{-J}$-flat} in a level-$n$ polydisc around it if
\[
|\partial_\xi^{j}\hat\psi_n(x)|/j!\le\Gamma^{-J}\qquad\text{for }0\le j\le J .
\]
The next lemma is proved in Appendix~\ref{app:levels}, from Lemmas~\ref{lem:space} and~\ref{lem:time}.

\begin{lemma}[One step of the descent]\label{cor:descend}
Let $U$ be a level-$n$ polydisc around $(x,t)$, and suppose that $x$ is $\Gamma^{-J}$-flat in it. Then there is a level-$(n+1)$ polydisc around $(x,t)$.
\end{lemma}

\begin{lemma}[Weight shift]\label{lem:weight}
For $n\ge1$, the shift $\Sigma_n=2\log\frac1{\varepsilon_n}+\log\frac1{w_n}$ of Lemma~\ref{lem:scaling} satisfies $0\le\Sigma_n\le4nJ\log\Gamma$. For $n=0$ it is negative.
\end{lemma}

Finally, we bound how much a whole level can contribute. By Lemma~\ref{lem:scaling}, a real space--time integral of the weighted dissipation or of the Dirichlet energy over a region of a level-$n$ window is $\varepsilon_nw_n$ times its normalized value, up to the weight shift. The space--time region $\gamma\times[0,\omega)$ is covered by $C\omega L_0/(w_nT_n)$ cells of a single window each (Lemma~\ref{lem:cells}). So if a normalized integral is at most $A$ per cell and per unit of normalized time, the whole of level $n$ contributes at most $C\omega L_0A\,\varepsilon_n/w_n^{2}$. The factor $\varepsilon_n/w_n^{2}$ decays geometrically:
\begin{equation}\label{eq:costfactor}
\frac{\varepsilon_n}{w_n^{2}}=(48\Gamma^{2-J})^{n}\,\frac{\varepsilon_0}{w_0^{2}}\ \le\ C\Gamma^{3/2}\Big(\frac{48}{\Gamma}\Big)^{n}.
\end{equation}

\subsection{Own levels}\label{sec:ownlevel}

Fix a hierarchy $P_1>P_2>P_3$, $N_0'$ as in \S\ref{sec:windowthm}, and assume in addition that
\[
P_3\ge J\qquad\text{and}\qquad N_0'\ge4P_1+C,
\]
where $C$ is a universal constant. The first condition lets flat points be zoomed (below). The second makes the charged minima of \S\ref{sec:arcs9} Morse minima with long charging arcs whose cores dissipate (Lemma~\ref{lem:slopes}), and it is used again in Lemma~\ref{lem:hyst}.

\begin{definition}[Types at a level]\label{def:types}
Let $x$ be real at time $t$, and suppose there is a level-$m$ polydisc around $(x,t)$. At level $m$, we say $x$ is:
\begin{itemize}
\item \emph{moderate} if $\hat\kappa_m(x)\ge\Gamma^{-N_0'}$;
\item \emph{regular} if $\hat\kappa_m(x)<\Gamma^{-N_0'}$ and $|\partial_\xi\hat\psi_m(x)|\ge\Gamma^{-P_1}$;
\item \emph{flat} if $\hat\kappa_m(x)<\Gamma^{-N_0'}$ and $|\partial_\xi^{j}\hat\psi_m(x)|<\Gamma^{-P_j}$ for $1\le j\le J$.
\end{itemize}
\end{definition}

So $x$ is, quantitatively, a zero of $\hat\psi_m$ of order $0$, $1$ or more than $J$ (compare~\cite{DF,CN}), and Theorem~\ref{thm:windows}(d) says that in a twisted flow there is no other case. A flat point is $\Gamma^{-J}$-flat, since $P_j\ge P_3\ge J$ and $N_0'\ge4P_1\ge J$, so Lemma~\ref{cor:descend} applies to it.

\begin{lemma}[Own level]\label{lem:assign}
Let $x$ be real at a time $t\in[3/\Gamma,t_*]$, with $\kappa(x,t)>0$. Then there is a least $n=n(x)\ge0$ such that there are level-$m$ polydiscs around $(x,t)$ for all $m\le n$, $x$ is flat at each level $m<n$, and $x$ is regular or moderate at level $n$. We call $n(x)$ the \emph{own level} of $x$.
\end{lemma}

\begin{proof}
There is a level-$0$ polydisc around $(x,t)$, by Lemma~\ref{lem:level0}. At level $m$, if $x$ is not moderate, then Theorem~\ref{thm:windows}(d), applied at the center of the level-$m$ window (\S\ref{sec:levels}), shows that $x$ is regular or flat. If it is flat, Lemma~\ref{cor:descend} gives a level-$(m+1)$ polydisc. The descent stops: flatness at level $m$ requires $\kappa(x)<\varepsilon_m\Gamma^{-N_0'}$, while $\kappa(x)>0$ and $\varepsilon_m\to0$.
\end{proof}

\section{The accounting, and the proof of the main theorem}\label{sec:accounting}

We now prove~\eqref{eq:goal}. We work in the setting of \S\ref{sec:setting}, with the levels of \S\ref{sec:levels} and the hierarchy of \S\ref{sec:ownlevel}.

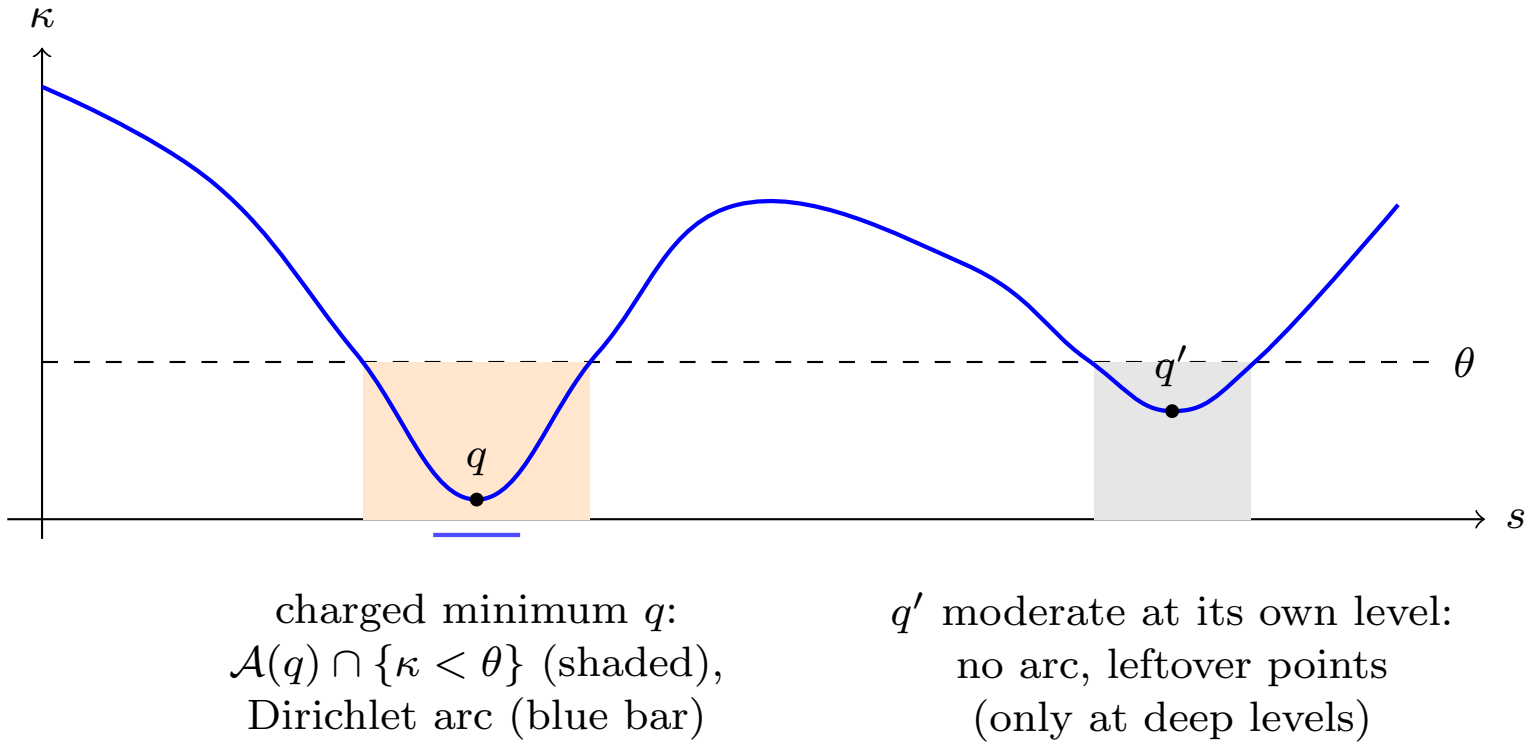
\begin{figure}[tbp]
\centering
\begin{tikzpicture}[x=1.15cm,y=1.3cm]
\draw[->] (-0.2,0)--(8.3,0) node[right]{\scriptsize $s$};
\draw[->] (0,-0.1)--(0,2.4) node[above]{\scriptsize $\kappa$};
\draw[dashed] (0,0.8)--(8,0.8) node[right]{\scriptsize $\theta$};
\fill[orange!20] (1.85,0)--(1.85,0.8)--(3.15,0.8)--(3.15,0)--cycle;
\draw[blue!70,thick] (2.25,-0.08)--(2.75,-0.08);
\fill[gray!20] (6.05,0)--(6.05,0.8)--(6.95,0.8)--(6.95,0)--cycle;
\draw[thick,blue] plot[smooth,tension=0.7] coordinates {(0,2.2)(1,1.7)(1.8,0.85)(2.5,0.1)(3.2,0.85)(4,1.6)(5.3,1.3)(6,0.82)(6.5,0.55)(7,0.82)(7.8,1.6)};
\fill (2.5,0.1) circle (1.3pt); \node[above] at (2.5,0.12) {\scriptsize $q$};
\fill (6.5,0.55) circle (1.3pt); \node[above] at (6.5,0.57) {\scriptsize $q'$};
\node[align=center,font=\scriptsize] at (2.5,-0.75) {charged minimum $q$:\\ $\cA(q)\cap\{\kappa<\theta\}$ (shaded),\\ Dirichlet arc (blue bar)};
\node[align=center,font=\scriptsize] at (6.5,-0.75) {$q'$ moderate at its own level:\\ no arc, leftover points\\ (only at deep levels)};
\end{tikzpicture}
\caption{The charging rule at one time, schematically; the dashed line is the super-flat threshold $\theta$. The Dirichlet arc is much shorter than the charging arc. Leftover points sit at deep levels (Lemma~\ref{lem:hyst}), so the right-hand picture is at a much smaller scale than the left.}\label{fig:charges}
\end{figure}

The Window Theorem compares $\II$ with $\cD$ near a single near-miss, in a single window. To add these comparisons up over the curve, over the times $[r_\theta,t_*]$ at which super-flat points exist, and over all levels, we assign each super-flat point to at most one near-miss. At each time, a super-flat local minimum $q$ of $\kappa$ that is regular at its own level is a \emph{charged minimum}. It is charged with the weighted dissipation on its charging arc, the monotone arc at that level, and its Dirichlet energy on a shorter arc about $q$ is subtracted. The super-flat points in no such arc are \emph{leftover points} (Figure~\ref{fig:charges}). The arcs of distinct minima are disjoint, whatever their levels, so no point and no piece of $\cD$ is used twice; this gives the decomposition~\eqref{eq:split}.

Each term of~\eqref{eq:split} is negligible in one of the three ways of \S\ref{sec:step3}. Away from deficits, a charged minimum of own level $n$ and slope $b$ can exceed its Dirichlet energy by at most $C(N+nJ)\,b\log\Gamma$ (Proposition~\ref{prop:charged}). At the first few levels this loss is \emph{absorbed}, because the doubled core of the minimum dissipates total curvature at rate at least $\frac32b$ (Lemma~\ref{lem:slopes}(i)). At deeper levels it is \emph{deep} (Lemma~\ref{lem:slopes}(ii)). The deficits are \emph{rare}, by Theorem~\ref{thm:windows}(c). Finally, a leftover point lies at a level at least $n_*=(N-N_0')/J-1$ (Lemma~\ref{lem:hyst}). Since $N$ is chosen last, it is deep, and a crude bound suffices (Lemma~\ref{lem:leftover}).

\subsection{Charged minima and leftover points}\label{sec:arcs9}

A real point with a level-$n$ polydisc is \emph{super-flat at level $n$} if $\hat\kappa_n<\Gamma^{-N}$; a minimum that is super-flat at level $n$ satisfies the gap condition of (NM) in its level-$n$ window. At level $0$, a super-flat point is super-flat at level~$0$, since $\varepsilon_0\ge1$. At the levels $n\ge1$, where $\varepsilon_n\le1$, a point that is super-flat at level $n$ is super-flat, but not conversely.

\begin{definition}[Charged minima and leftover points]\label{def:arcs}
Fix a time $r\in[r_\theta,t_*]$. A \emph{charged minimum} is a local minimum $q$ of $\kappa(\cdot,r)$ with $\kappa(q)<\theta$ that is regular at its own level $n=n(q)$. Its normalized slope there is $\hat b_q=(w_n/\varepsilon_n)b_q\ge\Gamma^{-P_1}$, where $b_q=|\psi_s(q,r)|$ is the real slope.

Its \emph{charging arc} is $\cA(q)=\{|s-q|\le\ell_q\}$, with $\ell_q=w_n\hat b_q/(4\hat A_2)$: the monotone arc of Theorem~\ref{thm:windows}(a) in the level-$n$ window at $(q,r)$. Its \emph{charge} is
\[
\II_{\rm ch}(q)=\int_{\cA(q)\cap\{\kappa<\theta\}}\kappa\tau^{2}(\log u-2)^{+}\ds .
\]
If $q$ is super-flat at level $n$, its \emph{Dirichlet arc} is $|s-q|\le w_n\hat{\mathfrak h}^{1/2}$, with $\hat{\mathfrak h}=\hat\kappa_n(q)^{1/2}\Gamma^{-C_*}$ and $C_*=C_*(P_1)$ (so $\hat{\mathfrak h}$ is the horizon of \S\ref{sec:nmarcs} for the gap $\hat\kappa_n(q)$), and
\[
\cD_{\rm ch}(q)=\int_{|s-q|\le w_n\hat{\mathfrak h}^{1/2}}\kappa B^{2}\ds .
\]
Otherwise $\cD_{\rm ch}(q)=0$. This happens only for $n\ge1$. Then $\hat\kappa\ge\Gamma^{-N}$ on the whole charging arc, so the weight there is bounded crudely and no Dirichlet energy is needed (see the proof of Proposition~\ref{prop:charged}).

A \emph{leftover point} is a point $x$ with $\kappa(x,r)<\theta$ that lies in no charging arc.
\end{definition}

\emph{The arcs are well defined.} At its own level $n$, a charged minimum has
\[
\hat\kappa_n(q)\ <\ \Gamma^{-N_0'}\ <\ \frac{\hat b_q^{2}}{32\hat A_2},
\]
since $\hat b_q\ge\Gamma^{-P_1}$ and $N_0'\ge2P_1+C$. So Theorem~\ref{thm:windows}(a) applies in the level-$n$ window at $(q,r)$ with $x=q$. The unique nearby critical point it provides is $q$ itself, which is therefore a Morse minimum, and the charging arc is the monotone arc of that theorem, in real units.

\emph{No double counting.} On each charging arc, $\kappa$ is strictly increasing in the distance to its minimum, whatever the level at which the arc was found. So distinct charging arcs are disjoint (Lemma~\ref{lem:disjointarcs}), and each super-flat point lies in at most one of them. Each Dirichlet arc lies in the inner half of its charging arc. Its radius is $w_n\hat{\mathfrak h}^{1/2}\le w_n\Gamma^{-N/4}$, because $\hat\kappa_n(q)<\Gamma^{-N}$, and this is at most $\frac12\ell_q$, because $\ell_q\ge w_n\Gamma^{-P_1}/(4\hat A_2)$ and $N>4P_1+C$. So the Dirichlet arcs at one time are disjoint as well. Since super-flat points occur only at times in $[r_\theta,t_*]$, and the other points contribute $\II^{\ge}(t_*)$, it follows that
\begin{equation}\label{eq:split}
\II(t_*)-\cD(t_*)\ \le\ \II^{\ge}(t_*)+\int_{r_\theta}^{t_*}\Big(\sum_{q}\big(\II_{\rm ch}(q)-\cD_{\rm ch}(q)\big)+\II(\text{leftover points})\Big)\,dr,
\end{equation}
where the sum is over the charged minima at time $r$, and $\II(\text{leftover points})$ is the weighted dissipation at the leftover points at time $r$.\footnote{The integrand need not be measurable in $r$; then $\int$ denotes the upper integral. The left-hand side involves only measurable functions, the upper integral is subadditive, and every bound below comes from a bound at each fixed time, so the bounds may be added.}

\subsection{The estimates}\label{sec:threeestimates}

We now bound the last two terms of~\eqref{eq:split}, sorting the charged minima and the leftover points by their own levels. For $n\ge0$, write
\[
S_n=\int_{r_\theta}^{t_*}\sum_{q:\,n(q)=n}b_q\,dr
\]
for the total real slope of the charged minima of own level $n$, integrated over time.

\begin{proposition}[Charged minima]\label{prop:charged}
Let $C_3,C_5$ be the constants of Theorem~\ref{thm:windows} at $P=P_1$, and put $C_6=C_3+360$. If $N\ge N(P_1)$, then for every $n\ge0$ and $\Gamma$ large,
\[
\int_{r_\theta}^{t_*}\sum_{q:\,n(q)=n}\big(\II_{\rm ch}(q)-\cD_{\rm ch}(q)\big)\,dr\ \le\ C_6\,(N+nJ)\log\Gamma\cdot S_n\ +\ \pp\,N^{2}\Big(\frac{48}{\Gamma}\Big)^{n}\Gamma^{C_5-N/2},
\]
where the factor $\pp$ does not depend on $n$.
\end{proposition}

The first term is the allowed loss, summed over the near-misses, and the second is the contribution of the deficits.

\begin{proof}
Fix $n$, write $\varepsilon=\varepsilon_n$ and $w=w_n$, and use hats for normalized quantities at level $n$. By \S\ref{sec:levels} these do not depend on which level-$n$ window we compute in, as long as the relevant points lie at $|\xi|\le\frac18$ and $|\sigma|\le\hat T_n/8$; below we use the windows of cells.

\emph{One minimum at one time.} Let $q$ be a charged minimum of own level $n$ at time $r$. Since $q$ is regular at level $n$, we have $\hat b_q\ge\Gamma^{-P_1}$ and $\hat\kappa(q)<\Gamma^{-N_0'}$, so Theorem~\ref{thm:windows}(a),(b) apply. In particular the normalized dissipation on the charging arc of $q$ is at most $40\hat b_q$. Let $I^{(n)}_q$ be the component of $\{\hat\kappa<\Gamma^{-N}\}$ containing $q$; it is empty if $q$ is not super-flat at level $n$. Split the charged region as
\[
\cA(q)\cap\{\kappa<\theta\}=I'\cup I'',\qquad I'=\cA(q)\cap\{\kappa<\theta\}\cap I^{(n)}_q .
\]
Passing to level $n$ multiplies spatial integrals of the dissipation by $\varepsilon/w$, and it shifts the weight by at most $\Sigma_n^{+}\le4nJ\log\Gamma$ (Lemmas~\ref{lem:scaling} and~\ref{lem:weight}).

On $I''$ we have $\hat\kappa\ge\Gamma^{-N}$, because $\kappa$ increases away from $q$ on the charging arc. Since $\hat u\le\hat A_1/\hat\kappa^{3}$ (\S\ref{sec:class}), the normalized weight there is at most $\log(\hat A_1\Gamma^{3N})\le(3N+1)\log\Gamma$. On $I'$ the normalized integral is the local integral $\hat\II_{\rm loc}$ of \S\ref{sec:nmarcs} formed with the threshold $\Gamma^{-N}$ (and $\hat\II_{\rm loc}=\hat\cD_{\rm loc}=0$ if $I'$ is empty). The Dirichlet arc was chosen so that $\cD_{\rm ch}(q)=(\varepsilon/w)\hat\cD_{\rm loc}$. Using $b_q=(\varepsilon/w)\hat b_q$ and the bound $40\hat b_q$ on the dissipation, we get
\[
\II_{\rm ch}(q)-\cD_{\rm ch}(q)\ \le\ \frac\varepsilon w\big(\hat\II_{\rm loc}-\hat\cD_{\rm loc}\big)+40(3N+4nJ+1)\,b_q\log\Gamma+160\,nJ\,b_q\log\Gamma ,
\]
where the second term comes from $I''$ and the third from the weight shift on $I'$.

By definition (\S\ref{sec:nmarcs}, with $P=P_1$ and threshold $\Gamma^{-N}$), $(r,q)$ is a deficit if $q$ is super-flat at level $n$ and $\hat\II_{\rm loc}-\hat\cD_{\rm loc}>C_3\hat b_q\log\Gamma$. If it is not a deficit, the first term is at most $C_3b_q\log\Gamma$; if it is, the first term is at most $(\varepsilon/w)\hat\II_{\rm loc}$. Since $N\ge1$, $C_3+40(3N+8nJ+1)\le C_6(N+nJ)$. So in all cases
\[
\II_{\rm ch}(q)-\cD_{\rm ch}(q)\ \le\ C_6(N+nJ)\,b_q\log\Gamma+\mathbf 1_{\rm deficit}\,\frac\varepsilon w\,\hat\II_{\rm loc}(q).
\]
Integrating the first term over time and summing over $q$ gives $C_6(N+nJ)\log\Gamma\cdot S_n$.

\emph{Deficits are rare.} Cover $\gamma\times[r_\theta,t_*]$ by level-$n$ cells (Lemma~\ref{lem:cells} with $(\varepsilon_n,w_n,T_n)$). There are at most $C\omega L_0/(w_n^{3}\hat T_n)\le C\omega L_0J\log\Gamma/w_n^{3}$ of them. In a cell that contains a charged minimum of own level $n$, pick one, $(y_0,r_0)$. Its level-$n$ polydisc normalizes to a window $W_0$ that contains the whole cell (\S\ref{sec:levels} and Lemma~\ref{lem:cells}). Every deficit $(r,q)$ in the cell is then a deficit of $W_0$ in the sense of \S\ref{sec:nmarcs}, with $P=P_1$ and threshold $\Gamma^{-N}$, and it lies in the range of Theorem~\ref{thm:windows}(c). That theorem bounds the normalized time integral of $\sum\hat\II_{\rm loc}$ over these deficits by $\Gamma^{C_5}N^{2}\Gamma^{-N/2}$. In real units (lengths $w$, times $w^{2}$, curvatures $\varepsilon$) this becomes $\varepsilon w\,\Gamma^{C_5}N^{2}\Gamma^{-N/2}$. Summing over the cells, the deficits contribute at most
\[
C\omega L_0J\log\Gamma\cdot\frac{\varepsilon_n}{w_n^{2}}\cdot N^{2}\Gamma^{C_5-N/2}\ \le\ \pp\,N^{2}\Big(\frac{48}{\Gamma}\Big)^{n}\Gamma^{C_5-N/2},
\]
by~\eqref{eq:costfactor}.
\end{proof}

\begin{lemma}[Total slope]\label{lem:slopes}
\begin{enumerate}[label=(\roman*)]
\item $\sum_{n\ge0}S_n\le\frac23\Theta(r_\theta)$.
\item At each time $r$, $\sum_{q:\,n(q)=n}b_q\le2\hat A_2\,L(r)\,\varepsilon_n/w_n^{2}$. Hence, for every $n$,
\[
S_n\ \le\ 2\hat A_2\,\omega L_0\,\frac{\varepsilon_n}{w_n^{2}}\ \le\ C\omega L_0\Gamma^{3/2}\Big(\frac{48}{\Gamma}\Big)^{n}.
\]
\end{enumerate}
\end{lemma}

\begin{proof}
(i) Let $q$ be a charged minimum of own level $n$ at time $r$. In its level-$n$ window, $\hat\kappa(q)<\Gamma^{-N_0'}\le\hat b_q^{4}/(10^{5}\hat A_2^{2})$, since $N_0'\ge4P_1+C$ and $\Gamma$ is large. So by Theorem~\ref{thm:windows}(b), rescaled by Lemma~\ref{lem:scaling}, the doubled core $\{|s-q|\le2\kappa(q)/b_q\}$ dissipates total curvature at rate at least $1.5\,b_q$. The doubled core lies in the charging arc of $q$, and the charging arcs of distinct minima are disjoint, whatever their levels (Lemma~\ref{lem:disjointarcs}). Charged minima exist only at times $r\ge r_\theta$. Hence
\[
1.5\sum_nS_n\ \le\ \int_{r_\theta}^{t_*}\!\!\int\kappa\tau^{2}\ds\,dr\ \le\ \Theta(r_\theta).
\]

(ii) Fix a time $r$. A charged minimum $q$ of own level $n$ has charging arc $\cA(q)$ of radius $\ell_q=w_n\hat b_q/(4\hat A_2)$, proportional to its normalized slope. The charging arcs are disjoint (Lemma~\ref{lem:disjointarcs}), so $\sum_q2\ell_q\le L(r)$, that is, $\sum_q\hat b_q\le2\hat A_2\,L(r)/w_n$. Since $b_q=(\varepsilon_n/w_n)\hat b_q$, this gives $\sum_qb_q\le2\hat A_2\,L(r)\,\varepsilon_n/w_n^{2}$. Integrate over $[r_\theta,t_*]$, using $L(r)\le L_0$ and $t_*\le\omega$, and use~\eqref{eq:costfactor}.
\end{proof}

Leftover points need no Dirichlet term, because they lie at deep levels. Let $x$ be a leftover point with own level $m$. If $x$ is regular at level $m$, Lemma~\ref{lem:arc} places it very close to a minimum $q'$ of $\kappa$ with comparable slope, and $\kappa(q')\le\kappa(x)$. The minimum $q'$ cannot be a charged minimum, since its charging arc would contain $x$. It follows that $q'$ is flat through level $m$ and moderate at level $m+1$, and this bounds $\kappa(x)$ from below (Figure~\ref{fig:hyst}). If $x$ is moderate at level $m$, the bound is immediate. Since $\kappa(x)<\theta$, the bound forces $m$ to be large.

\begin{lemma}[Leftover points are deep]\label{lem:hyst}
Let $x$ be a leftover point at a time $r\in[r_\theta,t_*]$, with own level $m$. Then $\kappa(x)\ge\varepsilon_{m+1}\Gamma^{-N_0'}$. Consequently
\[
m\ \ge\ n_*:=\frac{N-N_0'}J-1 .
\]
\end{lemma}

The second statement follows from the first, since
\[
\Gamma^{-N}=\theta>\kappa(x)\ge\varepsilon_{m+1}\Gamma^{-N_0'}\ge\Gamma^{-(m+1)J-N_0'} .
\]
The first is proved in Appendix~\ref{app:levels}, along the lines just described.

\begin{lemma}[Leftover points are cheap]\label{lem:leftover}
For $n\ge0$, the weighted dissipation at the leftover points of own level $n$, integrated over $[r_\theta,t_*]$, is at most
\[
C\omega L_0\,(J+N_0'+nJ)\log\Gamma\cdot\Gamma^{J+N_0'}\,\frac{\varepsilon_n}{w_n^{2}} .
\]
\end{lemma}

\begin{proof}
Fix a time $r\in[r_\theta,t_*]$, and let $x$ be a leftover point of own level $n$ at time $r$. In the level-$n$ window at $(x,r)$ (Lemma~\ref{lem:assign}), $|\psi_s|\le\hat A_1\varepsilon_n/w_n$, and $\kappa\tau\le|\psi_s|$ by~\eqref{F6}. By Lemma~\ref{lem:hyst}, $\kappa(x)\ge\varepsilon_{n+1}\Gamma^{-N_0'}=3\Gamma^{-J-N_0'}\varepsilon_n$. Hence
\[
\kappa\tau^{2}=\frac{(\kappa\tau)^{2}}\kappa\le\frac{|\psi_s|^{2}}\kappa\le\frac13\hat A_1^{2}\,\Gamma^{J+N_0'}\,\frac{\varepsilon_n}{w_n^{2}},\qquad u=\frac\tau{\kappa^{2}}\le\frac{|\psi_s|}{\kappa^{3}}\le\frac1{27}\hat A_1\frac{\Gamma^{3J+3N_0'}}{\varepsilon_n^{2}w_n}.
\]
Here $1/(\varepsilon_n^{2}w_n)=e^{\Sigma_n}\le\Gamma^{4nJ}$ (Lemma~\ref{lem:weight}), so the weight $(\log u-2)^{+}$ is at most $(3J+3N_0'+4nJ+1)\log\Gamma$ for $\Gamma$ large. So, at time $r$, the leftover points of own level $n$ carry weighted dissipation at most $C\Gamma^{J+N_0'}(J+N_0'+nJ)\log\Gamma\cdot(\varepsilon_n/w_n^{2})\,L(r)$. Integrating over $[r_\theta,t_*]$, with $L(r)\le L_0$ and $t_*\le\omega$, gives the bound.
\end{proof}

\subsection{Proof of Theorem~\ref{thm:main}}\label{sec:proof}

By Lemma~\ref{lem:tau}, it suffices to show that the flow cannot stay twisted on all of $[0,\omega)$. Suppose that it does. We prove~\eqref{eq:goal}, which contradicts Lemma~\ref{lem:closing}.

The constants are chosen in the order of Table~\ref{tab:constants} (Appendix~\ref{app:levels}), and none depends on one chosen after it. The exponent $N$ comes after all the others. It enters the estimates above only through polynomial factors, through $\theta^{1/2}=\Gamma^{-N/2}$, and through the depth $n_*$ of the leftover points, never through an exponent that $N$ itself would have to beat. So taking $N$ large makes the deficits rare and the leftover points deep without spoiling any other estimate. Finally, $\Gamma=8\bar M_{t_*}$ is made large by taking the record time $t_*$ close to $\omega$.

Every charged minimum has an own level (Lemma~\ref{lem:assign}, since $r_\theta\ge3/\Gamma$), and every leftover point has own level at least $n_*$ (Lemma~\ref{lem:hyst}). We sort the terms of~\eqref{eq:split} by own level and bound them in turn.

\emph{Points that are not super-flat.} By Lemma~\ref{lem:budget} at $t=t_*$, $\II^{\ge}(t_*)=o(\log\Gamma)$.

\emph{Charged minima.} By Proposition~\ref{prop:charged}, the charged minima of own level $n$ contribute a loss $C_6(N+nJ)\log\Gamma\cdot S_n$ and a deficit term. Lemma~\ref{lem:slopes}(i) bounds $\sum_nS_n$ but not the factor $nJ$, and Lemma~\ref{lem:slopes}(ii) helps only once $(48/\Gamma)^n$ beats $\Gamma^{3/2}$. So we treat the levels $n\le2$ and $n\ge3$ separately. At the levels $n\le2$ the loss is \emph{absorbed}: by Lemma~\ref{lem:slopes}(i),
\[
\sum_{n\le2}C_6(N+nJ)\log\Gamma\cdot S_n\ \le\ \tfrac23C_6(N+2J)\,\Theta(r_\theta)\log\Gamma ,
\]
which is $o(\log\Gamma)$, since $N$ is fixed and $\Theta(r_\theta)\to0$ as $t_*\to\omega$ (\S\ref{sec:setting}). At the levels $n\ge3$ the loss is \emph{deep}: by Lemma~\ref{lem:slopes}(ii),
\[
\sum_{n\ge3}C_6(N+nJ)\log\Gamma\cdot C\omega L_0\Gamma^{3/2}\Big(\frac{48}{\Gamma}\Big)^{n}\ \le\ C'(N+3J)\,48^{3}\,\Gamma^{-3/2}\log\Gamma\ \le\ \Gamma^{-1}
\]
for $\Gamma$ large. The deficit terms are \emph{rare}: summed over $n$, they are at most $2\pp N^{2}\Gamma^{C_5-N/2}\le\Gamma^{-1}$, by the choice of $N$.

\emph{Leftover points.} These are \emph{deep}: by Lemma~\ref{lem:leftover} and~\eqref{eq:costfactor}, they contribute at most
\[
\sum_{n\ge n_*}C\omega L_0(J+N_0'+nJ)\log\Gamma\cdot\Gamma^{J+N_0'+3/2}\Big(\frac{48}{\Gamma}\Big)^{n}\ \le\ \Gamma^{-1}
\]
for $\Gamma$ large, since $n_*\ge J+N_0'+4$.

Adding the three contributions gives $\II(t_*)-\cD(t_*)\le o(\log\Gamma)$, which is~\eqref{eq:goal}.\qed

\appendix

\section{Interior estimates and quantitative analyticity}\label{sec:analytic}

This appendix proves the two analytic inputs used throughout: the interior estimates (Theorem~\ref{thm:IE}, and the local version Proposition~\ref{prop:arc}) and space--time analyticity with radii independent of the length of the curve (Theorem~\ref{thm:AN}).

\subsection{Interior derivative estimates}

Write $k=\gamma_{ss}$ for the curvature vector, $\nabla$ for the normal connection in $s$, and $\nabla_t$ for the normal projection of $\partial_t$ at fixed material points. We write $\ast$ for contractions with universal coefficients.

\begin{lemma}[Evolution]\label{lem:evol}
$\nabla_tk=\nabla^{2}k+|k|^{2}k$, and $[\nabla_t,\nabla]V=|k|^{2}\nabla V+\langle V,k\rangle\nabla k-\langle V,\nabla k\rangle k$ for normal fields $V$. Hence
\[
\partial_t|\nabla^{j}k|^{2}=\partial_s^{2}|\nabla^{j}k|^{2}-2|\nabla^{j+1}k|^{2}+\nabla^{j}k\ast\sum_{a+b+c=j}\nabla^{a}k\ast\nabla^{b}k\ast\nabla^{c}k .
\]
\end{lemma}

These are standard; see~\cite{Al}.

The following is the standard Bernstein--Shi argument; compare Shi~\cite{Sh} for Ricci flow, Ecker--Huisken~\cite{EH} for mean curvature flow, and~\cite{Ma}.

\begin{theorem}[Interior estimates]\label{thm:IE}
For every $j$ there is $C_j$ such that the following holds. If $|k|^{2}\le M$ on $[t_0,t_0+1/M]$, then
\[
|\nabla^{j}k|^{2}\le C_jM(t-t_0)^{-j}\qquad\text{for }t\in(t_0,t_0+1/M].
\]
\end{theorem}

This is the standard Bernstein--Shi estimate~\cite{Sh,EH,Al}; for closed curves the proof is a direct maximum-principle argument for $\sum_{i\le j}\beta_it^{i}|\nabla^{i}k|^{2}$, by induction on $j$.

In terms of the complex curvature, $|\partial_s^{j}\psi|=|\nabla^{j}k|$. So under the hypothesis of Theorem~\ref{thm:IE}, $|\partial_s^{j}\psi|\le C_j^{1/2}M^{(j+1)/2}$ at $t=t_0+1/M$.

\subsection{An interior estimate on arcs}\label{sec:arcproof}

Proposition~\ref{prop:arc} is a localized form of Theorem~\ref{thm:IE} for the first derivative. It follows the Bernstein--Shi argument~\cite{Sh,EH}, with one change: the cutoff is a function of \emph{arclength} from a material point, not of position in $\R^{3}$. So other strands of the curve that happen to pass nearby in space play no role. The price is that arclength from a fixed point is not constant in time, and the proof must control this drift.

We now prove Proposition~\ref{prop:arc}, which is stated in \S\ref{sec:arcest}.

\begin{proof}[Proof of Proposition~\ref{prop:arc}]
\emph{Normalization.} By parabolic scaling we may assume $\Lambda=1$. Put $r_0=t_1-\frac18$, which is non-negative by hypothesis, and write
\[
\rho=\kappa^{2}=|k|^{2},\qquad P=|\nabla k|^{2},\qquad Q=|\nabla^{2}k|^{2}.
\]
Let $\Omega$ be the space--time region of points $x\in I_r(p,1)$ at times $r\in[r_0,t_1]$. The arcs $I_r(p,1)$ are well defined because $L(r)>2$, and $\rho\le1$ on $\Omega$ by hypothesis.

\emph{An absorbing differential inequality.} By~\eqref{F6},
\begin{equation}\label{eq:arc-evol}
(\partial_t-\partial_s^{2})\rho=-2P+2\rho^{2},\qquad
(\partial_t-\partial_s^{2})P=-2Q+8\kappa^{2}(\partial_s\kappa)^{2}+6\kappa^{4}\tau^{2}\le-2Q+8\rho P,
\end{equation}
where the inequality uses $(\partial_s\kappa)^{2}+\kappa^{2}\tau^{2}=P$. Following Shi, put $F=(8+\rho)P$.
Using $\rho\le1$, $|\partial_s\rho|\le2\sqrt P$, $|\partial_sP|\le2\sqrt{PQ}$, $16Q+P^2-8P\sqrt Q\ge0$ and $8P\le F\le9P$ on $\Omega$, a short computation gives
\begin{equation}\label{eq:arc-F}
(\partial_t-\partial_s^{2})F\le-\tfrac1{81}F^{2}+10F\qquad\text{on }\Omega .
\end{equation}

\emph{A cutoff in arclength.} Let $s_p(\cdot,r)$ be the signed arclength from $p$ on $\gamma_r$, and put
\[
\varphi=1-s_p^{2}-4(r-r_0).
\]
At a time $r\in[r_0,t_1]$, the set where $\varphi>0$ is contained in $\{|s_p|<1\}=I_r(p,1)$, so it lies in $\Omega$. At the point of interest, $\varphi(p,t_1)=1-\frac48=\frac12$.

By~\eqref{F4}, $\partial_ts_p=-\Delta$ with $\Delta=\int_p^{x}\kappa^{2}\ds$, signed like $s_p$: material points drift toward $p$, at a rate set by the curvature between them. Since $\partial_s^{2}(s_p^{2})=2$,
\[
(\partial_t-\partial_s^{2})\varphi=2s_p\Delta-4+2=2s_p\Delta-2 .
\]
On $\Omega$, $\kappa^{2}\le1$ gives $|\Delta|\le|s_p|$, so $s_p\Delta\le s_p^{2}<1$ wherever $\varphi>0$. Therefore
\begin{equation}\label{eq:arc-phi}
(\partial_t-\partial_s^{2})\varphi<0\quad\text{where }\varphi>0,\qquad|\partial_s\varphi|=2|s_p|\le2 .
\end{equation}
This is the only place where the drift enters. It is controlled by the hypothesis that $\kappa\le1$ on the whole arc $I_r(p,1)$, and not only at $p$.

\emph{The maximum principle.} Put $\varsigma=r-r_0\in[0,\frac18]$ and
\[
G=\varsigma\,\varphi_+^{2}\,F\qquad\text{on }\mathbb{S}^{1}\times[r_0,t_1].
\]
Let $g$ be the maximum of $G$, and suppose $g>0$. It is attained at a point $(\bar x,\bar r)$ of $\Omega$, where $\partial_sG=0$ and $(\partial_t-\partial_s^{2})G\ge0$.
We compute $(\partial_t-\partial_s^{2})G$ there. Write $\chi=\varphi^{2}$, so that $G=\varsigma\chi F$ and $\partial_t\varsigma=1$. By~\eqref{eq:arc-phi},
\[
(\partial_t-\partial_s^{2})\chi=2\varphi(\partial_t-\partial_s^{2})\varphi-2(\partial_s\varphi)^{2}\le-2(\partial_s\varphi)^{2}.
\]
The condition $\partial_sG=0$ gives $\partial_sF=-F\,\partial_s\chi/\chi$, so the cross term in the product rule is
\[
-2\,\partial_s\chi\,\partial_sF=\frac{2F(\partial_s\chi)^{2}}\chi=8F(\partial_s\varphi)^{2}.
\]
Using these and~\eqref{eq:arc-F},
\begin{align*}
0\le(\partial_t-\partial_s^{2})G
&=\chi F+\varsigma\big[\chi(\partial_t-\partial_s^{2})F+F(\partial_t-\partial_s^{2})\chi-2\,\partial_s\chi\,\partial_sF\big]\\
&\le\varphi^{2}F+\varsigma\Big[\varphi^{2}\big(-\tfrac1{81}F^{2}+10F\big)+6F(\partial_s\varphi)^{2}\Big].
\end{align*}
Multiply by $\varsigma\varphi^{2}>0$ and write the result in terms of $G=\varsigma\varphi^{2}F$:
\[
0\le\varphi^{2}G+6\varsigma(\partial_s\varphi)^{2}G+10\varsigma\varphi^{2}G-\tfrac1{81}G^{2}.
\]
Since $\varphi\le1$, $\varsigma\le\frac18$ and $(\partial_s\varphi)^{2}\le4$, this gives $g\le\frac{21\cdot81}4$. At $(p,t_1)$, where $\varsigma\varphi^{2}=\frac1{32}$ and $P\le F/8$, it follows that $|\nabla k|^{2}\le1704<42^{2}$.

This proves $|\nabla k|(p,t_1)\le42$. The last statement follows from $|\nabla k|^{2}=(\partial_s\kappa)^{2}+\kappa^{2}\tau^{2}$.
\end{proof}

\subsection{Quantitative space--time analyticity}\label{sec:anaproof}

Analyticity of solutions of nonlinear parabolic equations, including up to the boundary, was established by Kinderlehrer and Nirenberg~\cite{KN}. Qualitative space--time analyticity by the ``parameter trick'' goes back to Masuda~\cite{Mas} and Angenent~\cite{An90}, and Escher--Pr\"uss--Simonett~\cite{EPS} added spatial translations, which give joint analyticity in space and time. Kotschwar~\cite{Ko} proved time-analyticity of Ricci flow by a different method, factorial Bernstein estimates: the maximum principle is applied to a weighted sum of all the space--time derivatives of the curvature. He remarks that the method applies to mean curvature flow, and we follow it here. It gives radii and bounds that are independent of the length of the curve, because the maximum principle is applied to a pointwise quantity on the whole closed curve, and the passage to power series uses only values on a short arc.

\begin{theorem}[Quantitative analyticity]\label{thm:AN}
There are universal constants $c_0\in(0,\frac12]$ and $C_0$ with the following property. Let $\kappa^{2}\le M$ on $[t_1-2/M,\,t_1+1/M]$. Let $x_0$ be a material point and $t'\in[t_1-\frac1{2M},t_1+\frac1{2M}]$. Let $\xi$ be arclength at time $t'$, measured from $x_0$, used as a material coordinate. Take the Bishop-frame curvature $\psi$ in the gauge $\varpi(x_0,\cdot)=0$ of Lemma~\ref{lem:intrinsic}, and put $\psi^{*}(\xi,t)=\overline{\psi(\bar\xi,\bar t)}$.

Then $\psi$, $\psi^{*}$, $\nu$ and $\varpi$ extend holomorphically to the polydisc
\[
U=\{|\xi|<c_0M^{-1/2}\}\times\{|t-t'|<c_0M^{-1}\}.
\]
They satisfy~\eqref{eq:intrinsic} there in complexified form: $|\psi|^{2}$ is replaced by $\psi\psi^{*}$ and $\zeta$ by $\frac1{2i}(\psi^{*}\psi_s-\psi\psi^{*}_s)$. Moreover $|\psi|,|\psi^{*}|\le C_0M^{1/2}$ and $|\nu-1|\le\frac14$ on $U$. The proof gives $c_0=2^{-15}c_B$, with $c_B$ the constant of Theorem~\ref{thm:mixed} below, and $C_0=2$; the statement remains true for any smaller $c_0$.
\end{theorem}

Lemma~\ref{lem:intrinsic} is stated for twisted flows, where $\psi=\kappa e^{i\vartheta}$. The Bishop-frame curvature is defined in general, and the proof below does not use $\kappa>0$. In any case, every application in this paper is to a twisted flow.

Spatial factorial bounds give only Gevrey-$2$ bounds in time (cf.\ Appendix~\ref{app:nagumo}), so we bound all mixed derivatives at once (Theorem~\ref{thm:mixed}), as in~\cite{Ko}.

\subsubsection{Commutators in closed form}

We write normal fields as complex functions: for a normal frame $(e_1,e_2)$ with $(T,e_1,e_2)$ positively oriented, the field $W$ becomes $w=\langle W,e_1\rangle+i\langle W,e_2\rangle$, and $k$ becomes $\psi$. In this notation we write $\partial_s$ for $\nabla$ and $D$ for $\nabla_t$. On real scalars they are the ordinary derivatives, and nothing in this subsection depends on the choice of frame. Fix a material coordinate $x$ with speed $\nu$, and put
\[
\rho=|\psi|^{2},\qquad\zeta=\operatorname{Im}(\bar\psi\,\partial_s\psi),\qquad E=\nu\,\partial_s .
\]
By Lemma~\ref{lem:evol},
\[
D\psi=\partial_s^{2}\psi+\rho\psi,\qquad[D,\partial_s]=\rho\,\partial_s+i\zeta ,
\]
and $[\partial_t,\partial_s]=\rho\,\partial_s$ on real scalars. For the commutator: the last two terms of $[\nabla_t,\nabla]W$ in Lemma~\ref{lem:evol} are $\langle W,k\rangle\nabla k-\langle W,\nabla k\rangle k$, and in the oriented normal plane $\langle w,u\rangle v-\langle w,v\rangle u=\operatorname{Im}(\bar uv)\,iw$; with $u=\psi$ and $v=\partial_s\psi$ this is $i\zeta w$. Since $\nu_t=-\rho\nu$ by~\eqref{F1}, the commutator of $D$ with $E$ has order zero:
\[
[D,E]=i\nu\zeta ,
\]
while on real scalars $[\partial_t,E]=0$, because $E=\partial_x$ there. Both $D$ and $\partial_s$ are metric: $\partial_t(\bar fg)=\overline{Df}\,g+\bar f\,Dg$, and likewise for $\partial_s$.

The time derivatives of $\nu$ and $\nu\zeta$ enter only through the scalar coefficients
\[
\varsigma_m=\nu^{-1}\partial_t^{m}\nu,\qquad\lambda_l=\nu^{-1}\partial_t^{l}(\nu\zeta)=\sum_{j\le l}\binom lj\varsigma_j\,\partial_t^{l-j}\zeta .
\]
Since $\nu=e^{F}$ with $F_t=-\rho$, $\varsigma_m$ is the complete Bell polynomial in $F^{(1)},\dots,F^{(m)}$, where $F^{(j)}=-\partial_t^{j-1}\rho$:
\begin{equation}\label{eq:varsigma}
\varsigma_m=e^{-F}\partial_t^{m}e^{F}=\mathsf B_m\big(F^{(1)},\dots,F^{(m)}\big),\qquad\varsigma_0=1,\quad\varsigma_1=-\rho .
\end{equation}

\begin{lemma}[Commutators]\label{lem:comm}
For complex functions $g$ as above and real scalars $f$,
\[
\partial_sD^{b}g=\sum_{m=0}^{b}\binom bm\varsigma_m\,D^{b-m}\partial_sg-i\sum_{l=0}^{b-1}\binom b{l+1}\lambda_l\,D^{b-1-l}g,\qquad
\partial_s\partial_t^{n}f=\sum_{q=0}^{n}\binom nq\varsigma_q\,\partial_t^{n-q}\partial_sf .
\]
\end{lemma}

\begin{proof}
Write $\partial_s=\nu^{-1}E$ and $ED^{b}=D^{b}E-[D^{b},E]$. Since $[D,E]=i\nu\zeta$ has order zero, $[D^{b},E]=\sum_{j<b}D^{j}(i\nu\zeta)D^{b-1-j}=i\sum_l\binom b{l+1}\partial_t^{l}(\nu\zeta)\,D^{b-1-l}$, by Leibniz and $\sum_{j=l}^{b-1}\binom jl=\binom b{l+1}$. Also $\nu^{-1}D^{b}(\nu\,\partial_sg)=\sum_m\binom bm\varsigma_mD^{b-m}\partial_sg$. For scalars $[\partial_t,E]=0$, and the second sum is absent.
\end{proof}

\subsubsection{The mixed estimate}

Put the time derivatives outermost:
\[
Z_{ab}=D^{b}\partial_s^{a}\psi .
\]
This is $\nabla_t^{b}\nabla^{a}k$, so $|Z_{ab}|$ does not depend on the frame. In this order $\rho$, $\zeta$ and their derivatives are bilinear in the $Z$'s with Leibniz coefficients:
\[
\rho_{ij}:=\partial_t^{j}\partial_s^{i}\rho=\sum\binom i{i_1}\binom j{j_1}\overline{Z_{i_1j_1}}\,Z_{i_2j_2},\qquad
\zeta_{ij}:=\partial_t^{j}\partial_s^{i}\zeta=\operatorname{Im}\sum\binom i{i_1}\binom j{j_1}\overline{Z_{i_1j_1}}\,Z_{i_2+1,j_2},
\]
summed over $i_1+i_2=i$ and $j_1+j_2=j$. By Lemma~\ref{lem:comm} with $g=\partial_s^{a}\psi$, the spatial derivative of $Z_{ab}$ is $Z_{a+1,b}$ up to a defect,
\begin{equation}\label{eq:Cab}
\partial_sZ_{ab}=Z_{a+1,b}+C_{ab},\qquad C_{ab}=\sum_{m=1}^{b}\binom bm\varsigma_mZ_{a+1,b-m}-i\sum_{l=0}^{b-1}\binom b{l+1}\lambda_lZ_{a,b-1-l}.
\end{equation}
Since $DZ_{ab}=D^{b}\big(\partial_s^{a+2}\psi+\partial_s^{a}(\rho\psi)+[D,\partial_s^{a}]\psi\big)$, and $\partial_s^{2}Z_{ab}=Z_{a+2,b}+C_{a+1,b}+\partial_sC_{ab}$ by~\eqref{eq:Cab} twice,
\begin{equation}\label{eq:Rab}
R_{ab}:=(D-\partial_s^{2})Z_{ab}=L_{a,b+1}-C_{a+1,b}-\partial_sC_{ab},\qquad L_{a,b+1}:=D^{b}\partial_s^{a}(\rho\psi)+D^{b}[D,\partial_s^{a}]\psi .
\end{equation}
Expanding $[D,\partial_s^{a}]=\sum_{i<a}\binom a{i+1}\big(\partial_s^{i}\rho\,\partial_s^{a-i}+i\,\partial_s^{i}\zeta\,\partial_s^{a-1-i}\big)$,
\begin{equation}\label{eq:Lab}
L_{a,b+1}=\sum_{i\le a,\,j\le b}\binom{a+1}{i+1}\binom bj\rho_{ij}Z_{a-i,b-j}+i\sum_{i<a,\,j\le b}\binom a{i+1}\binom bj\zeta_{ij}Z_{a-1-i,b-j},
\end{equation}
and
\begin{equation}\label{eq:dsC}
\begin{split}
\partial_sC_{ab}={}&\sum_{m\ge1}\binom bm\big[(\partial_s\varsigma_m)Z_{a+1,b-m}+\varsigma_mZ_{a+2,b-m}+\varsigma_mC_{a+1,b-m}\big]\\
&-i\sum_{l}\binom b{l+1}\big[(\partial_s\lambda_l)Z_{a,b-1-l}+\lambda_lZ_{a+1,b-1-l}+\lambda_lC_{a,b-1-l}\big].
\end{split}
\end{equation}
Here $\partial_s\varsigma_m$ comes from~\eqref{eq:varsigma} with $\partial_sF^{(j)}=-\sum_q\binom{j-1}q\varsigma_q\rho_{1,j-1-q}$, by the second formula of Lemma~\ref{lem:comm}, and $\partial_s\lambda_l=\sum_j\binom lj\big[(\partial_s\varsigma_j)\zeta_{0,l-j}+\varsigma_j\sum_q\binom{l-j}q\varsigma_q\zeta_{1,l-j-q}\big]$. Finally, for $b\ge1$ there is the exact identity
\begin{equation}\label{eq:trade}
Z_{ab}=D^{b-1}(D\partial_s^{a}\psi)=Z_{a+2,b-1}+L_{ab},
\end{equation}
which trades one time derivative for two space derivatives.

\emph{Normalization.} Let $m_n=n!/(n+1)^{2}$. The factor $(n+1)^{-2}$ is the usual majorant correction: it makes Leibniz sums close up (Lemma~\ref{lem:conv}). The \emph{normalized convolution} of two sequences is
\[
(u\circledast v)_n=\sum_{n_1+n_2=n}\mathsf k(n;n_1,n_2)\,u_{n_1}v_{n_2},\qquad \mathsf k(n;n_1,n_2)=\binom n{n_1}\frac{m_{n_1}m_{n_2}}{m_n}=\Big(\frac{n+1}{(n_1+1)(n_2+1)}\Big)^{2},
\]
and for doubly indexed sequences we use the product of the kernels in the two indices. Normalization turns Leibniz sums into convolutions: if $f_n=\sum\binom n{n_1}g_{n_1}h_{n_2}$, then $|f_n|/m_n\le(\hat g\circledast\hat h)_n$, where $\hat g_n=|g_n|/m_n$. Iterated kernels telescope, so an $r$-fold Leibniz product becomes an $(r-1)$-fold convolution. We write $\|\cdot\|$ for the $\ell^{2}$ norm over the indices, and note that $\|\cdot\|_\infty\le\|\cdot\|$.

\begin{lemma}[Convolution]\label{lem:conv}
$\|u\circledast v\|\le \mathsf c_1\|u\|\|v\|$ for sequences in one index, and $\|u\circledast v\|\le \mathsf c_2\|u\|\|v\|$ in two, where $\mathsf c_1=4\zeta(2)=\frac23\pi^{2}$ and $\mathsf c_2=\mathsf c_1^{2}<43.3$. The row sums satisfy $\sum_{n_1+n_2=n}\mathsf k(n;n_1,n_2)\le \mathsf c_1$.
\end{lemma}

\begin{proof}
Since $n+1\le(n_1+1)+(n_2+1)$, we have $\mathsf k\le\frac2{(n_1+1)^{2}}+\frac2{(n_2+1)^{2}}$. This gives the row sums. By Minkowski's inequality, the part of $u\circledast v$ with the first kernel has $\ell^{2}$ norm at most $2\sum_{n_1}(n_1+1)^{-2}|u_{n_1}|\,\|v\|\le2\zeta(2)\|u\|\|v\|$, and likewise for the second part. In two indices the kernel is bounded by a product of two such bounds, which gives four terms. In a mixed term, such as $4(a_1+1)^{-2}(b_2+1)^{-2}$, apply Minkowski in $(a_1,b_2)$ and then use that $(a,b)\mapsto u_{a_1,b-b_2}v_{a-a_1,b_2}$ has $\ell^{2}$ norm $\|u_{a_1,\cdot}\|\,\|v_{\cdot,b_2}\|\le\|u\|\|v\|$.
\end{proof}

We also use the growth factors
\begin{gather*}
\mu_a=\Big(\frac{m_{a+1}}{m_a}\Big)^{2}=\Big(\frac{(a+1)^{3}}{(a+2)^{2}}\Big)^{2},\qquad\frac{(a+1)^{2}}{16}\le\mu_a\le(a+1)^{2},\\
\mu_{a-1}\ge\frac{a^{2}}{16}\ \ (a\ge1),\qquad\mu_0\mu_1<0.05 .
\end{gather*}

\begin{theorem}[Mixed Bernstein estimate]\label{thm:mixed}
Let $c_B=4.5\cdot10^{-5}$. Let $\gamma$ be a smooth closed curve shortening flow in $\R^{3}$ on $[t_0,t_0+c_B/M]$ with $|k|^{2}\le M$ at time $t_0$. Then for $0<t-t_0\le c_B/M$ and all $a,b\ge0$,
\[
|\nabla_t^{b}\nabla^{a}k|=|D^{b}\partial_s^{a}\psi|\le\sqrt{2M}\;\frac{a!}{(a+1)^{2}}\,\frac{b!}{(b+1)^{2}}\;16^{a}\,4096^{b}\;(t-t_0)^{-a/2-b}.
\]
\end{theorem}

Only the bound at the initial time is assumed, and the case $b=0$ is a factorial form of Theorem~\ref{thm:IE}. The constants are far from optimal.

\begin{proof}
\emph{The quantity.} Translate time so that $t_0=0$. Fix $\beta_s=2^{-8}$ and $\beta_t=2^{-24}$ (so $16=\beta_s^{-1/2}$ and $4096=\beta_t^{-1/2}$), and put $B=(\beta_st)^{-1/2}$, $G=(\sqrt{\beta_t}\,t)^{-1}$,
\[
S_{ab}=m_am_bB^{a}G^{b},\qquad x_{ab}=\frac{|Z_{ab}|}{S_{ab}},\qquad\Phi_N=\sum_{a+2b\le N}x_{ab}^{2}.
\]
$\Phi_N$ does not depend on the frame, so it is a smooth periodic function on the closed curve despite the holonomy of the Bishop frame. At $t=0$ it equals $|\psi|^{2}\le M$, since $S_{ab}^{-2}$ carries the factor $t^{a+2b}$. The theorem says $\Phi_N\le2M$ for every $N$, and we prove this by the maximum principle.

\emph{The evolution.} Since $D$ and $\partial_s$ are metric, $(\partial_t-\partial_s^{2})|Z|^{2}=2\operatorname{Re}(\bar ZR)-2|\partial_sZ|^{2}$ with $R=(D-\partial_s^{2})Z$. Also $\partial_tS_{ab}^{-2}=\frac{a+2b}{t} S_{ab}^{-2}$. So
\[
(\partial_t-\partial_s^{2})\Phi_N=\mathcal T+2\sum S_{ab}^{-2}\operatorname{Re}(\bar Z_{ab}R_{ab})-2\sum S_{ab}^{-2}|\partial_sZ_{ab}|^{2},\qquad\mathcal T=\sum\frac{a+2b}{t} x_{ab}^{2}.
\]
By~\eqref{eq:Cab}, $|Z_{a+1,b}|^{2}\le2|\partial_sZ_{ab}|^{2}+2|C_{ab}|^{2}$, so the last sum is at most $-\mathcal G+\mathcal E$, where
\[
\mathcal G=\sum_{a+2b\le N}\frac{\mu_a}{\beta_st}x_{a+1,b}^{2},\qquad\mathcal E=2\sum_{a+2b\le N}\frac{\mu_a}{\beta_st}\hat C_{ab}^{2},\qquad\hat C_{ab}=\frac{|C_{ab}|}{S_{a+1,b}} .
\]
The good terms $\mathcal G$ give each $x_{ab}$ with $a\ge1$ a share $\mu_{a-1}x_{ab}^{2}/(\beta_st)\ge a^{2}x_{ab}^{2}/(16\beta_st)$, and every other term will be bounded by a fraction of these shares plus a multiple of $\Phi_N^{2}$. In particular, with $\tilde x_{ab}=(a+1)x_{ab}$, we have $\|\tilde x\|^{2}\le2\Phi_N+32\beta_st\mathcal G$. We assume $t\Phi_N\le10^{-4}$ at the point considered; this is the bootstrap hypothesis, verified at the end. No factor on the right-hand side has order above $N$: give $Z_{a'b'}$ the weight $a'+2b'+1$, $\rho$ the weight $2$ and $\zeta$ the weight $3$. Then $R_{ab}$ has weight $a+2b+3$, and each of its monomials has degree at least $3$ in the $Z$'s, so every factor $x_{a'b'}$ in it has $a'+2b'\le a+2b$. Only the good terms reach order $N+1$, and they are never bounded from above. So $\|x\|^{2}\le\Phi_N$ applies throughout.

\emph{The time weight.} The term $\mathcal T$ has no good sign, and it is absorbed in two regimes. If $a\ge1$ and $a^{2}\ge b$, then $a+2b\le3a^{2}\le48\mu_{a-1}$, so $\frac{a+2b}{t} x_{ab}^{2}$ uses at most the fraction $48\beta_s=0.1875$ of the share of $x_{ab}$. (Table~\ref{tab:terms} lists $0.1935$, which also includes the fraction $0.006$ used in the second regime below.) If $a^{2}<b$, which includes $a=0$ and $b\ge1$, there may be no share to use, and we use the trade~\eqref{eq:trade} instead. Normalizing it gives
\[
x_{ab}\le\frac{(b+1)^{2}}{b^{3}}\Big(\sqrt{\mu_a\mu_{a+1}}\,\frac{\sqrt{\beta_t}}{\beta_s}\,x_{a+2,b-1}+\sqrt{\beta_t}\,t\,\hat L_{a,b-1}\Big),\qquad\hat L_{a,b-1}\le(\hat\rho\circledast\tilde x)_{a,b-1}+(\hat\zeta'\circledast x)_{a,b-1},
\]
with $\hat\rho$ and $\hat\zeta'_{i+1,j}=\hat\zeta_{ij}$ as in Table~\ref{tab:coeff}. Since $\mu_a\le4b$ and $a+2b\le3b$ in this regime, the main part uses at most the fraction $384\beta_t/\beta_s<0.006$ of the share of $x_{a+2,b-1}$, and each share receives at most one such demand. By Lemma~\ref{lem:conv}, the remainder costs at most $192\mathsf c_2^{4}\beta_tt\Phi_N^{2}(3\Phi_N+32\beta_st\mathcal G)$, that is, $576\mathsf c_2^{4}\beta_t t\Phi_N\,\Phi_N^{2}$ and a negligible fraction of $\mathcal G$.

\emph{The scalar coefficients.} Every coefficient in~\eqref{eq:Cab}--\eqref{eq:dsC} is normalized in the same way, and Table~\ref{tab:coeff} lists the resulting bounds. The point is that every coefficient carrying a time derivative of $\nu$ is small: it carries the factor $\sqrt{\beta_t}\,t\Phi_N$. The sums with $\binom b{l+1}$, whose inputs have total time order $b-1$, normalize with the factor $\binom b{l+1}m_lm_{b-1-l}/m_b\le4\,\mathsf k(b-1;l,b-1-l)$, and they gain $1/G=\sqrt{\beta_t}\,t$. Hence, from~\eqref{eq:Cab} and $m_1m_a\le m_{a+1}$,
\begin{equation}\label{eq:Chat}
\hat C_{ab}\le(\hat\varsigma\circledast x_{a+1,\cdot})_b+4\sqrt{\beta_t}\,t\,(\hat\lambda\circledast x_{a,\cdot})_{b-1}.
\end{equation}

\begin{table}[ht]
\centering\small
\renewcommand{\arraystretch}{1.25}
\begin{tabular}{@{}llll@{}}
\toprule
quantity & normalized by & pointwise bound & $\ell^{2}$ bound\\
\midrule
$\rho_{ij}$ & $S_{ij}$ & $\hat\rho\le x\circledast x$ & $\mathsf c_2\Phi_N$\\
$\zeta_{ij}$ & $S_{i+1,j}$ & $\hat\zeta_{ij}\le(x\circledast x)_{i+1,j}$ & $\mathsf c_2\Phi_N$\\
$F^{(j)}=-\partial_t^{j-1}\rho$ & $m_jG^{j}$ & $f_j\le4\sqrt{\beta_t}\,t\,\hat\rho_{0,j-1}$ & $4\mathsf c_2\sqrt{\beta_t}\,t\Phi_N$\\
$\varsigma_m$ & $m_mG^{m}$ & $\hat\varsigma\le\sum_nf^{\circledast n}/n!$ & $8\mathsf c_2\sqrt{\beta_t}\,t\Phi_N$\\
$\lambda_l$ & $S_{1,l}$ & $\hat\lambda\le\hat\zeta_{0\cdot}+\hat\varsigma\circledast\hat\zeta_{0\cdot}$ & $2\mathsf c_2\Phi_N$\\
$\partial_s\varsigma_m$ & $m_1m_mBG^{m}$ & from~\eqref{eq:varsigma} and Lemma~\ref{lem:comm} & $16\mathsf c_2\sqrt{\beta_t}\,t\Phi_N$\\
$\partial_s\lambda_l$ & $S_{2,l}$ & from Lemma~\ref{lem:comm} & $2\mathsf c_2\Phi_N$\\
\bottomrule
\end{tabular}
\caption{The scalar coefficients of~\eqref{eq:Cab}--\eqref{eq:dsC}, normalized. The pointwise bounds are Leibniz sums turned into convolutions, using $m_{j-1}/m_j\le4$ and $1/G=\sqrt{\beta_t}\,t$. The $\ell^{2}$ bounds follow by Lemma~\ref{lem:conv}; for $\varsigma$ we use $\mathsf c_1\|f\|\le1$, so that $\sum_n\mathsf c_1^{n-1}\|f\|^{n}/n!\le2\|f\|$.}
\label{tab:coeff}
\end{table}

\emph{The nonlinear terms.} We bound $2\sum S_{ab}^{-2}\operatorname{Re}(\bar Z_{ab}R_{ab})\le2\sum x_{ab}\hat R_{ab}$, with $\hat R_{ab}=|R_{ab}|/S_{ab}$, term by term in~\eqref{eq:Rab}--\eqref{eq:dsC}. Each term is normalized as above, and then Lemma~\ref{lem:conv} is applied in the form $\sum xy\le\|x\|\|y\|$, together with Young's inequality against $\mathcal G$ where there is growth in the indices. For example, the $\rho$-part of $L_{a,b+1}$ normalizes to $(\hat\rho\circledast\tilde x)_{ab}$, because $\binom{a+1}{i+1}m_im_{a-i}/m_a\le(a-i+1)\,\mathsf k(a;i,a-i)$. Its contribution is at most
\[
2\mathsf c_2^{2}\Phi_N^{3/2}\|\tilde x\|\le2\sqrt2\,\mathsf c_2^{2}\Phi_N^{2}+2\mathsf c_2^{2}\Phi_N^{3/2}\sqrt{32\beta_st\mathcal G}\le\Big(2\sqrt2\,\mathsf c_2^{2}+\frac{32\mathsf c_2^{4}\beta_s t\Phi_N}\varepsilon\Big)\Phi_N^{2}+\varepsilon\,\mathcal G,\qquad\varepsilon=\tfrac1{20}.
\]
The terms with the most growth in the indices are $C_{a+1,b}$ and $\varsigma_mZ_{a+2,b-m}$, which normalize with the factor $\sqrt{\mu_a\mu_{a+1}}/(\beta_st)\sim a^{2}/t$. For $a\ge1$ this growth sits on $x_{a+1,b}$ or $x_{a+2,\cdot}$, whose shares are of order $a^{2}/(\beta_st)$, and the coefficient $\hat\varsigma$ or $\sqrt{\beta_t}\,t\,\hat\lambda$ is $O(\sqrt{\beta_t}\,t\Phi_N)$, so only a small fraction of $\mathcal G$ is used. For $a=0$ the factor $\sqrt{\mu_0\mu_1}$ is bounded, and the factor $t\Phi_N$ carried by the coefficient cancels the $1/t$, which leaves a multiple of $\Phi_N^{2}$. This is where the choice $\sqrt{\beta_t}/\beta_s=\frac1{16}$ enters. Table~\ref{tab:terms} lists all the terms.

\begin{table}[ht]
\centering\small
\renewcommand{\arraystretch}{1.25}
\begin{tabular}{@{}lllr@{}}
\toprule
term & normalized bound for $\hat R_{ab}$ & fraction of $\mathcal G$ & coefficient of $\Phi_N^{2}$\\
\midrule
$\rho$-part of $L_{a,b+1}$ & $(\hat\rho\circledast\tilde x)_{ab}$ & $\varepsilon$ & $6200$\\
$\zeta$-part of $L_{a,b+1}$ & $(\hat\zeta'\circledast x)_{ab}$ & $0$ & $3750$\\
$C_{a+1,b}$ & $\frac{\sqrt{\mu_a\mu_{a+1}}}{\beta_st}\hat C_{a+1,b}$ & $0.003$ & $127$\\
$\varsigma_mZ_{a+2,b-m}$ & $\frac{\sqrt{\mu_a\mu_{a+1}}}{\beta_st}(\hat\varsigma\circledast x_{a+2,\cdot})_b$ & $5\cdot10^{-4}$ & $64$\\
$(\partial_s\varsigma_m)Z_{a+1,b-m}$ & $\frac{\sqrt{\mu_a}}{4\beta_st}(\widehat{\partial_s\varsigma}\circledast x_{a+1,\cdot})_b$ & $\varepsilon$ & $0.1$\\
$\varsigma_mC_{a+1,b-m}$ & as for $\varsigma_mZ_{a+2,b-m}$, with $\hat C_{a+1,\cdot}$ & $10^{-3}$ & $1$\\
$(\partial_s\lambda_l)Z_{a,b-1-l}$ & $\frac89\frac{\sqrt{\beta_t}}{\beta_s}(\widehat{\partial_s\lambda}\circledast x_{a,\cdot})_{b-1}$ & $0$ & $72$\\
$\lambda_lZ_{a+1,b-1-l}$ & $\sqrt{\mu_a}\frac{\sqrt{\beta_t}}{\beta_s}(\hat\lambda\circledast x_{a+1,\cdot})_{b-1}$ & $\varepsilon$ & $0.03$\\
$\lambda_lC_{a,b-1-l}$ & as for $\lambda_lZ_{a+1,b-1-l}$, with $\hat C_{a,\cdot}$ & $10^{-3}$ & $1$\\
defect $\mathcal E$ & by~\eqref{eq:Chat} & $10^{-6}$ & $0.01$\\
trade remainder & & $10^{-6}$ & $0.02$\\
time weight & & $0.1935$ & ---\\
\midrule
total & & $<0.35$ & $<1.1\cdot10^{4}$\\
\bottomrule
\end{tabular}
\caption{The terms of $(\partial_t-\partial_s^{2})\Phi_N$, with $\beta_s=2^{-8}$, $\beta_t=2^{-24}$, $t\Phi_N\le10^{-4}$ and $\varepsilon=\frac1{20}$. Each entry is an upper bound. The $\rho$-part of $L$ is computed in the text; the others are computed in the same way. For $C_{a+1,b}$ the fraction is $8\sqrt{\delta_1}$, with $\delta_1=2\mathsf c_1^{2}\|\hat\varsigma\|^{2}+512\mathsf c_1^{2}\beta_tt^{2}\|\hat\lambda\|^{2}\le1.05\cdot10^{-7}$.}
\label{tab:terms}
\end{table}

\emph{The maximum principle.} By the two tables, $(\partial_t-\partial_s^{2})\Phi_N\le C_\Phi\Phi_N^{2}-0.65\,\mathcal G\le C_\Phi\Phi_N^{2}$ with $C_\Phi=1.1\cdot10^{4}$, wherever $t\Phi_N\le10^{-4}$. At a spatial maximum $\partial_s^{2}\Phi_N\le0$. Comparing $\max_x\Phi_N$ with the solution of $y'=C_\Phi y^{2}$, $y(0)=M$, gives $\max_x\Phi_N\le M/(1-C_\Phi Mt)\le2M$ for $t\le c_B/M$, since $c_B\le1/(2C_\Phi)$. Then $t\Phi_N\le2c_B<10^{-4}$, so the bootstrap hypothesis holds on the whole interval, by continuity of $\max_x\Phi_N$ in $t$. The constants do not depend on $N$, and the conclusion follows by letting $N\to\infty$, since $|Z_{ab}|\le S_{ab}\Phi_N^{1/2}$.
\end{proof}

\subsubsection{From the mixed estimate to the coordinates}\label{sec:coords}

The proof of Theorem~\ref{thm:AN} works in the coordinates $(\xi,t)$ and the gauge of the theorem. It needs four facts about a class of functions with normalized factorial bounds, which we record first. Let $\mathcal R=\{|\xi|\le1/P,\ |t-t'|\le1/Q\}$, with $P,Q$ fixed in the proof. For a function $f$ on $\mathcal R$, real or complex, put
\[
\hat f_{ab}=\frac{\sup_{\mathcal R}|\partial_\xi^{a}\partial_t^{b}f|}{m_am_bP^{a}Q^{b}},\qquad f\in\mathcal N(K)\iff\hat f_{ab}\le K\text{ for all }a,b .
\]
In generating-function form, $\sum_{a,b}\frac{|\partial_\xi^{a}\partial_t^{b}f|}{a!\,b!}z^{a}w^{b}\ll K\varphi_P(z)\varphi_Q(w)$, where $\varphi_P(z)=\sum_n\frac{(Pz)^{n}}{(n+1)^{2}}$ and $\ll$ means that the inequality holds coefficientwise. The row sums of Lemma~\ref{lem:conv} say that $\varphi_P^{2}\ll \mathsf c_1\varphi_P$. We use the same notation for a family of normal fields, such as $D^{b}E^{a}\psi$, in place of the derivatives of $f$.

\begin{lemma}[The class $\mathcal N$]\label{lem:classN}
\begin{enumerate}[label=(\roman*)]
\item If $f\in\mathcal N(K_f)$ and $g\in\mathcal N(K_g)$, then $fg\in\mathcal N(\mathsf c_2K_fK_g)$. The same holds for $\bar fg$, and for the inner product of two families of normal fields.
\item If $\hat F_{ab}\le K$ for $(a,b)\ne(0,0)$, then $\widehat{(e^{F})}_{ab}\le\sup_{\mathcal R}|e^{F}|\,(e^{\mathsf c_2K}-1)/\mathsf c_2$ for $(a,b)\ne(0,0)$. In one variable, $\mathsf c_1$ replaces $\mathsf c_2$.
\item If $|\partial_\xi^{a}\partial_t^{b}g|\le K\,m_{a+1}m_bP^{a+1}Q^{b}$ on $\mathcal R$, then $\int_0^{\xi}g\in\mathcal N(K)$.
\item If $g\in\mathcal N(K)$, then $\int_{t'}^{t}g\in\mathcal N(4K/Q)$.
\end{enumerate}
\end{lemma}

\begin{proof}
(i) is Leibniz in each variable together with the row sums. For families of normal fields it holds because $D$ and $E$ are metric and equal $\partial_t$ and $\partial_\xi$ on scalars. (ii) By the exponential formula, $|\partial^{\alpha}e^{F}|\le\sup|e^{F}|\,Y_\alpha(|\partial F|)$, where $Y_\alpha$ is the complete Bell polynomial. The majorant of the exponent is $K(\varphi_P\varphi_Q-1)$, and $(\varphi_P\varphi_Q-1)^{n}\ll \mathsf c_2^{\,n-1}(\varphi_P\varphi_Q-1)$, because $(\varphi_P\varphi_Q)^{n}\ll \mathsf c_2^{\,n-1}\varphi_P\varphi_Q$ and the left side has no constant term. (iii) For $a\ge1$ the $(a,b)$ derivative is $\partial_\xi^{a-1}\partial_t^{b}g$, and $m_{(a-1)+1}=m_a$. For $a=0$ it is at most $|\xi|\,Km_1Pm_bQ^{b}\le\frac K4m_bQ^{b}$. (iv) $m_{b-1}\le4m_b$ and $|t-t'|\le1/Q$.
\end{proof}

\begin{proof}[Proof of Theorem~\ref{thm:AN}]
Rescale so that $M=1$ and $t_1=0$. Then $\psi$ scales like $M^{1/2}$, $\nu$ is unchanged, and space and time radii $r,r'$ become $rM^{-1/2}$ and $r'M^{-1}$.

\emph{The window.} Put $t_0=t'-\frac12c_B$. Then $[t_0,t_0+c_B]\subset[-2,1]$, so $|k|^{2}\le1$ at $t_0$, and Theorem~\ref{thm:mixed} applies on $[t_0,t_0+c_B]$. For $|t-t'|\le\frac14c_B$ we have $t-t_0\ge\frac14c_B$, so
\begin{equation}\label{eq:window}
|Z_{ab}|\le\sqrt2\,m_am_bB_0^{a}G_0^{b},\qquad B_0=(\tfrac14\beta_s c_B)^{-1/2}<4771,\qquad G_0=\frac4{\sqrt{\beta_t}\,c_B}<3.65\cdot10^{8}.
\end{equation}

\emph{Coordinates and gauge.} By definition $\nu(\cdot,t')\equiv1$, and $\nu_t=-\rho\nu$. On real scalars $E=\partial_\xi$. Take the Bishop frame $(e_1,e_2)$, with $(T,e_1,e_2)$ positively oriented, that is parallel in $s$ at every time and $\nabla_t$-parallel along $\xi=0$; then $\psi=\langle k,e_1\rangle+i\langle k,e_2\rangle$ is a function of $(\xi,t)$. Since the frame is parallel in $\xi$, $E$ acts on the components as $\partial_\xi$, so $\partial_\xi^{a}\psi=E^{a}\psi$. In time the frame rotates, and we define $\varpi$ by $\partial_t=D+i\varpi$ on components. Then $\varpi(0,t)=0$, and $\psi_t=D\psi+i\varpi\psi=\psi_{ss}+\rho\psi+i\varpi\psi$; this is the gauge of Lemma~\ref{lem:intrinsic}. Since $[\partial_t,\partial_\xi]=0$ on functions and $[D,E]=i\nu\zeta$, we get $0=[D+i\varpi,E]=i\nu\zeta-i\varpi_\xi$. Hence
\begin{equation}\label{eq:gauge}
\varpi(\xi,t)=\int_0^{\xi}\nu\zeta(\xi',t)\,d\xi',\qquad\nu\zeta=\operatorname{Im}(\bar\psi\,E\psi),
\end{equation}
and $\partial_s\varpi=\zeta$. Finally, put $Y_{ab}=D^{b}E^{a}\psi$. Like $Z_{ab}$, these are normal fields, with the time derivatives outermost.

\emph{The bounds.} Take $Q=G_0$ and $P=8\mathsf c_1^{2}K_\nu B_0$ with $K_\nu=1.01$, so that $P<1.67\cdot10^{6}$ and $Q<3.65\cdot10^{8}$. Then $\mathcal R$ lies inside the window of~\eqref{eq:window}, since $1/Q<\frac14c_B$. We show:
\begin{enumerate}[label=(\alph*)]
\item $Y\in\mathcal N(1.45)$;
\item $\nu\in\mathcal N(K_\nu)$, with $\hat\nu_{ab}<2\cdot10^{-5}$ for $(a,b)\ne(0,0)$;
\item $\varpi\in\mathcal N(2.11\mathsf c_2)$;
\item $\psi$ and $\psi^{*}$ lie in $\mathcal N(1.46)$.
\end{enumerate}

For (a), fix $t$. Since the frame is parallel in $\xi$, $\psi(\xi,t)$ is $\psi$ as a function of arclength, composed with $\xi\mapsto s(\xi,t)$, where $\partial_\xi s=\nu$. So Fa\`a di Bruno's formula gives $E^{a}\psi=\sum_{j\le a}\mathcal B_{a,j}\,\partial_s^{j}\psi$, where the $\mathcal B_{a,j}$ are the partial Bell polynomials in $\partial_\xi s,\partial_\xi^{2}s,\dots$. They are scalars, so by Leibniz in $t$,
\[
Y_{ab}=\sum_j\sum_l\binom bl(\partial_t^{l}\mathcal B_{a,j})\,Z_{j,b-l}.
\]
In generating functions, $\sum_{a,b}Y_{ab}\frac{z^{a}w^{b}}{a!\,b!}=\sum_j\frac{\Delta s(z,w)^{j}}{j!}\mathcal Z_j(w)$, where $\Delta s=\sum_{a\ge1,b}\partial_\xi^{a}\partial_t^{b}s\,\frac{z^{a}w^{b}}{a!\,b!}$ and $\mathcal Z_j(w)=\sum_bZ_{jb}\frac{w^{b}}{b!}$. By~\eqref{eq:window}, $\mathcal Z_j\ll\sqrt2\,m_jB_0^{j}\varphi_{G_0}$. Since $\partial_\xi^{a}s=\partial_\xi^{a-1}\nu$ for $a\ge1$ and $m_{a-1}/a!\le4/(a+1)^{2}$, the bound (b) gives $\Delta s\ll\frac{4K_\nu}P(\varphi_P-1)\varphi_Q$. With $q=4K_\nu B_0/P=1/(2\mathsf c_1^{2})$, and $(\varphi_P-1)^{j}\varphi_Q^{j}\varphi_{G_0}\ll \mathsf c_1^{2j-1}(\varphi_P-1)\varphi_Q$ for $j\ge1$ (as $G_0\le Q$), we get
\[
\hat Y_{ab}\le\sqrt2\Big(1+\sum_{j\ge1}\frac{(\mathsf c_1^{2}q)^{j}}{\mathsf c_1(j+1)^{2}}\Big)=\sqrt2\Big(1+\frac1{\mathsf c_1}\sum_{j\ge1}\frac{2^{-j}}{(j+1)^{2}}\Big)<1.45 .
\]

For (b), $\rho=|\psi|^{2}$ is the inner product of $Y_{00}$ with itself, so $\rho\in\mathcal N(1.45^{2}\mathsf c_2)\subset\mathcal N(2.11\mathsf c_2)$ by (a) and Lemma~\ref{lem:classN}(i). Since $\nu(\cdot,t')=1$, $F=\log\nu=-\int_{t'}^{t}\rho$, so $F\in\mathcal N(8.44\mathsf c_2/Q)$ by Lemma~\ref{lem:classN}(iv), and $\sup_{\mathcal R}|F|\le2.11\mathsf c_2/Q$. As $\mathsf c_2\cdot8.44\mathsf c_2/Q<10^{-4}$, Lemma~\ref{lem:classN}(ii) gives $\hat\nu_{00}\le e^{2.11\mathsf c_2/Q}<1.001$ and $\hat\nu_{ab}<2\cdot10^{-5}$ otherwise. The proofs of (a) and (b) use each other, but only in lower order, so we argue by induction on the spatial order $A$. The coefficient of $z^{A+1}$ in the proof of (a) involves $\nu$ only through $\partial_\xi^{\le A}\nu$, and the spatial order $A+1$ of (b) involves only $Y_{a\cdot}$ with $a\le A+1$. The case $A=0$ needs no $\nu$, since $Y_{0b}=Z_{0b}$. The constants $1.45$ and $1.01$ are the same at every stage, so the induction closes.

For (c), $\partial_\xi^{a}\partial_t^{b}(\nu\zeta)=\operatorname{Im}\sum\binom a{a_1}\binom b{b_1}\overline{Y_{a_1b_1}}\,Y_{a_2+1,b_2}$, summed over $a_1+a_2=a$ and $b_1+b_2=b$. Since $\binom a{a_1}\le\binom{a+1}{a_1}$, normalizing at $(a+1,b)$ gives a partial row of the kernel in each variable, so $|\partial_\xi^{a}\partial_t^{b}(\nu\zeta)|\le2.11\mathsf c_2\,m_{a+1}m_bP^{a+1}Q^{b}$. Lemma~\ref{lem:classN}(iii) and~\eqref{eq:gauge} give (c). The bound uses only $\xi'\in[0,\xi]$, so the total twist of the curve never enters.

For (d), put $W=\int_{t'}^{t}\varpi$. Then $D+i\varpi=e^{-iW}De^{iW}$, so
\[
\partial_t^{b}\partial_\xi^{a}\psi=(D+i\varpi)^{b}E^{a}\psi=\sum_l\binom blg_l\,Y_{a,b-l},\qquad g_l=e^{-iW}\partial_t^{l}e^{iW},
\]
with $g_0=1$. By (c), the derivatives $\partial_t^{j}W=\partial_t^{j-1}\varpi$, normalized by $m_jQ^{j}$, are at most $4\cdot2.11\mathsf c_2/Q$. Since $|e^{\pm iW}|=1$ at real points, Lemma~\ref{lem:classN}(ii) in one variable gives $|g_l|\le18\mathsf c_2Q^{-1}m_lQ^{l}$ for $l\ge1$. The row sums then give $\hat\psi_{ab}\le1.45(1+18\mathsf c_1\mathsf c_2/Q)<1.46$. Only time derivatives of $W$ occur, because all the $\xi$-derivatives sit inside $E^{a}$. At real points $\psi^{*}=\bar\psi$, which has the same derivative bounds.

\emph{Holomorphy.} Since $m_am_b\le a!\,b!$, Taylor's theorem with remainder shows that each of $\psi,\psi^{*},\nu,\varpi$ equals its Taylor series at $(0,t')$ on $D(0,1/P)\times D(t',1/Q)$, with coefficients at most $K\,P^{a}Q^{b}/((a+1)^{2}(b+1)^{2})$. Put
\[
c_0=\frac1{2Q}=\frac{\sqrt{\beta_t}\,c_B}8=2^{-15}c_B,\qquad C_0=2 .
\]
Then $c_0\le\frac1{2P}\le\frac12$, so $U$ lies in the polydisc of half the radii, and summing the series there gives $|\psi|,|\psi^{*}|\le2$ and, since $\nu(\cdot,t')\equiv1$, $|\nu-1|<10^{-5}$ by (b). The Taylor coefficients of $\psi^{*}$ are the conjugates of those of $\psi$, so the extension of $\psi^{*}$ is $\overline{\psi(\bar\xi,\bar t)}$ on all of $U$.

\emph{The complexified system.} At real points, $\psi$, $\nu$ and $\varpi$ satisfy~\eqref{eq:intrinsic}, by the gauge paragraph above, so the complexified system holds on $U$ by the identity theorem.

Undo the scaling. The time radius is $c_0M^{-1}\le\frac12M^{-1}$, so the real times of $U$ stay inside $[t_1-\frac1M,t_1+\frac1M]$, where the hypothesis holds.
\end{proof}

We write $\kappa^{2}=\psi\psi^{*}$ for the holomorphic continuation of $\kappa^{2}$.

\section{Time derivatives from one time slice}\label{app:nagumo}

This appendix proves the estimate behind the descent in time (Lemma~\ref{lem:time}). A local solution of the heat equation need not be analytic in time (Tychonoff's example~\cite{Ty}, \cite{Jo}); Kovalevskaya already observed that its formal power series in $t$ can diverge~\cite{Kow}, and in general it is only of Gevrey class~$2$ in time. The point is to make the constants explicit and independent of the level.

For a holomorphic $f$ on $D=D(x',w)$, put $\delta(z)=w-|z-x'|$ and define the \emph{Nagumo norms} $\|f\|_k=\sup_D|f|\,\delta^{k}$, as in Nagumo's proof of the Cauchy--Kovalevskaya theorem~\cite{Na}; see also~\cite{Ni}. They satisfy
\begin{gather*}
\|\partial f\|_{k+1}\le e(k+1)\|f\|_k,\qquad\|fg\|_{j+k}\le\|f\|_j\|g\|_k,\\
\|f\|_{k+1}\le w\|f\|_k,\qquad\Big\|\int_{x'}f\Big\|_{k-1}\le\frac{\|f\|_k}{k-1}\ \ (k\ge2),
\end{gather*}
where in the last, $f$ is integrated along the radius.

\begin{lemma}[Combinatorics]\label{lem:comb}
For all $l\ge0$:
\begin{gather*}
\text{(i)}\ \sum_{j=0}^{l}\binom lj\frac{(2j)!(2l-2j)!}{(2l)!}\le2.4,\qquad
\text{(ii)}\ \sum_{j=1}^{l}\binom lj\frac{(2j)!(2l+2-2j)!}{(2l+2)!}\le0.2,\\
\text{(iii)}\ \sum_{a+b+c=l}\frac{l!}{a!b!c!}\frac{(2a)!(2b)!(2c)!}{(2l)!}\le4.3,\qquad
\text{(iv)}\ \sum_{j=1}^{l}\binom lj\frac{(2j+1)!(2l-2j+1)!}{(2l+2)!}\le0.6 .
\end{gather*}
\end{lemma}

\begin{proof}
Comparing coefficients in $(x+y)^{2l}=((x+y)^{l})^{2}$ gives $\binom{2l}{2j}\ge\binom lj^{2}$, and $(x+y+z)^{2l}$ gives the multinomial analogue; for (iv), also $\binom{2l+2}{2j+1}\ge3\binom lj^{2}$. So each sum is bounded by a sum of the form $\sum_j\binom lj^{-1}$ (or its multinomial analogue), which is $2+O(1/l)$, and this gives the bounds for all large $l$. The finitely many small $l$ can be checked directly (this is done in the Lean formalization).
\end{proof}

\begin{theorem}[Time derivatives from one time slice]\label{thm:nagumo}
At a real time $t$, use the material coordinate $z$ equal to arclength at $t$, so that $\nu(\cdot,t)=1$, and fix the gauge by $\varpi(x',\cdot)=0$. Suppose $|\psi|,|\psi^{*}|\le\varepsilon'$ on $D(x',w)$, with $\varepsilon'w\le c_{\rm N}:=\frac16$. Then, with $\mathsf A=e^{2}+1$ and for every $l\ge0$,
\[
\|\partial_t^{l}\psi(\cdot,t)\|_{2l}\le\varepsilon'\mathsf A^{l}(2l)!,\qquad\text{hence}\qquad|\partial_t^{l}\psi|\le\varepsilon'\mathsf A^{l}(2l)!\,(2/w)^{2l}\ \text{ on }D(x',w/2).
\]
\end{theorem}

\begin{proof}
Put $\rho=\nu^{-2}$. Since $\nu_t=-\psi\psi^{*}\nu$ and $-\nu^{-3}\nu_z=\frac12\rho_z$, the complexified system reads
\[
\psi_t=\rho\,\psi_{zz}+\tfrac12\rho_z\psi_z+(\psi\psi^{*}+i\varpi)\psi,\qquad\rho_t=2\psi\psi^{*}\rho,\qquad\varpi_z=\tfrac1{2i}(\psi^{*}\psi_z-\psi\psi^{*}_z),
\]
together with the conjugate equation for $\psi^{*}$. Differentiating it in time at time $t$ expresses each $\partial_t^{l}\psi(\cdot,t)$ through data at time $t$ alone. At time $t$ we have $\rho=1$ and $\rho_z=0$.

We prove by induction on $l$ that, with $K_\varpi=10$ and all norms on $D(x',w)$ at time $t$,
\begin{align*}
&\text{(a$_l$)}\quad \|\partial_t^{l}\psi\|_{2l},\ \|\partial_t^{l}\psi^{*}\|_{2l}\le\varepsilon'\mathsf A^{l}(2l)!,\\
&\text{(b$_l$)}\quad \|\partial_t^{l}\rho\|_{2l}\le(\varepsilon'w)^{2}\mathsf A^{l}(2l)!\quad(l\ge1),\\
&\text{(c$_l$)}\quad \|\partial_t^{l}\varpi\|_{2l+1}\le K_\varpi\varepsilon'^{2}w\mathsf A^{l}(2l)!.
\end{align*}
Since $\varepsilon'w\le1$, (b$_l$) and $\rho(t)=1$ give $\|\partial_t^{l}\rho\|_{2l}\le\mathsf A^{l}(2l)!$ for all $l\ge0$.

\emph{Base case.} (a$_0$) is the hypothesis. For (c$_0$): Cauchy gives $|\psi_z|,|\psi^{*}_z|\le\varepsilon'/\delta$, so $|\varpi_z|\le\varepsilon'^{2}/\delta$. Integrating along the radius from $x'$, $|\varpi(z)|\le\varepsilon'^{2}\log(w/\delta(z))$. Since $\delta\log(w/\delta)\le w/e$, we get $\|\varpi\|_1\le\varepsilon'^{2}w/e$.

\emph{(c$_l$), $l\ge1$, from (a$_j$), $j\le l$.} Since $\varpi(x',\cdot)\equiv0$, $\partial_t^{l}\varpi=\int_{x'}\partial_t^{l}\varpi_z$. By Leibniz and Nagumo,
\[
\|\partial_t^{l}\varpi_z\|_{2l+1}\le e\varepsilon'^{2}\mathsf A^{l}\sum_j\binom lj(2j)!(2l-2j+1)!\le2.4\,e(2l+1)\varepsilon'^{2}\mathsf A^{l}(2l)!,
\]
by Lemma~\ref{lem:comb}(i). Integrating lowers the index by one and divides by $2l$. Returning to the index $2l+1$ costs a factor $w$. Since $2.4e(2l+1)/(2l)\le K_\varpi$, (c$_l$) follows.

\emph{(b$_{l+1}$), from (a$_j$) and (b$_j$), $j\le l$.} Write $\partial_t^{l+1}\rho=2\partial_t^{l}(\psi\psi^{*}\rho)$. By Leibniz, Lemma~\ref{lem:comb}(iii) and the bound $\|\partial_t^{j}\rho\|_{2j}\le\mathsf A^{j}(2j)!$,
\[
\|\partial_t^{l+1}\rho\|_{2l}\le8.6\,\varepsilon'^{2}\mathsf A^{l}(2l)!,
\]
and $\|\cdot\|_{2l+2}\le w^{2}\|\cdot\|_{2l}$. Since $\mathsf A(2l+1)(2l+2)\ge2\mathsf A>8.6$, (b$_{l+1}$) follows.

\emph{(a$_{l+1}$).} Expand $\partial_t^{l}$ of the right-hand side by Leibniz; all norms below are $\|\cdot\|_{2l+2}$. Since $\rho=1$ at time $t$, Nagumo bounds the principal term $\rho\,\partial_z^{2}\partial_t^{l}\psi$ by $e^{2}(2l+1)(2l+2)\varepsilon'\mathsf A^{l}(2l)!=e^{2}\varepsilon'\mathsf A^{l}(2l+2)!$. The term with $\frac12\rho_z$ and $j=0$ vanishes, since $\rho_z=0$ at time $t$. The remaining Leibniz terms are those with a time derivative of $\rho$, the cubic part and the gauge part. By (b$_j$), (c$_j$), Nagumo and Lemma~\ref{lem:comb}, they total at most $(0.5e^{2}+4.3+2.4K_\varpi)(\varepsilon'w)^{2}\varepsilon'\mathsf A^{l}(2l+2)!$, so
\[
\|\partial_t^{l+1}\psi\|_{2l+2}\le\big(e^{2}+(0.5e^{2}+28.3)(\varepsilon'w)^{2}\big)\varepsilon'\mathsf A^{l}(2l+2)!.
\]
Since $(0.5e^{2}+28.3)/36<1$, this is at most $\varepsilon'\mathsf A^{l+1}(2l+2)!$ when $\varepsilon'w\le\frac16$. The bound for $\psi^{*}$ is the conjugate statement.
\end{proof}

\section{The near-miss lemmas}\label{app:windows}

This appendix states and proves the lemmas behind the Window Theorem (Theorem~\ref{thm:windows}). Each makes one model of \S\ref{sec:tour} rigorous; \S\ref{sec:howproved} pairs them. The notation is that of \S\ref{sec:windows}: inside a normalized window, quantities carry no hats, and (NM) is the setting of \S\ref{sec:nmarcs}.

\emph{Roadmap.} Section~\ref{sec:arcs} describes the geometry of a small minimum of the curvature; this is part~(a) of the theorem. Sections~\ref{sec:lin}--\ref{sec:noopen} prove the flow version of Theorem~\ref{thm:model}(b): a near-miss whose gap does not double has no deficit. We first recenter the window at the near-miss and show that, up to the horizon, its gap follows the future-gap formula of Lemma~\ref{lem:futuregap} (\S\ref{sec:lin}). Parity (\S\ref{sec:parity}) lets us work with even parts, as in the model. The dynamic bound (\S\ref{sec:windowed}) is the analogue of Lemma~\ref{lem:norise}. The static bounds (\S\ref{sec:staticC}) are the analogues of Lemma~\ref{lem:corebound} and Proposition~\ref{prop:modelstatic}, and two of them form part~(b) of the theorem. Section~\ref{sec:noopen} combines the two bounds. Next, the squared gap of a near-miss is holomorphic in time, so Lemma~\ref{lem:fastrare} applies and deficits are rare; this is part~(c) (\S\ref{sec:holoC}). Finally, \S\ref{sec:finite} proves part~(d). Throughout, $N\ge N(P)$ and $\Gamma\ge\Gamma_0(P,N)$ are as large as needed, and each lemma records the conditions it uses.

\begin{remark}[Factors $\pp$]\label{rem:pp}
The exponent of every factor $\pp$ in this appendix depends only on $P$, because such factors arise in only three ways: from Cauchy estimates on $\hat U_{1/2}$ (\S\ref{sec:class}), where each $\partial_\sigma$ costs $300\log\Gamma$ and only boundedly many derivatives are used; from bounded negative powers of a slope or of the arc radius $\ell=b/(4\hat A_2)$, every slope being at least $\Gamma^{-P-1}$; and from counts, namely the $8\hat A_2\Gamma^{P}$ minima of Lemma~\ref{lem:arc}(d) and the $\Gamma^{C_4+1}$ time intervals of Proposition~\ref{prop:deficit}, where $C_4=4P+C$. In \S\ref{sec:finite} no slope bound is assumed, and the exponent is universal. The gap $d$, the threshold $\theta$ and the exponent $N$ never enter a factor $\pp$; where they matter they are written out, as $\cL=\log\frac1d\ge N\log\Gamma$, $\log\frac1\theta$, $\theta^{2}$ or $N^{2}$. This is what allows $N$ to be chosen after $P$: each appeal to ``$N\ge N(P)$'' below asks $N$ to exceed a fixed multiple of the exponent of some $\pp$.
\end{remark}

\subsection{Monotone arcs}\label{sec:arcs}

The first lemma is the V-shaped minimum of the model (Figure~\ref{fig:nearmiss}), in the flow. It gives part~(a) of Theorem~\ref{thm:windows}, and it is used to follow a minimum in time (Lemmas~\ref{lem:lin} and~\ref{lem:holo}), to count minima (Proposition~\ref{prop:deficit}), and in Lemma~\ref{lem:hyst}.

\begin{lemma}[Monotone arcs]\label{lem:arc}
Let a normalized window be given. Let $\sigma_0$ be real with $|\sigma_0|\le\hat T/3$, and use arclength $s$ at time $\sigma_0$. Let $x$ be real with $|x|\le\frac13$, $\beta:=|\partial_{s}\psi(x,\sigma_0)|>0$, and $\kappa(x,\sigma_0)<\beta^{2}/(32\hat A_2)$. Then:
\begin{enumerate}[label=(\alph*)]
\item On $|s-x|\le r:=\beta/(8\hat A_2)$, $\kappa(\cdot,\sigma_0)$ has exactly one critical point $q$. It satisfies $|q-x|\le2\kappa(x)/\beta$, and it is a Morse local minimum with $\partial_{s}^{2}\kappa^{2}(q)\ge\beta^{2}$ and $b_q:=|\partial_{s}\psi(q)|\ge\beta/2$.
\item On the \emph{monotone arc} $|s-q|\le\ell_q:=b_q/(4\hat A_2)$, $\kappa$ is strictly increasing in $|s-q|$, and $\kappa\ge\frac78b_q|s-q|$.
\item $\kappa\le\kappa(x)$ between $x$ and $q$.
\item If $q\ne q'$ are two minima as in (a), their monotone arcs meet at most in an endpoint. In particular $|q-q'|\ge\ell_q+\ell_{q'}$, and at most $4\hat A_2/b_0$ such minima with $b_q\ge b_0$ lie in an interval of length $1$.
\end{enumerate}
\end{lemma}

\begin{proof}
Let $f=\frac12\partial_{s}\kappa^{2}=\operatorname{Re}(\bar\psi\psi_{s})$. With $y=s-x$, write $\psi=\psi(x)+\psi_{s}(x)y+R$, where $|R|\le\hat A_2y^{2}/2$ and $|R'|\le\hat A_2|y|$.

\emph{(a)} For $|y|\le r$,
\[
f'=|\psi_{s}|^{2}+\operatorname{Re}(\bar\psi\psi_{ss})\ge(\beta-\hat A_2|y|)^{2}-\big(\kappa(x)+\beta|y|+\tfrac12\hat A_2y^{2}\big)\hat A_2\ge\tfrac12\beta^{2},
\]
since $\kappa(x)\hat A_2\le\beta^{2}/32$ and $\hat A_2|y|\le\beta/8$. So $f$ is strictly increasing on the segment, with $|f(x)|\le\kappa(x)\beta$. Hence $f$ has a unique zero $q$, with $|q-x|\le2\kappa(x)/\beta<r$, and $f$ changes sign from negative to positive there. Moreover $\partial^{2}_{s}\kappa^{2}(q)=2f'(q)\ge\beta^{2}$, and $b_q\ge\beta-\hat A_2|q-x|\ge\beta/2$.

\emph{(b)} Let $d=\kappa(q)\le\kappa(x)<\beta^{2}/(32\hat A_2)\le b_q^{2}/(8\hat A_2)$. Measure $y$ from $q$. Since $\psi(q)\perp\psi_{s}(q)$,
\[
f\ge b_q^{2}y-d\hat A_2|y|-\tfrac32b_q\hat A_2y^{2}-\tfrac12\hat A_2^{2}|y|^{3}>0\qquad\text{for }0<y\le b_q/(4\hat A_2),
\]
and symmetrically for $y<0$. Also $\kappa\ge b_q|y|-\hat A_2y^{2}/2\ge\frac78b_q|y|$.

\emph{(c)} follows from (a): $f$ has a single sign between $x$ and $q$.

\emph{(d)} follows from Lemma~\ref{lem:disjointarcs} and (b), by counting disjoint arcs of length at least $b_0/(2\hat A_2)$, using $b_0\le\hat A_2/8$ (\S\ref{sec:class}).
\end{proof}

\subsection{Recentering and linearization over the horizon $\mathfrak h$}\label{sec:lin}

This is the rigorous form of the model of \S\ref{sec:opening}: the in-plane part stays close to $bs$, and the out-of-plane part solves the heat equation, up to errors that are small over the horizon $\mathfrak h$.

\emph{The horizon exponent.} The horizon $\mathfrak h=d^{1/2}\Gamma^{-C_*}$ of \S\ref{sec:nmarcs} uses $C_*=P+C_{\mathfrak h}$. We fix the universal constant $C_{\mathfrak h}\ge2$ large enough for the three places where it is used: the proof of Lemma~\ref{lem:lin}, hypothesis~(ii) in the proof of Lemma~\ref{lem:window}, and the outer end in the proof of Lemma~\ref{lem:static}(ii). Each of these says what it needs.

\emph{Recentering.} In (NM) the near-miss sits at a general point $(q,\sigma_0)$ of the window. There the coordinate $\xi$ need not be arclength, since $\nu(\cdot,\sigma_0)\equiv1$ holds only at the central time, and the gauge is normalized at $\xi=0$ rather than at $q$. The linearization needs both normalizations at the near-miss. So we first move the near-miss to the center of a new window. This is used in Proposition~\ref{prop:noopen}.

\begin{lemma}[Recentering]\label{lem:recentre}
Let a normalized window in $\fE(\eta)$ be given, and let $(q,\sigma_0)$ be a real point with $|q|\le\frac14$ and $|\sigma_0|\le\hat T/4$. Put $\mu=\frac14$, and let $s^{-1}$ be the inverse of the arclength map $\xi\mapsto s(\xi)=\int_q^{\xi}\nu(\cdot,\sigma_0)$ at time $\sigma_0$, measured from $q$. Then $(q,\sigma_0)$ is the center of a new normalized window, which covers a region of the old one of size $\mu$ in space and $\mu^{2}$ in time: there are a window $(\psi',\psi'^{*},\nu',\varpi')\in\fE(\eta)$ with the same $\hat T$, and a phase $\alpha(\sigma')$, holomorphic and real at real times, such that
\[
\psi'(\xi',\sigma')=\mu\,e^{i\alpha(\sigma')}\,\psi\big(s^{-1}(\mu\xi'),\,\sigma_0+\mu^{2}\sigma'\big).
\]
\begin{enumerate}[label=(\roman*)]
\item At real points, curvatures are multiplied by $\mu$, and arclengths and times by $\mu^{-1}$ and $\mu^{-2}$. So $\tau'=\mu\tau$, $B'=\mu B$, $u'=u/\mu$, and at a fixed time $\kappa'\tau'^{2}ds'=\mu^{2}\kappa\tau^{2}ds$ and $\kappa'B'^{2}ds'=\mu^{2}\kappa B^{2}ds$.
\item $\nu'(\cdot,0)\equiv1$ and $\varpi'(0,\cdot)\equiv0$. If $q$ is a critical point of $\kappa(\cdot,\sigma_0)$, with $d=\kappa(q,\sigma_0)$ and $b=|\partial_s\psi(q,\sigma_0)|$, then the constant in $\alpha$ can be chosen so that $\psi'(0,0)=-i\mu d$ and $\partial_{\xi'}\psi'(0,0)=\mu^{2}b$.
\end{enumerate}
\end{lemma}

\begin{proof}
\emph{Arclength.} The map $s$ is holomorphic on $D(0,1)$, real on real points by \ref{W1}, and $|s'-1|=|\nu-1|<\frac14$ (\S\ref{sec:class}). So $s$ is univalent on $D(q,\frac12)$ with image containing $D(0,\frac38)$, and its inverse $s^{-1}$ is real and increasing on real points, with $(s^{-1})'=1/\nu(s^{-1},\sigma_0)$.

\emph{The phase.} On $|\xi|\le\frac14$ the Cauchy estimate on discs of radius $\frac34$ gives $|\psi_\xi|,|\psi^{*}_\xi|\le4$, so $|\varpi_\xi|\le12$ by \ref{W3}. Since $\varpi(0,\cdot)=0$ and $|q|\le\frac14$, this gives $|\varpi(q,\cdot)|\le3$ on $D(0,\hat T)$. The times $\sigma_0+\mu^{2}\sigma'$ with $|\sigma'|<\hat T$ lie in $D(0,\hat T)$, since $\frac14+\mu^{2}<1$. So
\[
\alpha(\sigma')=\alpha_0-\eta\mu^{2}\int_0^{\sigma'}\varpi(q,\sigma_0+\mu^{2}r)\,dr,\qquad\text{that is,}\qquad\alpha'=-\eta\mu^{2}\varpi(q,\sigma_0+\mu^{2}\sigma'),
\]
is holomorphic on $D(0,\hat T)$, and real on real points. Moreover $|\operatorname{Im}\alpha|\le3\eta\mu^{2}\hat T\le\frac1{240}$, because $\eta\hat T\le\frac1{45}$.

\emph{The new window.} On $D(0,1)\times D(0,\hat T)$, with $s^{-1}$ and the old functions evaluated at $(s^{-1}(\mu\xi'),\sigma_0+\mu^{2}\sigma')$ (note $\mu<\frac38$), put
\[
\psi'=\mu e^{i\alpha}\psi,\qquad\psi'^{*}=\mu e^{-i\alpha}\psi^{*},\qquad\nu'=\nu\cdot(s^{-1})'(\mu\xi'),\qquad\varpi'=\mu^{2}\big(\varpi-\varpi(q,\sigma_0+\mu^{2}\sigma')\big).
\]
We check \ref{W1}--\ref{W4}. \ref{W1} is immediate. For \ref{W2}: $|\psi'|,|\psi'^{*}|\le3\mu e^{1/240}<3$; $\nu'(\cdot,0)\equiv1$, because $(s^{-1})'=1/\nu$ at time $\sigma_0$; and $\varpi'(0,\cdot)\equiv0$, because $s^{-1}(0)=q$. For \ref{W3}: the operator $\nu^{-2}\partial_\xi^{2}-\nu^{-3}\nu_\xi\partial_\xi=\partial_s^{2}$ is invariant under $\xi=s^{-1}(x)$; the rescaling multiplies each term of the $\psi$-equation by $\mu^{3}$; and the phase replaces $\varpi$ by $\varpi-\varpi(q,\cdot)$. For \ref{W4}: $\operatorname{Im}(\bar\psi'\psi'_{\xi'})=\mu^{3}\,(s^{-1})'\operatorname{Im}(\bar\psi\psi_\xi)>0$.

\emph{(i)} At real points $ds'=\nu'd\xi'=\mu^{-1}\nu\,d\xi=\mu^{-1}ds$ and $d\sigma'=\mu^{-2}d\sigma$. The rest follows from $\kappa'=\mu\kappa$ and $\tau=\zeta/\kappa^{2}$.

\emph{(ii)} is the normal form of \S\ref{sec:model}, achieved by the choice of $\alpha_0$.
\end{proof}

We therefore first work in the centered setting:
\begin{itemize}
\item[(NM$_0$)] (NM) holds with $\sigma_0=0$, $q=0$, $\psi(0,0)=-id$ and $\partial_\xi\psi(0,0)=b$, except that only $b\ge\Gamma^{-P-1}$ is required.
\end{itemize}
By Lemma~\ref{lem:recentre}, a pair as in (NM) becomes a pair as in (NM$_0$) in the recentered window. Its gap and slope are $\mu d\le\Gamma^{-N}$ and $\mu^{2}b\ge\Gamma^{-P-1}$, since $\Gamma\ge16$. In (NM$_0$), $\xi$ is arclength at time $0$; we write $y$ for it. We still write $\sigma_0$ for the near-miss time, although it is $0$ here, so that the formulas also read correctly in (NM).

Write $\psi=X+iY$. At time $\sigma_0$ let $Q=yY'-Y$, which is the profile of the linear model (Definition~\ref{def:linmodel}), let $Y_e$ be the even part of $Y$, and set
\[
Q_e=yY_e'-Y_e,\qquad W=\frac{Q_e-d}{y^{2}},\qquad\Phi_h(y)=\sqrt{h/\pi}\,e^{-y^{2}/4h}.
\]
So $Q_e$ is the even part of $Q$.
Let $\chi$ be an even $C^{2}$ cutoff, equal to $1$ on $|y|\le\ell/2$ and supported in $|y|\le\ell$, with $|\chi'|\le C/\ell$ and $|\chi''|\le C/\ell^{2}$. Tildes denote multiplication by $\chi$.

\begin{lemma}[Linearization]\label{lem:lin}
Assume (NM$_0$). For $0<h\le \mathfrak h$ the minimum persists: at time $\sigma_0+h$ there is a unique critical point of $\kappa$ within $\pp(d+h)$ of $q$, and it is a Morse minimum. These minima form a continuous branch, whose gap we denote $g(\sigma_0+h)$, and the gap is predicted to within $d/\Gamma$:
\[
\Big|\,g(\sigma_0+h)-\Big(d-\int_{\R}\tilde W\,\Phi_h\,dy\Big)\Big|\le\frac d\Gamma .
\]
\end{lemma}

The predicted gap $d-\int\tilde W\Phi_h$ is the future-gap formula of Lemma~\ref{lem:futuregap}, applied to the even profile $Q_e$ cut off at distance $\ell$. The lemma supplies hypothesis~(i) of Lemma~\ref{lem:modelwindow}, in the proof of Lemma~\ref{lem:window}.

\begin{proof}
Throughout the proof, $C$ is universal, $L=300\log\Gamma$, and $p_\varsigma$ is the heat kernel. We first record crude bounds near the near-miss. They suffice, because they cost only $Ch^{2}$ in the Duhamel error below, which is within the horizon. On $|y|\le\ell$ and $r\in[\sigma_0,\sigma_0+h]$,
\[
|\partial_\sigma\psi|,\ |\partial_\sigma\partial_y\psi|\le CL,\qquad|\psi|\le CL(d+|y|+h),\qquad|\varpi|\le CL|y|(d+|y|+h),
\]
\[
|\nu-1|\le12h,\qquad|\nu_y|\le48h.
\]
The first two bounds are Cauchy estimates. The others follow from the normal form and \ref{W3}. At $(0,\sigma_0)$ we have $\psi=-id$ and $\psi_y=b$, and $|\psi_{yy}|\le C$, $|\partial_\sigma\psi|\le CL$, so Taylor's theorem in $(y,r-\sigma_0)$ gives $|\psi|\le CL(d+|y|+h)$. Next, $\varpi(0,\cdot)=0$ and $\varpi_y=\operatorname{Im}(\bar\psi\psi_y)$ at real points, so $|\varpi_y|\le CL(d+|y|+h)$ and hence $|\varpi|\le CL|y|(d+|y|+h)$. Finally, $\nu(\cdot,\sigma_0)\equiv1$ by (NM$_0$), and $\nu_\sigma=-\eta\psi\psi^{*}\nu$ with $|\psi\psi^{*}|\le9$. So $|\nu-1|\le e^{9h}-1\le12h$ at every point of $D(0,1)$ and every complex time within $h$ of $\sigma_0$, for $h\le\frac1{40}$. A Cauchy estimate on the disc of radius $\frac14$ about $y$ then gives $|\nu_y|\le48h$.

\emph{The Gaussian tail.} The cutoff changes $Y$ only at distance at least $\ell/2$ from $0$, far beyond the diffusion length $\mathfrak h^{1/2}$. We record the bounds that make it invisible. Since $\ell=b/(4\hat A_2)$, $b\ge\Gamma^{-P-1}$, $C_*\ge P$, and $d^{-1/4}\ge\Gamma^{P+2}$ (as $d\le\Gamma^{-N}$ and $N\ge4P+8$),
\[
\frac{\ell^{2}}{32\mathfrak h}=\frac{b^{2}\,\Gamma^{C_*}}{512\hat A_2^{2}\,d^{1/2}}\ \ge\ \frac{\Gamma^{-P-2}\,d^{-1/2}}{512\hat A_2^{2}}\ \ge\ \frac{d^{-1/4}}{512\hat A_2^{2}}\ \ge\ 4\cL ,
\]
the last inequality because $d^{-1/4}=e^{\cL/4}$ and $\cL\ge N\log\Gamma$ is large. Hence, for $0<\varsigma\le\mathfrak h$,
\begin{equation}\label{eq:tail}
e^{-\ell^{2}/32\mathfrak h}\le d^{4},\qquad\sup_{|y|\ge\ell/2}p_\varsigma(y)\le\ell^{-1}e^{-\ell^{2}/32\mathfrak h},\qquad\int_{|y|\ge\ell/2}p_\varsigma(y)(1+|y|)\,dy\le3e^{-\ell^{2}/32\mathfrak h},
\end{equation}
the middle bound because $p_\varsigma(y)\le(4\pi\varsigma)^{-1/2}e^{-\ell^{2}/16\varsigma}$ there and $x^{1/2}e^{-x}\le(2e)^{-1/2}$. Below, these exponentials are multiplied by at most $C\ell^{-2}\le C\Gamma^{2P+2}\le d^{-1}$.

The proof compares three quantities: the gap $g$, the value $m(h)=-Y(0,\sigma_0+h)$ at the material point $0$, and the heat-flow prediction $-(p_h*\tilde Y)(0)$. Part~(a) bounds $g-m$; part~(b) bounds the difference between $m$ and the prediction, by Duhamel's formula; and part~(c) evaluates the prediction as the future-gap integral of Lemma~\ref{lem:futuregap}.

\emph{(a) The gap at the material point $0$.} The times $\sigma_0+h$ satisfy $|\sigma_0+h|\le\hat T/3$, since $\mathfrak h\le\Gamma^{-N/2}\le\hat T/12$, so Lemma~\ref{lem:arc} applies at these times. (It is stated in arclength at the time considered; since $|\nu-1|\le12h$, that arclength and $y$ differ by a factor $1+O(h)$, which changes only the constants.) At time $\sigma_0+h$, $|\partial_y\psi(0)|\ge b-CLh\ge b/2$ and $\kappa(0)\le d+CLh$. This is $<b^{2}/(128\hat A_2)$, because $\mathfrak h\le\Gamma^{-N/2}$ and $N>4P+C$. So Lemma~\ref{lem:arc} applies at $x=0$. It gives the unique minimum $y_*$, with $|y_*|\le4(d+CLh)/b$, and continuity of the branch.

The heat equation predicts $m(h)$, the value at the material point $0$, whereas the gap is the value of $\kappa$ at the minimum $y_*$, which drifts. We show that the two differ by $O((d+h)^{2})$. At the minimum $\psi\perp\psi_y$, so $g=\zeta(y_*)/|\psi_y(y_*)|$, where $\zeta>0$ by \ref{W4}. Write $\psi(0)=X_0+iY_0$ and $\psi_y(0)=X_1+iY_1$ at time $\sigma_0+h$, so that $Y_0=-m$ and $\zeta(0)=X_0Y_1+mX_1$. Then
\[
g-m\ =\ \frac{\big(\zeta(y_*)-\zeta(0)\big)+X_0Y_1+m\big(X_1-|\psi_y(y_*)|\big)}{|\psi_y(y_*)|}.
\]
Each term in the numerator is small. By $|\partial_y\zeta|=|\operatorname{Im}(\bar\psi\psi_{yy})|\le\hat A_2\kappa$, and since $\kappa\le\kappa(0)$ between $0$ and $y_*$ (Lemma~\ref{lem:arc}(c)),
\[
|\zeta(y_*)-\zeta(0)|\le\hat A_2\kappa(0)|y_*|\le\frac{4\hat A_2(d+CLh)^{2}}b,\qquad\big|X_1-|\psi_y(y_*)|\big|\le CLh+\hat A_2|y_*| .
\]
Since $X_0=Y_1=0$ and $X_1=b$ at time $\sigma_0$, we have $|X_0|,|Y_1|\le CLh$. Also $|m|\le\kappa(0)$, and $|\psi_y(y_*)|\ge|\psi_y(0)|-\hat A_2|y_*|\ge b/2$. With $b\le\hat A_2/8$, this gives
\[
|g(\sigma_0+h)-m(h)|\le CL^{2}b^{-2}(d+h)^{2}.
\]
The term $X_0Y_1=O(L^{2}h^{2})$ couples the in-plane curvature to the odd part of the out-of-plane curvature. It is this term that forces the horizon: $h^{2}\le d\,\Gamma^{-2C_*}$.

\emph{(b) Duhamel.} $\tilde Y=\chi Y$ solves $\partial_r\tilde Y=\partial_y^{2}\tilde Y+\chi\mathcal N+(\text{cutoff terms})$, where
\[
\mathcal N=\operatorname{Im}\big[(\nu^{-2}-1)\psi_{yy}-\nu^{-3}\nu_y\psi_y+\eta(\psi\psi^{*}+i\varpi)\psi\big],
\]
\[
|\mathcal N|\le Ch+CL^{3}(d+|y|+h)^{3}\qquad\text{on }|y|\le\ell .
\]
The term $Ch$ comes from the two terms with $\nu$, by $|\nu-1|\le12h$ and $|\nu_y|\le48h$; the other comes from the cubic and gauge terms, by the crude bounds and $\eta\le1$. Gaussian moments give $\int p_{\varsigma}(d+|y|+h)^{3}\le C(d+\sqrt\varsigma+h)^{3}$, so the Duhamel integral of $\chi\mathcal N$ at $0$ is at most $Ch^{2}+CL^{3}(hd^{3}+h^{5/2})$. The cutoff terms $-2\chi'Y_y-\chi''Y$ are at most $C\ell^{-2}$ and live on $\ell/2\le|y|\le\ell$, where the Duhamel kernel $p_{h-r}$ is at most $\ell^{-1}e^{-\ell^{2}/32\mathfrak h}$, uniformly in the intermediate time $r$, by~\eqref{eq:tail}. So they contribute at most $C\ell^{-2}e^{-\ell^{2}/32\mathfrak h}\le Cd^{3}$. Hence
\[
\big|m(h)+(p_h*\tilde Y(\cdot,\sigma_0))(0)\big|\le Ch^{2}+CL^{3}(hd^{3}+h^{5/2})+Cd^{3}.
\]

\emph{(c) Representation.} The odd part of $\tilde Y$ contributes nothing at $0$. For the even part, $(Y_e+d)/y$ has derivative $W$ and vanishes at $0$, so $Y_e(y)=-d+y\int_0^{y}W$. Put $F(y)=-d+y\int_0^{y}\tilde W$. Then $F=\tilde Y_e$ on $|y|\le\ell/2$, where $\chi=1$. Moreover $|F|,|\tilde Y_e|\le C(1+|y|)$ everywhere, since $|W|\le C$: indeed $Q_e-d=\int_0^{y}zY_e''(z)\,dz$ vanishes to second order at $0$. By Fubini, evenness, and $\int_y^{\infty}zp_h(z)\,dz=\Phi_h(y)$, we have $(p_h*F)(0)=-d+\int\tilde W\Phi_h$. Since $F-\tilde Y_e$ vanishes on $|y|\le\ell/2$, \eqref{eq:tail} gives
\[
(p_h*\tilde Y_e)(0)=-d+\int\tilde W\Phi_h+O(d^{4}).
\]

\emph{Conclusion.} By (a)--(c), for $0<h\le\mathfrak h$,
\[
\Big|g(\sigma_0+h)-\Big(d-\int\tilde W\Phi_h\Big)\Big|\ \le\ CL^{2}b^{-2}(d+h)^{2}+Ch^{2}+CL^{3}(hd^{3}+h^{5/2})+Cd^{3}.
\]
The four terms come, in order, from the shift of the minimum and the coupling $X_0Y_1$ in (a), the terms of $\mathcal N$ with $\nu$ in (b), the cubic and gauge terms in (b), and the cutoff and the Gaussian tails in (b) and (c). Only the first coefficient depends on $b$, through $b^{-2}\le\Gamma^{2P+2}$, and none depends on $N$ or $d$. Using $(d+h)^{2}\le2d^{2}+2h^{2}$, $\mathfrak h^{2}=d\,\Gamma^{-2C_*}$ and $d\le\Gamma^{-N}$, the right side is at most
\[
CL^{3}\Gamma^{2P+2}\,d\,\big(\Gamma^{-N}+\Gamma^{-2C_*}\big)+Cd^{3}\ \le\ \frac d\Gamma ,
\]
since $C_*\ge P+2$ (here $C_{\mathfrak h}\ge2$ is used), $N\ge2P+4$, and $\Gamma$ is so large that $3CL^{3}\le\Gamma$.
\end{proof}

\subsection{Parity}\label{sec:parity}

In the linear model the twist density at time $\sigma_0$ is $bQ$, and twistedness on both sides of the minimum controls its even part. In the flow, $\zeta$ also contains a quadratic term that couples the in-plane and out-of-plane parts of $\psi$. This coupling enters $\zeta$ at third order in $y$, but its \emph{even} part enters only at fourth order, so we may still work with even parts only. At time $\sigma_0$, write $X=by+R_X$ and $Y=-d+R_Y$, with $R_\bullet(0)=R_\bullet'(0)=0$. Split $R_X=R_X^{e}+R_X^{o}$ and $R_Y=R_Y^{e}+Y_o$ into even and odd parts. Then
\[
\zeta=bQ+dR_X'+\mathrm{Quad},\qquad\mathrm{Quad}=R_XR_Y'-R_YR_X' .
\]
In the model, $\zeta_e>0$ and $\zeta(\pm s)<2\zeta_e(s)$ (\S\ref{sec:modelsetup}); the next lemma is the flow form of these two facts. Part~(i) gives hypothesis~(ii) of Lemma~\ref{lem:modelwindow}, in the proof of Lemma~\ref{lem:window}, and part~(ii) gives the bound at the outer end in the proof of Lemma~\ref{lem:static}(ii).

\begin{lemma}[Parity]\label{lem:parity}
Assume (NM$_0$), and use the notation above. Then $|\mathrm{Quad}_e(y)|\le\frac56\hat A_2\hat A_3y^{4}$, and for $|y|\le\ell/2$:
\begin{enumerate}[label=(\roman*)]
\item $Q_e(y)\ge-\big(\tfrac12d\hat A_3y^{2}+\hat A_2\hat A_3y^{4}\big)/b$;
\item $\zeta(\pm y)\le2\zeta_e(y)\le2bQ_e(y)+d\hat A_3y^{2}+2\hat A_2\hat A_3y^{4}$.
\end{enumerate}
\end{lemma}

\begin{proof}
$R_X^{o}$ and $Y_o$ are odd with vanishing first derivative at $0$, hence $O(y^{3})$. The even products in Quad are $R_X^{e}Y_o'$, $R_X^{o}R_Y^{e\prime}$, $R_Y^{e}R_X^{o\prime}$ and $Y_oR_X^{e\prime}$. By Taylor's theorem they are at most $(\frac14+\frac16+\frac14+\frac16)\hat A_2\hat A_3y^{4}$.

For (i): $\zeta_e=bQ_e+d(R_X^{o})'+\mathrm{Quad}_e$ and $\zeta_e>0$ by \ref{W4}. Also $|(R_X^{o})'|\le\hat A_3y^{2}/2$.

(ii) holds since $\zeta(\pm y)>0$.
\end{proof}

\subsection{The dynamic bound}\label{sec:windowed}

This is Lemma~\ref{lem:norise}, applied in the flow. We first state it with error terms; then Lemma~\ref{lem:lin} supplies hypothesis~(i), and Lemma~\ref{lem:parity} hypothesis~(ii). The conclusion, Lemma~\ref{lem:window}, is the hypothesis of Lemma~\ref{lem:static}(ii).

\begin{lemma}[No large rise, with errors]\label{lem:modelwindow}
Let $d,h>0$ and $0\le\delta\le\frac1{10}$. Let $W$ be a function of polynomial growth on $\R$, and put
\[
g_{\rm pred}(h')=d-\int_{\R}W\,\Phi_{h'}\,ds,\qquad\mathcal K(s)=e^{-s^{2}/4e^{2}h}-e^{-s^{2}/4h}\ \ge0 .
\]
Suppose that
\begin{enumerate}[label=(\roman*)]
\item $-\delta d\le g_{\rm pred}(h')\le(2+\delta)d$ for $h'=h$ and $h'=e^{2}h$;
\item $W\ge-(1+\delta)d/s^{2}-\mathcal E$, where $\mathcal E\ge0$ and $\int\mathcal E\mathcal K\,ds\le\delta d\sqrt{\pi/h}$.
\end{enumerate}
Then $W(s)<19d/s^{2}$ at some $s$ in the window of scales $\sqrt h\le|s|\le e\sqrt h$.
\end{lemma}

\begin{proof}
The proof of Lemma~\ref{lem:norise} applies verbatim, with $d$ replaced by $(1+\delta)d$ in the bounds on $\mathcal A$ and $W^{-}$, and the extra term $\int\mathcal E\mathcal K\le\delta d\sqrt{\pi/h}$. It gives $\int W^{+}\mathcal K\le(2+3\delta)d\sqrt{\pi/h}<4.1\,d/\sqrt h$, against the lower bound $4.5\,d/\sqrt h$ there.
\end{proof}

\begin{lemma}[No large rise below the horizon]\label{lem:window}
Assume (NM$_0$), and suppose $0<g(\sigma_0+h)\le2d$ for all $h\in(0,\mathfrak h]$. Then some $y''\in[e^{-1}\mathfrak h^{1/2},\mathfrak h^{1/2}]$ has $Q_e(y'')<20d$.
\end{lemma}

\begin{proof}
Apply Lemma~\ref{lem:modelwindow} with $h=e^{-2}\mathfrak h$, $W=\tilde W=\chi(Q_e-d)/y^{2}$ and $\delta=\frac1{10}$. Its window of scales $\sqrt h\le|y|\le e\sqrt h$ is $e^{-1}\mathfrak h^{1/2}\le|y|\le \mathfrak h^{1/2}$, where $\chi=1$. So its conclusion, $\tilde W<19d/y^{2}$ at some point of the window of scales, says $Q_e<20d$ there; since $Q_e$ is even, we may take the point positive.

\emph{Hypothesis (i).} By Lemma~\ref{lem:lin}, at $h'=h$ and $h'=e^{2}h=\mathfrak h$ the predicted gap $d-\int\tilde W\Phi_{h'}$ is within $d/\Gamma$ of $g(\sigma_0+h')\in(0,2d]$. This gives (i), since $\Gamma\ge10$.

\emph{Hypothesis (ii).} Let $C_Q\le\pp$ bound $|Q_e|+d$ on $|y|\le\ell$ (Cauchy bounds), and put
\[
\mathcal E=\frac{\frac12d\hat A_3+\hat A_2\hat A_3y^{2}}b\ \text{ on }|y|\le\tfrac\ell2,\qquad\mathcal E=\frac{4C_Q}{\ell^{2}}\ \text{ on }\tfrac\ell2<|y|\le\ell,\qquad\mathcal E=0\ \text{ beyond}.
\]
Twistedness bounds $\tilde W$ from below near the core, and the cutoff costs something only on $\ell/2<|y|\le\ell$; $\mathcal E$ records both. Indeed, $\tilde W\ge-d/y^{2}-\mathcal E$ on $|y|\le\ell/2$, by Lemma~\ref{lem:parity}(i) and $\chi=1$ there; $\tilde W\ge-\chi C_Q/y^{2}\ge-\mathcal E$ on $\ell/2<|y|\le\ell$; and $\tilde W=0$ beyond. It remains to integrate $\mathcal E$ against the kernel $\mathcal K$. Using $\mathcal K\le e^{-y^{2}/4e^{2}h}$, $\int\mathcal K\le2e\sqrt{\pi h}$ and $\int y^{2}\mathcal K\le4e^{3}\sqrt\pi\,h^{3/2}$,
\[
\int\mathcal E\mathcal K\,dy\ \le\ \sqrt{\frac\pi h}\,\Big(\underbrace{\frac{e\hat A_3h}{b}\,d}_{\le d/40}+\underbrace{\frac{4e^{3}\hat A_2\hat A_3h^{2}}{b}}_{\le d/40}\Big)+\underbrace{\frac{8C_Q}{\ell}\,e^{-\ell^{2}/(16e^{2}h)}}_{\le\frac1{20}d\sqrt{\pi/h}}\ \le\ \frac1{10}\,d\sqrt{\frac\pi h}.
\]
The first bound holds because $h\le\Gamma^{-N/2}$ and $b\ge\Gamma^{-P-1}$. The second holds because $h^{2}\le\mathfrak h^{2}=d\,\Gamma^{-2C_*}$ and $C_*=P+C_{\mathfrak h}$ with $C_{\mathfrak h}$ large. For the third, $16e^{2}h=16\mathfrak h$, so the exponential is at most $e^{-\ell^{2}/32\mathfrak h}\le d^{4}$ by~\eqref{eq:tail}, and $8C_Q\ell^{-1}d^{4}\le\pp\,d^{4}\le\frac1{20}d\sqrt{\pi/h}$. So (ii) holds with $\delta=\frac1{10}$.
\end{proof}

\subsection{The static bounds}\label{sec:staticC}

These are the flow forms of Lemma~\ref{lem:corebound} (parts (i) and (iii)) and of Proposition~\ref{prop:modelstatic} (part (ii)). Parts~(i) and~(iii) are part~(b) of Theorem~\ref{thm:windows}. The hypothesis of part~(ii), $Q_e(y'')<20d$, is the flow form of ``no large rise'' (Definition~\ref{def:deficit}), with $Q_e$ in place of $\zeta_e/b$, at the scale $e^{-1}\mathfrak h^{1/2}$ of Lemma~\ref{lem:window}. Its conclusion is the allowed loss $C_3b\log\Gamma$ of \S\ref{sec:nmarcs}, whose sources are explained after the proof.

\begin{lemma}[Static bounds]\label{lem:static}
In parts (i) and (ii), assume (NM), but with only $b\ge\Gamma^{-P-1}$ (as in (NM$_0$)), and form the local integrals with a threshold $\theta\in[d,\Gamma^{-N}]$.
\begin{enumerate}[label=(\roman*)]
\item \emph{The weighted dissipation.} $\II_{\rm loc}\le6b\cL+2b\log^{+}b+2b$.
\item \emph{The Dirichlet term.} Form $y$ and $Q_e$ in the normal form of \S\ref{sec:lin} at time $\sigma_0$: $y$ is arclength at time $\sigma_0$ measured from $q$, and the frame is rotated so that $\psi(q,\sigma_0)=-id$. If some $y''\in[e^{-1}\mathfrak h^{1/2},\mathfrak h^{1/2}]$ has $Q_e(y'')<20d$, then
\[
\cD_{\rm loc}\ge6b\cL+8b\log b-4C_*b\log\Gamma-44b ,
\]
and consequently $\cD_{\rm loc}-\II_{\rm loc}\ge-C_3b\log\Gamma$, with $C_3$ as in \S\ref{sec:nmarcs}.
\item \emph{Any minimum.} Let $q$ be any real local minimum of $\kappa(\cdot,\sigma_0)$, with $|\sigma_0|\le\hat T/4$ and $|q|\le\frac14$, whose gap $d$ and slope $b$ satisfy $d<b^{2}/(32\hat A_2)$; no other condition on $b$ or $d$ is assumed. Let $y$ be arclength at time $\sigma_0$ measured from $q$. Then the monotone arc $|y|\le\ell=b/(4\hat A_2)$ of Lemma~\ref{lem:arc} dissipates at most $40\,b$. If moreover $d\le b^{4}/(10^{5}\hat A_2^{2})$, the doubled core $|y|\le2d/b$ dissipates at least $1.5\,b$.
\end{enumerate}
\end{lemma}

\begin{proof}
\emph{(i), the near zone} $|y|\le\cL d/b$. Put $\eta_c:=C\hat A_2\cL^{2}d/b^{2}$, which is small since $d\le\Gamma^{-N}$ and $b\ge\Gamma^{-P-1}$. From $|\partial_y\zeta|\le\hat A_2\kappa$ and $|R|\le\hat A_2y^{2}/2$,
\[
\zeta\le(1+\eta_c)\,bd,\qquad\kappa\ge(1-\eta_c)\sqrt{b^{2}y^{2}+d^{2}}.
\]
So the dissipation in the near zone is at most $(1+5\eta_c)2b$, and the weight satisfies $(\log u-2)^{+}\le3\cL+\log^{+}b$.

\emph{(i), the tail} $\cL d/b\le|y|\le2\theta/b$. Here $\zeta\le2b(d+\hat A_2y^{2})$ and $\kappa\ge b|y|/2$. So the density and the weight each split into a part coming from the gap $d$ and a part coming from the curvature $\hat A_2$ of the profile:
\[
\kappa\tau^{2}\le\underbrace{\frac{64d^{2}}{b|y|^{3}}}_{k_1}+\underbrace{\frac{64\hat A_2^{2}|y|}{b}}_{k_2},\qquad(\log u-2)^{+}\le\underbrace{\log^{+}\frac{64d}{b^{3}y^{4}}}_{w_1}+\underbrace{\log^{+}\frac{64\hat A_2}{b^{3}y^{2}}}_{w_2},
\]
and $w_1+w_2\le5\cL+CP\log\Gamma$ on the tail. The gap part $k_1$ decays beyond the near zone:
\[
\int_{|y|\ge\cL d/b}k_1\,(w_1+w_2)\,dy\ \le\ \frac{64b}{\cL^{2}}\,(5\cL+CP\log\Gamma)\ \le\ \frac b2 .
\]
The profile part $k_2$ is small because the tail is short. Since $w_2\le CP\log\Gamma+2\log\frac1{|y|}$, and $w_1$ vanishes unless $|y|\le(64d/b^{3})^{1/4}$,
\[
\int_{|y|\le2\theta/b}k_2\,w_2\,dy\le\pp\,\theta^{2}\log\tfrac1\theta,\qquad\int k_2\,w_1\,dy\le\pp\,d^{1/2},
\]
and both are at most $\pp\,\Gamma^{-N/2}\le\frac b4$. (As in Remark~\ref{rem:pp}, $\theta$ and $d$ are kept outside $\pp$.) Adding the near zone and the tail,
\[
\II_{\rm loc}\ \le\ (1+5\eta_c)\,2b\,(3\cL+\log^{+}b)+b\ \le\ 6b\cL+2b\log^{+}b+2b,
\]
where the last inequality uses $10\eta_c(3\cL+\log^{+}b)\le1$. This condition, $64(5\cL+CP\log\Gamma)\le\cL^{2}/2$ and $\pp\,\Gamma^{-N/2}\le b/4$ are the only places where (i) uses the largeness of $N$ and $\Gamma$; all three hold for $N\ge N(P)$ and $\Gamma\ge\Gamma_0(P,N)$, since $\cL\ge N\log\Gamma$.

\emph{(iii), the monotone arc.} The argument uses only $d<b^{2}/(32\hat A_2)$, through Lemma~\ref{lem:arc}. On the monotone arc, $\kappa\ge\max(d,\frac78b|y|)$. Also $\zeta\le bd+\hat A_2\int_0^{|y|}\kappa\le2b(d+\hat A_2y^{2})$, using $d\le b^{2}/(8\hat A_2)$. So
\[
\kappa\tau^{2}\le8b^{2}(d^{2}+\hat A_2^{2}y^{4})/\kappa^{3}.
\]
We integrate over the core using $\kappa\ge d$ and $\hat A_2d/b^{2}<\frac1{32}$, and over the rest of the arc using $\kappa\ge\frac78b|y|$, separately for the two terms:
\[
\int_{|y|\le d/b}\kappa\tau^{2}\le16.25\,b,\qquad\int_{d/b\le|y|\le\ell}\frac{8b^{2}d^{2}}{\kappa^{3}}\le\frac{4096}{343}\,b\le12\,b,\qquad\int_{|y|\le\ell}\frac{8b^{2}\hat A_2^{2}y^{4}}{\kappa^{3}}\le\frac{256}{343}\,b\le b .
\]
The total is at most $29.25\,b\le40\,b$.

\emph{(iii), the core.} Put $\epsilon_c:=\hat A_2d/b^{2}$. By \ref{W2}, $d\le3$, so the hypothesis gives $\epsilon_c^{2}=d\cdot\hat A_2^{2}d/b^{4}\le3\cdot10^{-5}$, that is, $\epsilon_c<0.0055$. The doubled core $|y|\le2d/b$ lies in the monotone arc. On it, $|R|\le\hat A_2y^{2}/2$ and $|\partial_y\zeta|\le\hat A_2\kappa$ give
\[
\Big|\frac{\kappa}{\sqrt{b^{2}y^{2}+d^{2}}}-1\Big|\le2\epsilon_c,\qquad\Big|\frac{\zeta}{bd}-1\Big|\le3\epsilon_c .
\]
Hence
\[
\kappa\tau^{2}=\frac{\zeta^{2}}{\kappa^{3}}\ \ge\ \frac{(1-3\epsilon_c)^{2}}{(1+2\epsilon_c)^{3}}\,\frac{b^{2}d^{2}}{(b^{2}y^{2}+d^{2})^{3/2}}\ \ge\ 0.9\,\frac{b^{2}d^{2}}{(b^{2}y^{2}+d^{2})^{3/2}},
\]
whose integral over $|y|\le2d/b$ is at least $0.9\cdot\frac4{\sqrt5}\,b>1.5\,b$.

\emph{(ii), one side.} As in Lemma~\ref{lem:flank}, we bound the Dirichlet term on each side of the core by Lemma~\ref{lem:CS}. That needs a large value of $\tau$ at the edge $y_1:=d/b$ of the core and a small value at the point $y''$ given by the hypothesis. Put $\Xi:=\log(y''/y_1)$ and $\delta_1:=\hat A_2y''/b$. Since $y''\ge e^{-1}\mathfrak h^{1/2}=e^{-1}d^{1/4}\Gamma^{-C_*/2}$,
\begin{equation}\label{eq:Xi1}
\Xi\ \ge\ \tfrac34\cL+\log b-1-\tfrac{C_*}2\log\Gamma ,
\end{equation}
which is large since $\cL\ge N\log\Gamma$. Also $\delta_1\Xi\le\hat A_2\Gamma^{P+1}\mathfrak h^{1/2}\cL\le\frac1{100}$, since $\Xi\le\cL$, $\mathfrak h^{1/2}\le d^{1/4}$ and $d^{1/4}\cL\le3\Gamma^{-N/8}$. Since $\kappa\ge by-\hat A_2y^{2}/2$, we have $\int_{y_1}^{y''}dy/\kappa\le(1+\delta_1)\Xi/b$.

\emph{(ii), the two ends.} At the inner end, $\zeta(y_1)\ge bd(1-2\hat A_2d/b^{2})$ and $\kappa(y_1)\le\sqrt2\,d\,(1+\eta_c)$, with $\eta_c$ as in part~(i), so $\tau(y_1)\ge(1-3\eta_c)\,b/(2d)$. At the outer end, Lemma~\ref{lem:parity}(ii) applies, since $y''\le\mathfrak h^{1/2}\le\ell/2$, and with $Q_e(y'')<20d$ it gives
\[
\zeta(\pm y'')\ \le\ 2bQ_e(y'')+d\hat A_3y''^{2}+2\hat A_2\hat A_3y''^{4}\ \le\ 41\,bd,
\]
because $y''^{2}\le\mathfrak h$, $\hat A_3\mathfrak h\le\frac12b$ and $2\hat A_2\hat A_3\mathfrak h^{2}=2\hat A_2\hat A_3\Gamma^{-2C_*}d\le\frac12bd$. These two conditions hold because $b\ge\Gamma^{-P-1}$, $\mathfrak h\le\Gamma^{-N/2}$ and $C_*=P+C_{\mathfrak h}$ with $C_{\mathfrak h}$ large. With $\kappa(\pm y'')\ge(1-\delta_1)by''$,
\[
\frac{\tau(y_1)}{\tau(\pm y'')}\ \ge\ \frac{(1-3\eta_c)(1-\delta_1)^{2}}{82}\Big(\frac{y''}{y_1}\Big)^{2}\ \ge\ \frac{e^{2\Xi}}{83}.
\]

\emph{(ii), Cauchy--Schwarz.} By \eqref{eq:Xi1}, $2\Xi\ge\log83$, so Lemma~\ref{lem:CS} gives
\[
\int_{y_1}^{y''}\kappa B^{2}\,dy\ \ge\ \frac{b\,(2\Xi-\log83)^{2}}{(1+\delta_1)\Xi}\ \ge\ \frac{b\,(4\Xi-4\log83)}{1+\delta_1}\ \ge\ 4b\Xi-17.8\,b ,
\]
using $4\log83<17.68$ and $\delta_1\Xi\le\frac1{100}$. The mirror image $\psi(y)\mapsto-\overline{\psi(-y)}$ preserves the normal form and reflects $\zeta$, $\kappa$ and $\tau$, so the side $[-y'',-y_1]$ gives the same. Adding the two sides and using~\eqref{eq:Xi1},
\[
\cD_{\rm loc}\ \ge\ 8b\Xi-36b\ \ge\ 6b\cL+8b\log b-4C_*b\log\Gamma-44b .
\]

\emph{(ii), the difference.} Subtract (i) from the bound on $\cD_{\rm loc}$, and use $b\in[\Gamma^{-P-1},\hat A_2]$:
\[
\cD_{\rm loc}-\II_{\rm loc}\ge8b\log b-2b\log^{+}b-4C_*b\log\Gamma-46b\ge-(8P+8+4C_*)b\log\Gamma-46b\ge-C_3b\log\Gamma
\]
once $\log\Gamma\ge46$.
\end{proof}

\emph{The allowed loss.} The loss $C_3b\log\Gamma$ has two sources. The first is the \emph{horizon}. By the eight-against-six count, $\cD_{\rm loc}$ matches the leading term $6b\cL$ of $\II_{\rm loc}$ exactly when it is collected out to distance $d^{1/4}$. The linearization controls the profile only out to $\mathfrak h^{1/2}=d^{1/4}\Gamma^{-C_*/2}$, short by the factor $\Gamma^{-C_*/2}$. At $4b$ per unit of $\log s$ on each side, this costs $4C_*b\log\Gamma$. The second is the \emph{slope}. The term $8b\log b$ appears because the Dirichlet term is collected from the edge $d/b$ of the core outwards; it is negative when $b<1$, and $b\ge\Gamma^{-P}$ bounds it by $8Pb\log\Gamma$. The remaining $46b$ is absorbed into $b\log\Gamma$. The extra $8b\log\Gamma$ in $C_3=8P+4C_*+9$ comes from recentering the window at the near-miss (Lemma~\ref{lem:recentre}), which divides the slope by $16$; Lemma~\ref{lem:static} is then applied with exponent $P+1$.

\subsection{No doubling means no deficit}\label{sec:noopen}

This is the flow version of Theorem~\ref{thm:model}(b): it combines the dynamic bound with the static bounds. It is used in Proposition~\ref{prop:deficit}.

\begin{proposition}[No doubling]\label{prop:noopen}
Assume (NM). Let $g(\sigma_0+h)$, $0\le h\le \mathfrak h$, be the gap of the continuous branch of Morse minima through $(q,\sigma_0)$; it exists by Lemma~\ref{lem:arc}, as in Lemma~\ref{lem:lin}. If $0<g(\sigma_0+h)\le2d$ for all $h\in(0,\mathfrak h]$, then $\cD_{\rm loc}-\II_{\rm loc}\ge-C_3b\log\Gamma$, for every threshold $\theta\in[d,\Gamma^{-N}]$.
\end{proposition}

\begin{proof}
\emph{The centered case.} If (NM$_0$) holds, Lemma~\ref{lem:window} gives $y''\in[e^{-1}\mathfrak h^{1/2},\mathfrak h^{1/2}]$ with $Q_e(y'')<20d$. Now apply Lemma~\ref{lem:static}(i),(ii).

\emph{The general case.} Pass to the window of Lemma~\ref{lem:recentre} at $(q,\sigma_0)$, with $\mu=\frac14$, and mark its quantities with primes. By Lemma~\ref{lem:recentre}(ii), the pair $(0,0)$ satisfies (NM$_0$) there, with gap $d'=\mu d$ and slope $b'=\mu^{2}b$. Its horizon $\mathfrak h'=d'^{1/2}\Gamma^{-C_*}$ corresponds to the time $\mu^{2}\mathfrak h'\le \mathfrak h$ in the original window. Its gap is $\mu g$, so the hypothesis holds in the recentered window. Use the threshold $\theta'=\mu\theta\in[d',\Gamma^{-N}]$. Then the component of $\{\kappa'<\theta'\}$ containing $0$ is the image of $I^{\theta}_q$, and the centered case gives $\cD'_{\rm loc}-\II'_{\rm loc}\ge-C_3b'\log\Gamma$. Now transfer back with Lemma~\ref{lem:recentre}(i). Spatial integrals of $\kappa\tau^{2}$ and $\kappa B^{2}$ are $\mu^{-2}$ times the primed ones, and $b=\mu^{-2}b'$. The weight satisfies $(\log u-2)^{+}\le(\log u'-2)^{+}$, since $u'=u/\mu\ge u$, so $\II_{\rm loc}\le\mu^{-2}\II'_{\rm loc}$. The primed Dirichlet arc has radius $\mu \mathfrak h'^{1/2}\le \mathfrak h^{1/2}$ in the original arclength, so $\cD_{\rm loc}\ge\mu^{-2}\cD'_{\rm loc}$.
Hence $\cD_{\rm loc}-\II_{\rm loc}\ge\mu^{-2}(\cD'_{\rm loc}-\II'_{\rm loc})\ge-C_3b\log\Gamma$.
\end{proof}

\subsection{Holomorphic branches and the rarity of deficits}\label{sec:holoC}

Lemma~\ref{lem:fastrare} needs the squared gap to be holomorphic in time on a disc of definite radius. The next lemma provides this, as long as the minimum stays non-degenerate.

\begin{lemma}[Holomorphic branches]\label{lem:holo}
Let a normalized window be given. Let $\sigma_c$ be real with $|\sigma_c|\le\hat T/4$, and let $q$ be a real local minimum of $\kappa(\cdot,\sigma_c)$ with $|q|\le\frac14$, slope $b\ge\Gamma^{-P}$, and $\kappa(q,\sigma_c)<b^{2}/(32\hat A_2)$. Then there is $\rho_*\ge\Gamma^{-C_4}$, with $C_4=C_4(P)$, such that the minimum continues holomorphically over the disc $D(\sigma_c,20\rho_*)$ of complex times. More precisely, there is a holomorphic function $\xi(\sigma)$ on the disc with $\xi(\sigma_c)=q$, and we put $G(\sigma)=\psi\psi^{*}(\xi(\sigma),\sigma)$. Then:
\begin{enumerate}[label=(\roman*)]
\item $\partial_\xi(\psi\psi^{*})(\xi(\sigma),\sigma)=0$ on the disc;
\item at real times $\sigma$, $\xi(\sigma)$ is real, and it is a Morse local minimum of $\kappa(\cdot,\sigma)$ with slope in $[b/2,2b]$;
\item at real times, $G$ is the squared gap of this branch of minima; and $|G'|\le\pp$, so $|G-G(\sigma_c)|\le\pp\rho_*$ on the disc.
\end{enumerate}
\end{lemma}

\begin{proof}
Let $F=\partial_\xi(\psi\psi^{*})$. Then $F(q,\sigma_c)=0$, and $\partial_\xi F(q,\sigma_c)=\nu^{2}\partial_{s}^{2}\kappa^{2}\ge\frac14b^{2}$, by Lemma~\ref{lem:arc}(a). The second derivatives of $F$ are at most $\pp$ on $\hat U_{1/2}$.

\emph{The zero.} Let $r_1=b^{2}/\pp$ and $r_2=r_1b^{2}/\pp$. For $|\sigma-\sigma_c|<r_2$, Rouch\'e's theorem~\cite{Ah} gives a unique zero $\xi(\sigma)$ of $F(\cdot,\sigma)$ in $D(q,r_1)$, depending holomorphically on $\sigma$. On this set, $|\partial_\xi F|\ge b^{2}/8$.

\emph{The function $G$.} Since $F(\xi(\sigma),\sigma)=0$, we have $G'=\partial_\sigma(\psi\psi^{*})(\xi(\sigma),\sigma)$, so $|G'|\le\pp$.

\emph{Realness.} By \ref{W1}, $\overline{\xi(\bar\sigma)}$ is also a zero in $D(q,r_1)$. So $\xi(\sigma)$ is real for real $\sigma$. There it is a critical point of $\kappa^{2}$ with positive second derivative.

\emph{The radius.} Take $20\rho_*=\min\big(r_2,\ b/\pp,\ \hat T/8\big)$. The slope then moves by at most $\pp\rho_*\le b/2$.
\end{proof}

The next proposition is the flow version of Corollary~\ref{cor:modelrare}, and it is part~(c) of Theorem~\ref{thm:windows}.

\begin{proposition}[Deficits are rare]\label{prop:deficit}
Let a normalized window be given, fix $P$, let $N\ge N(P)$, and let $\theta\in[\Gamma^{-N-1},\Gamma^{-N}]$. Form all local integrals with $\theta$, and write $(\sigma,q)$ for a deficit $q$ at time $\sigma$, in the sense of \S\ref{sec:nmarcs}. Then
\[
\int_{-\hat T/8}^{\hat T/8}\sum_{q:\,(\sigma,q)\text{ a deficit},\ |q|\le1/8}\II_{\rm loc}(q,\sigma)\,d\sigma\ \le\ \Gamma^{C_5}N^{2}\,\theta^{1/2},
\]
with $C_5=C_5(P)$.
\end{proposition}

\begin{proof}
The complex analysis is Lemma~\ref{lem:fastrare}. What remains is to follow each near-miss as a holomorphic branch, and to count the branches.

\emph{Time intervals.} Let $r_0=\Gamma^{-C_4}$, with $C_4$ as in Lemma~\ref{lem:holo}, enlarged so that $20r_0\,\mathcal G\le\Gamma^{-4P}/(10^{6}\hat A_2^{2})$, where $\mathcal G\le\pp$ is the bound on $|G'|$ in that lemma. (This second condition makes Lemma~\ref{lem:arc}(d) apply at the centers $c_j$; see below.) Cover $[-\hat T/8,\hat T/8]$ by at most $\Gamma^{C_4+1}$ intervals $I_j$ of length $2r_0$, with centers $c_j$, and put $I_j^{+}=I_j+[0,r_0]$. The doubling time of a minimum with gap $\lambda$ is its horizon $H(\lambda)=\lambda^{1/2}\Gamma^{-C_*}$ (\S\ref{sec:nmarcs}). For $\lambda\le\theta$ it is at most $\theta^{1/2}\le\Gamma^{-N/2}\le r_0$, since $N(P)\ge2C_4$.

\emph{Branches.} Fix $j$ and a deficit $(\sigma,q)$ with $\sigma\in I_j$. We follow $q$ as a holomorphic branch over a disc large enough for Lemma~\ref{lem:fastrare}, and show that the gap of this branch doubles. Since $b_q\ge\Gamma^{-P}$ and $\kappa(q,\sigma)<\theta<b_q^{2}/(32\hat A_2)$, Lemma~\ref{lem:holo} applies at $(q,\sigma)$. As $\rho_*\ge r_0$, it gives a branch of Morse minima on $D(\sigma,20r_0)$, with slope at least $\Gamma^{-P}/2$ at real times and squared gap $G=g^{2}$ holomorphic, with
\[
|G|\le\theta^{2}+20r_0\,\mathcal G\le1\quad\text{on }D(\sigma,20r_0),\qquad\{z:\operatorname{dist}(z,I_j^{+})<6r_0\}\subset D(c_j,8r_0)\subset D(\sigma,9r_0).
\]
On $I_j^{+}$, which lies in $|\sigma'|\le\hat T/4$, the gap is positive by \ref{W4}. By uniqueness in the implicit function theorem, this is the branch of Proposition~\ref{prop:noopen}. Since $(\sigma,q)$ is a deficit, that proposition gives a doubling:
\[
g(\sigma+h)>2g(\sigma)\qquad\text{for some }h\in\big(0,H(g(\sigma))\big].
\]

\emph{Counting branches.} At the time $c_j$, each such branch is a Morse minimum with slope at least $\Gamma^{-P}/2$ and $\kappa^{2}=G(c_j)\le\theta^{2}+20r_0\,\mathcal G<(\Gamma^{-P}/2)^{4}/(32\hat A_2)^{2}$, by the choice of $r_0$. That is, $\kappa<b_0^{2}/(32\hat A_2)$ with $b_0=\Gamma^{-P}/2$, so Lemma~\ref{lem:arc}(d) applies at time $c_j$. These minima lie within $r_1$ of $|\xi|\le\frac18$, hence, as $|\nu-1|\le\frac14$, in an interval of length less than $1$ in arclength at time $c_j$; so there are at most $8\hat A_2\Gamma^{P}$ of them. Two deficits whose branches pass through the same minimum at time $c_j$ have the same branch on $I_j^{+}$, by the same uniqueness. Hence the deficits with $\sigma\in I_j$ belong to at most $8\hat A_2\Gamma^{P}$ branches.

\emph{Applying Lemma~\ref{lem:fastrare}.} Take $\mathcal M=1$, which is allowed since $|G|\le1$ (see ``Branches''), and the levels $\lambda_k=\theta2^{-k/2}$. For each branch, the deficit times $\sigma\in I_j$ with gap in $(\lambda_{k+1},\lambda_k]$ lie in the set $E_k$ of that lemma, so they have measure at most
\[
\Big(\log_2\frac8{\theta^{2}}+k\Big)\lambda_k^{1/2}\Gamma^{-C_*}\ \le\ C(N\log\Gamma+k)\,\theta^{1/2}2^{-k/4},
\]
using $\theta\ge\Gamma^{-N-1}$. Every deficit has gap below $\theta=\lambda_0$, so every deficit time lies in some $E_k$ with $k\ge0$.

\emph{Summing.} (The integral may be read as an upper integral: every bound is pointwise in time.) At a deficit with gap in $(\lambda_{k+1},\lambda_k]$ we have $\cL<\log\frac1\theta+\frac{k+1}2\log2\le(N+1)\log\Gamma+k+1$, so $\II_{\rm loc}\le C(N\log\Gamma+k+1)$ by Lemma~\ref{lem:static}(i) and $b\le\hat A_2$. Hence the integral is at most
\[
\Gamma^{C_4+1}\cdot8\hat A_2\Gamma^{P}\cdot\sum_{k\ge0}C(N\log\Gamma+k+1)^{2}\theta^{1/2}2^{-k/4}\ \le\ \Gamma^{C_5}N^{2}\theta^{1/2}.\qedhere
\]
\end{proof}

\subsection{Clusters of zeros and finite-order degeneracy}\label{sec:finite}

This subsection makes \S\ref{sec:clusters} rigorous.

Let a normalized window be given. Let $p$ be real with $|p|\le\frac18$, at the center time $\sigma=0$, where $\nu=1$, so $\xi$ is arclength. Write $a_m=\partial_\xi^{m}\psi(p,0)$.

\emph{Zeros and twist.} Here $\psi(\cdot,\sigma)$ is the holomorphic extension in $\xi$ provided by the window, and its zeros are complex. At a real time they do not depend on the gauge. Since $\kappa=|\psi|$ at real points, an inflection is a \emph{real} zero, and \ref{W4} says there are none. Suppose that on a disc $D(p,r)$ we have $\psi=\phi\prod_j(\xi-z_j)$, with $\phi$ non-vanishing and $|\phi'/\phi|\le h_*$, and write $z_j=x_j+iy_j$. Since $\tau=\partial_{s}\arg\psi$, on the real segment
\begin{equation}\label{eq:twist}
\nu\tau=\sum_j\frac{y_j}{|\xi-z_j|^{2}}+\partial_\xi\arg\phi,\qquad|\partial_\xi\arg\phi|\le h_* .
\end{equation}
This is the Lorentzian picture of \S\ref{sec:clusters}.

For $k\ge1$ with $a_k\ne0$, define the \emph{cluster radius} and the \emph{isolation radius}
\[
r_c=\max_{0\le m<k}\Big(\frac{2k!\,|a_m|}{m!\,|a_k|}\Big)^{1/(k-m)},\qquad R=\min\big(c_k|a_k|/\pp,\ 1/\pp\big),
\]
where $c_k$ is a small constant depending only on $k$, fixed in Lemma~\ref{lem:zeros}. Beyond the cluster radius $r_c$ the $k$-th Taylor term dominates the lower ones, so the $k$ zeros lie inside it; out to the isolation radius $R$ it also dominates the higher terms and the nonlinearity. The argument needs $r_c\le c_kR$, and the hierarchy of Theorem~\ref{thm:finite} provides this.
Let $H_k(z,\varsigma)=\sum_j\frac{k!}{j!(k-2j)!}\varsigma^{j}z^{k-2j}$ be the heat polynomial of Rosenbloom--Widder~\cite{RW}, which solves $\partial_\varsigma H_k=\partial_z^{2}H_k$ with $H_k(z,0)=z^{k}$.

\begin{lemma}[Hermite form]\label{lem:hermite}
Let $He_k$ be the probabilists' Hermite polynomial, with real simple zeros $h_1<\dots<h_k$ (see~\cite[Ch.~6]{Sz}). Then
\[
H_k(z,-T)=(2T)^{k/2}He_k\big(z/\sqrt{2T}\big),\qquad H_k(z,T)=(2T)^{k/2}i^{k}He_k\big(z/(i\sqrt{2T})\big).
\]
So at $\varsigma=-T$ the zeros are the real points $\sqrt{2T}h_j$, and at $\varsigma=+T$ they are the imaginary points $i\sqrt{2T}h_j$. For $k\ge2$, $h_1\le-1$ (for instance $h_1=-1$ when $k=2$, and $h_1=-\sqrt3$ when $k=3$).
\end{lemma}

This is standard~\cite{RW,Sz}.

\begin{lemma}[Heat-polynomial approximation]\label{lem:heatpoly}
Let $k\in\{2,3\}$ and $\rho:=|\xi-p|+|\sigma|^{1/2}+r_c$. If $\rho\le R$, then
\[
\Big|\psi(\xi,\sigma)-\frac{a_k}{k!}H_k(\xi-p,\sigma)\Big|\le\frac{|a_k|}{k!}\rho^{k}\Big(C_k\frac{r_c}\rho+\frac{\pp\rho}{|a_k|}\Big).
\]
\end{lemma}

\begin{proof}
Expand $\psi$ jointly in $(\xi-p,\sigma)$, and group the terms by parabolic degree $j+2l$. The terms of degree at least $k+1$ total at most $\pp\rho^{k+1}$, by the Cauchy bounds, since $\rho\le1/\pp$. For the terms of degree at most $k$, we claim that, for $j+2l\le k$,
\[
\Big|\partial_\xi^{j}\partial_\sigma^{l}\psi(p,0)-a_{j+2l}\Big|\le\pp\sum_{m\le j+2l-2}|a_m| .
\]
For $l=0$ there is nothing to prove. Since $k\le3$, the only other cases are $l=1$ and $j\in\{0,1\}$. At the center time $\nu(\cdot,0)\equiv1$, so $\nu_\xi(\cdot,0)\equiv0$, and the first equation of \ref{W3} reads $\psi_\sigma=\psi_{\xi\xi}+V\psi$ there, with $V=\eta(\psi\psi^{*}+i\varpi)$. Hence $\psi_\sigma(p,0)=a_2+Va_0$ and $\partial_\xi\psi_\sigma(p,0)=a_3+V_\xi a_0+Va_1$, and $|V|,|V_\xi|\le\pp$ by the Cauchy estimates. So the terms of degree at most $k$ are $\sum_{m\le k}a_mH_m(\xi-p,\sigma)/m!$, plus correction terms that carry an extra factor $\pp\rho^{2}\le1$. Finally, for $m<k$ the definition of $r_c$ gives
\[
\Big|\frac{a_mH_m}{m!}\Big|\le C|a_m|\rho^{m}\le C\frac{|a_k|}{k!}\rho^{k}\Big(\frac{r_c}\rho\Big)^{k-m}. \qedhere
\]
\end{proof}

\begin{lemma}[Zeros on a two-sided window]\label{lem:zeros}
Fix $k\in\{2,3\}$. Choose, in this order: $\epsilon_k>0$ small, depending on $k$; then $\mathsf K_k$ large, depending on $\epsilon_k$; then $c_k$ small, depending on $\mathsf K_k$, with $c_k\mathsf K_k^{1/2}$ small. If $T=\mathsf K_kr_c^{2}$ and $r_c\le c_kR$, then for every real $\sigma\in[-T,T]$, $\psi(\cdot,\sigma)$ has exactly $k$ zeros in $D(p,R/2)$. At $\sigma=-T$ (respectively $+T$), each disc of radius $\epsilon_k\sqrt{2T}$ about $p+\sqrt{2T}h_j$ (respectively $p+i\sqrt{2T}h_j$) contains exactly one zero. At these two times $\psi=\phi\prod(\xi-z_j)$ on $D(p,R/4)$, with $|\phi k!/a_k-1|\le\frac1{10}$ and $|\phi'/\phi|\le h_*:=1/R$.
\end{lemma}

\begin{proof}
\emph{Small discs.} On the circle of radius $\epsilon_k\sqrt{2T}$ about $p+\sqrt{2T}\omega_j$, with $\omega_j=h_j$ or $ih_j$, Lemma~\ref{lem:hermite} gives $|H_k|\ge m_k(\epsilon_k)(2T)^{k/2}$, where $m_k(\epsilon_k)>0$. These circles lie where $\rho\le R$: on them $|\xi-p|\le\sqrt{2T}(|h_j|+\epsilon_k)\le R/2$, which uses that $c_k\mathsf K_k^{1/2}$ is small, so $\rho\le R/2+\sqrt T+r_c\le R/2+c_k(\mathsf K_k^{1/2}+1)R\le R$. The error in Lemma~\ref{lem:heatpoly} is at most
\[
\frac{|a_k|}{k!}(2T)^{k/2}\Big(\frac{C_k}{\sqrt{\mathsf K_k}}+\frac{\pp\sqrt T}{|a_k|}\Big),
\]
and $\pp\sqrt T/|a_k|=\pp\mathsf K_k^{1/2}r_c/|a_k|\le\mathsf K_k^{1/2}c_k^{2}$, because $R\le c_k|a_k|/\pp$. So the error is below $m_k(\epsilon_k)(2T)^{k/2}|a_k|/(2k!)$ once $\mathsf K_k$ is large (depending on $\epsilon_k$) and then $c_k$ is small (depending on $\mathsf K_k$). Rouch\'e's theorem~\cite{Ah} gives one zero in each small disc.

\emph{Large circle.} On $|\xi-p|=R/2$, compare $\psi$ with $\frac{a_k}{k!}(\xi-p)^{k}$. The relative error is $O(r_c/R+T/R^{2}+\pp R/|a_k|)=O(c_k+\mathsf K_kc_k^{2})$, which is small by the choice of $c_k$. So the total count is $k$ for all $|\sigma|\le T$.

\emph{Cofactor.} Divide $\psi$ by $\frac{a_k}{k!}\prod(\xi-z_j)$. On $|\xi-p|=R/2$ the quotient is within $\frac1{20}$ of $1$, since every $|z_j-p|\le\sqrt{2T}(|h_j|+\epsilon_k)\le R/8$ by the choice of $c_k$. By the maximum principle this holds on $D(p,R/2)$. A Cauchy estimate on $D(p,R/4)$ then bounds $\phi'/\phi$.
\end{proof}

\begin{lemma}[Horizontal clusters lie above the axis]\label{lem:horiz}
At a real time, suppose that on $D(p,R/4)$ we have $\psi=\phi\prod_{j=1}^{k}(\xi-z_j)$, with $|\phi'/\phi|\le h_*$. Suppose also that $|x_i-x_j|\ge\mathfrak s$ for $i\ne j$, that $|x_j-p|\le R/8$, and that $|y_j|\le\bar y$ for all $j$, where
\[
(k-1)\bar y^{2}/\mathfrak s^{2}\le\tfrac14,\qquad h_*\bar y\le\tfrac14 .
\]
If $\tau>0$ on the real segment, then every $y_j>0$.
\end{lemma}

\begin{proof}
If $y_j=0$, then $\kappa(x_j)=0$, which is impossible. If $y_j<0$, then by~\eqref{eq:twist} at $\xi=x_j$,
\[
\nu\tau(x_j)\le-\frac1{|y_j|}+\sum_{i\ne j}\frac{y_i^{+}}{(x_j-x_i)^{2}}+h_*\le-\frac1{\bar y}+\frac{(k-1)\bar y}{\mathfrak s^{2}}+h_*<0 .
\]
\end{proof}

\begin{theorem}[No finite-order degeneracy]\label{thm:finite}
Fix a hierarchy $P_1>P_2>P_3$, $N_0'$ (\S\ref{sec:windowthm}), where the universal constant $C^{\rm fin}$ is large enough for the proof below. Then, for $\Gamma\ge\Gamma_0$, with $\Gamma_0$ depending only on the hierarchy, in every normalized window, every real point $p$ with $|p|\le\frac18$ and $\kappa(p,0)<\Gamma^{-N_0'}$ satisfies one of:
\begin{enumerate}[label=(\roman*)]
\item $|a_1|\ge\Gamma^{-P_1}$;
\item $p$ is flat: $|a_j|<\Gamma^{-P_j}$ for $j=1,2,3$.
\end{enumerate}
\end{theorem}

\begin{proof}
Suppose neither holds. Let $k\in\{2,3\}$ be the least index with $|a_k|\ge\Gamma^{-P_k}$.

\emph{The cluster is small.} For $1\le m<k$, $|a_m|<\Gamma^{-P_m}$, and the hierarchy gives
\[
\Big(\frac{|a_m|}{|a_k|}\Big)^{1/(k-m)}\le\Gamma^{-(P_m-P_k)/(k-m)}\le\Gamma^{-P_k-C}.
\]
For $m=0$, use $|a_0|<\Gamma^{-N_0'}$ and $N_0'\ge4P_2+C^{\rm fin}\ge(k+1)P_k+kC$. So $r_c\le\Gamma^{-P_k-C}$. If $C^{\rm fin}$ is large compared with the exponent of $\pp$, this is far below $c_kR\ge\Gamma^{-P_k}/\pp$.

\emph{Apply Lemma~\ref{lem:zeros}} with $T=\mathsf K_kr_c^{2}\le\hat T/4$. At $\sigma=-T$, the $k$ zeros lie within $\epsilon_k\sqrt{2T}$ of the real points $p+\sqrt{2T}h_j$. So they are horizontally separated by $\mathfrak s=(\min_j(h_{j+1}-h_j)-2\epsilon_k)\sqrt{2T}$, have heights at most $\epsilon_k\sqrt{2T}$, and lie in $D(p,R/8)$. For $\epsilon_k$ small, Lemma~\ref{lem:horiz} applies, since $h_*\epsilon_k\sqrt{2T}\le\frac14$. By \ref{W4} all $k$ zeros lie strictly above the axis. At $\sigma=+T$, one zero lies within $\epsilon_k\sqrt{2T}$ of $p+i\sqrt{2T}h_1$, so its imaginary part is at most $-(1-\epsilon_k)\sqrt{2T}<0$.
By Hurwitz's theorem~\cite{Ah} and the constant count in $D(p,R/2)$, $\sigma\mapsto\min_j\operatorname{Im}z_j(\sigma)$ is continuous on $[-T,T]$. It changes sign, so at some real time $\psi$ has a real zero. This contradicts \ref{W4}.
\end{proof}

\subsection{Proof of the Window Theorem}
Part (a) is Lemma~\ref{lem:arc}. Part (b) is Lemma~\ref{lem:static}(i) and~(iii). Part (c) is Proposition~\ref{prop:deficit}. Part (d) is Theorem~\ref{thm:finite}.\qed

\section{Bookkeeping for levels}\label{app:levels}

This appendix contains the routine lemmas behind \S\S\ref{sec:descent}--\ref{sec:accounting}: level-$0$ windows and cells, the descent in space and in time, and the proof of Lemma~\ref{lem:hyst}. It ends with the order in which the constants are chosen. The notation is that of those sections.

\subsection{Level-$0$ windows and cells}

\begin{lemma}[Level-$0$ windows]\label{lem:level0}
Let $x_c$ be a material point and $t_c\in[2/\Gamma,t_*+2/\Gamma]$. Then the normalization of Lemma~\ref{lem:scaling} at $(x_c,t_c)$, with $(\varepsilon,w,\hat T)=(\varepsilon_0,w_0,1)$, is a normalized window in $\fE(\eta_0)$. Under this normalization, slopes satisfy $\hat b=(w_0/\varepsilon_0)b$, with $\varepsilon_0/w_0\in[\Gamma,C\Gamma]$, and the weight shift $\Sigma_0=2\log\frac1{\varepsilon_0}+\log\frac1{w_0}=-\frac12\log\Gamma+O(1)$ is negative for $\Gamma$ large.
\end{lemma}

\begin{proof}
On $[t_c-2/\Gamma,t_c+1/\Gamma]\subset[0,t_*+3/\Gamma]$ we have $\kappa^{2}\le\Gamma$. So Theorem~\ref{thm:AN} applies, with $t_1=t'=t_c$ and $M=\Gamma$. It gives holomorphy on $D(x_c,w_0)\times D(t_c,c_0\Gamma^{-1})\supset D(x_c,w_0)\times D(t_c,w_0^{2})$, with $|\psi|,|\psi^{*}|\le C_0\Gamma^{1/2}\le3\varepsilon_0$. Lemma~\ref{lem:scaling} then gives \ref{W1}--\ref{W4}.
\end{proof}

Fix $(\varepsilon,w,T)$ with $T=w^{2}\hat T$ and $\hat T\le1$. The \emph{cell} with center $(x,c)$ is the set of real space--time points $(y,r)$ with $|r-c|\le T/32$ and $|s_c(y)-x|\le w/32$, where $s_c$ is arclength at time $c$.

\begin{lemma}[Cells]\label{lem:cells}
Let $[r_1,r_2]\subset[3/\Gamma,t_*+2/\Gamma]$.
\begin{enumerate}[label=(\roman*)]
\item The cells with centers on the grid $x\in(w/16)\mathbb Z$, $c\in(T/16)\mathbb Z$ cover $\gamma\times[r_1,r_2]$, and at most $C(r_2-r_1+T)L_0/(w\,T)$ of them meet it.
\item Suppose a point $(y_0,r_0)$ of a cell has a polydisc $D(y_0,w)\times D(r_0,T)$ on which $|\psi|,|\psi^{*}|\le3\varepsilon$, and let $W_0$ be its normalized window (Lemma~\ref{lem:scaling}). Then every point of the cell lies at $|\xi|\le\frac18$, $|\sigma|\le\hat T/8$ in $W_0$, and real integrals over the cell are $\varepsilon w$ times the normalized ones, with the weight shift $\Sigma$ of Lemma~\ref{lem:scaling}.
\end{enumerate}
\end{lemma}

\begin{proof}
Two points of a cell are within $w/16$ in arclength at time $c$ and within $T/16$ in time. Since $|\nu-1|\le\frac14$ on the window, their distance in arclength at time $r_0$ is at most $w/8$. The count is $(r_2-r_1+T)/(T/16)$ times $L_0/(w/16)$. The last statement is Lemma~\ref{lem:scaling}.
\end{proof}

\subsection{The descent}

\begin{lemma}[Descent in space]\label{lem:space}
Let $U$ be a level-$n$ polydisc around $(x,t)$, and suppose that $x$ is $\Gamma^{-J}$-flat in it. Then $|\psi|,|\psi^{*}|\le\varepsilon_{n+1}$ on $D(x,w_n/(2\Gamma))$ at time $t$.
\end{lemma}

\begin{proof}
On $|\xi|\le1/(2\Gamma)$, the Taylor terms of order $\le J$ contribute at most $2\Gamma^{-J}$. Since $|\hat\psi_n|\le3$ on $D(0,1)$, the Taylor coefficients are at most $3$, so the tail is at most $3\sum_{j>J}(2\Gamma)^{-j}\le\Gamma^{-J}$. The disc is symmetric under conjugation, so the same bound holds for $\psi^{*}$.
\end{proof}

The next lemma is a form of propagation of smallness~\cite{LM}, in the time direction: smallness of $\psi$ on a disc at one time persists, on a smaller disc, for a short time, because the time derivatives are controlled by the space derivatives (Appendix~\ref{app:nagumo}).

\begin{lemma}[Descent in time]\label{lem:time}
Suppose that at time $t$, $|\psi|,|\psi^{*}|\le\varepsilon'$ on $D(x',w)$ with $\varepsilon'w\le c_{\rm N}$, and that $|\psi|,|\psi^{*}|\le3\varepsilon$ on $D(x',w)\times D(t,T)$. Let $m_0=\lceil\log_2(6\varepsilon/\varepsilon')\rceil$. Then
\[
|\psi|,|\psi^{*}|\le3\varepsilon'\quad\text{on}\quad D(x',w/2)\times D\big(t,\min(T/2,\ w^{2}/(32\mathsf Am_0))\big).
\]
\end{lemma}

\begin{proof}
Write $\psi(z,t+\sigma)=\sum_l\partial_t^{l}\psi(z,t)\sigma^{l}/l!$. This series converges on $D(t,T)$.

\emph{Head ($l\le m_0$).} By Theorem~\ref{thm:nagumo} (Appendix~\ref{app:nagumo}) and $(2l)!/l!\le(4m_0)^{l}$, the head is at most
\[
\varepsilon'\sum_l(16\mathsf Am_0|\sigma|/w^{2})^{l}\le2\varepsilon'\qquad\text{for }|\sigma|\le w^{2}/(32\mathsf Am_0).
\]

\emph{Tail ($l>m_0$).} Cauchy in time gives $|\partial_t^{l}\psi|\le3\varepsilon\,l!/T^{l}$. So the tail is at most $3\varepsilon2^{-m_0}=\varepsilon'/2$ for $|\sigma|\le T/2$.
\end{proof}

\begin{proof}[Proof of Lemma~\ref{cor:descend}]
Lemma~\ref{lem:space} gives $|\psi|,|\psi^{*}|\le\varepsilon_{n+1}$ on $D(x,w)$, with $w=w_n/(2\Gamma)$. Apply Lemma~\ref{lem:time} with $\varepsilon=\varepsilon_n$, $\varepsilon'=\varepsilon_{n+1}$ and $T=T_n$. Its smallness hypothesis holds, since $\varepsilon'w\le\varepsilon_0w_0=\eta_0^{1/2}\le0.15<c_{\rm N}=\frac16$. Moreover $m_0=\lceil\log_2(2\Gamma^{J})\rceil\le2+J\log_2\Gamma$ and $w=2w_{n+1}$, so the time radius is
\[
\frac{w^{2}}{32\mathsf Am_0}=\frac{w_{n+1}^{2}}{8\mathsf Am_0}\ \ge\ \frac{w_{n+1}^{2}}{100J\log\Gamma}.
\]
since $8\mathsf Am_0\le300\log\Gamma=100J\log\Gamma$ for $\log\Gamma\ge15$. Also $T_n/2\ge T_{n+1}$, since $T_{n+1}/T_n$ is $1/(1600J\Gamma^{2}\log\Gamma)$ for $n=0$ and $1/(16\Gamma^{2})$ for $n\ge1$. So the resulting polydisc contains $D(x,w_n/(4\Gamma))\times D(t,T_{n+1})$, which is a level-$(n+1)$ polydisc.
\end{proof}

\begin{proof}[Proof of Lemma~\ref{lem:weight}]
For $n\ge1$ we have $\varepsilon_n\le1$ and $w_n\le1$. Moreover
\[
\Sigma_n=2(nJ\log\Gamma-n\log3-\log\varepsilon_0)+\log\tfrac1{w_0}+n\log(4\Gamma)\le4nJ\log\Gamma .
\]
The case $n=0$ is Lemma~\ref{lem:level0}.
\end{proof}

\subsection{Leftover points}

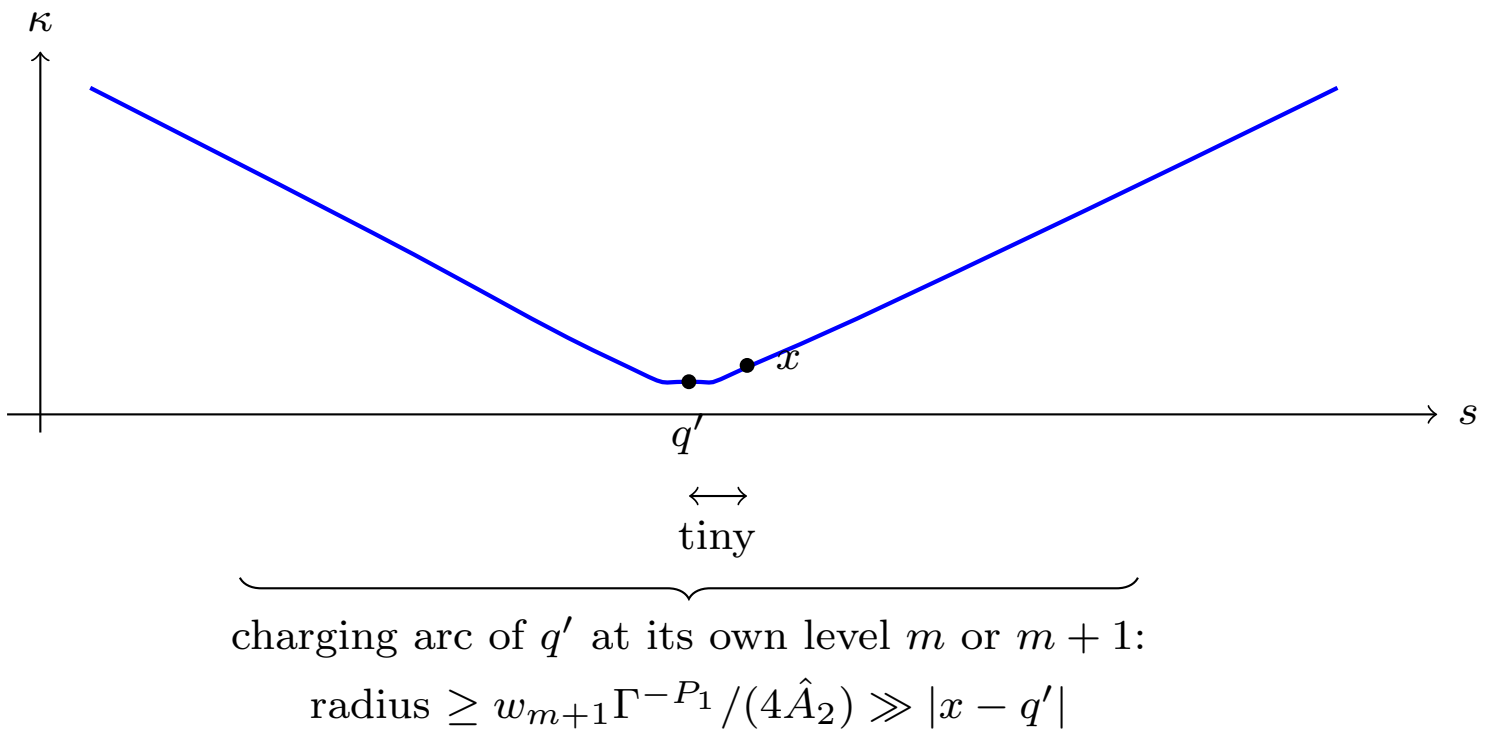
\begin{figure}[tbp]
\centering
\begin{tikzpicture}[x=1.1cm,y=1.2cm]
\draw[->] (-0.2,0)--(8.4,0) node[right]{\scriptsize $s$};
\draw[->] (0,-0.1)--(0,2.0) node[above]{\scriptsize $\kappa$};
\draw[thick,blue] plot[smooth,tension=0.8] coordinates {(0.3,1.8)(2,1.0)(3.4,0.32)(3.9,0.18)(4.4,0.32)(6,1.0)(7.8,1.8)};
\fill (3.9,0.18) circle (1.4pt); \node[below] at (3.9,0.12) {\scriptsize $q'$};
\fill (4.25,0.27) circle (1.4pt); \node[right] at (4.3,0.3) {\scriptsize $x$};
\draw[<->] (3.9,-0.45)--(4.25,-0.45); \node[below] at (4.07,-0.47) {\scriptsize tiny};
\draw[decorate,decoration={brace,amplitude=4pt,mirror}] (1.2,-0.9)--(6.6,-0.9);
\node[below,align=center] at (3.9,-1.0) {\scriptsize charging arc of $q'$ at its own level $m$ or $m+1$:\\ \scriptsize radius $\ge w_{m+1}\Gamma^{-P_1}/(4\hat A_2)\gg|x-q'|$};
\end{tikzpicture}
\caption{The hysteresis behind Lemma~\ref{lem:hyst}. A super-flat point $x$ that is regular at its own level $m$ sits very close to a minimum $q'$. If $q'$ is regular at its own level, its charging arc contains $x$, so $x$ is not a leftover point.}\label{fig:hyst}
\end{figure}

\begin{proof}[Proof of Lemma~\ref{lem:hyst}]
If $x$ is moderate at level $m$, then $\kappa(x)\ge\varepsilon_m\Gamma^{-N_0'}\ge\varepsilon_{m+1}\Gamma^{-N_0'}$. So suppose that $x$ is regular at level $m$. Lemma~\ref{lem:arc} in the level-$m$ window at $(x,r)$ gives a Morse minimum $q'$ with
\[
|x-q'|\le\frac{2w_m\hat\kappa_m(x)}{\hat\beta}\le2w_m\Gamma^{P_1-N_0'},\qquad\hat\beta=|\partial_\xi\hat\psi_m(x)|\ge\Gamma^{-P_1},
\]
with normalized slope $\hat b_{q'}\ge\frac12\Gamma^{-P_1}$ at level $m$, and with $\kappa\le\kappa(x)$ between $x$ and $q'$. In particular $\kappa(q')\le\kappa(x)<\theta$.

\emph{$q'$ is never moderate up to level $m$.} At every level $k\le m$ at which it has a polydisc, $\hat\kappa_k(q')\le\hat\kappa_k(x)<\Gamma^{-N_0'}$, because $x$ is flat at the levels $k<m$ and regular at $m$. So, by Theorem~\ref{thm:windows}(d) and Lemma~\ref{cor:descend}, either $n(q')\le m$ and $q'$ is regular at its own level, or $q'$ is flat at every level $\le m$.

\emph{Case $n(q')=k\le m$.} Then $q'$ is a charged minimum, and its charging arc has radius
\[
\ell_{q'}=w_k\hat b^{(k)}_{q'}/(4\hat A_2)\ge w_m\Gamma^{-P_1}/(4\hat A_2)>2w_m\Gamma^{P_1-N_0'}\ge|x-q'|,
\]
since $N_0'\ge2P_1+C$. So $x\in\cA(q')$, which contradicts $x$ being a leftover point.

\emph{Case $q'$ is flat through level $m$.} It has a level-$(m+1)$ polydisc. Its normalized slope there is
\[
\hat b^{(m+1)}_{q'}=\frac{w_{m+1}\varepsilon_m}{w_m\varepsilon_{m+1}}\hat b^{(m)}_{q'}\ge\frac{\Gamma^{J-1}}{12}\cdot\tfrac12\Gamma^{-P_1}\ge\Gamma^{-P_1},
\]
since $\Gamma^{J-1}\ge24$. So $q'$ is not flat at $m+1$, and $n(q')=m+1$. If $q'$ is regular at $m+1$, it is a charged minimum, and its arc has radius at least $w_{m+1}\Gamma^{-P_1}/(4\hat A_2)=w_m\Gamma^{-P_1-1}/(16\hat A_2)>|x-q'|$; again $x\in\cA(q')$, a contradiction. If $q'$ is moderate at $m+1$, then $\kappa(x)\ge\kappa(q')\ge\varepsilon_{m+1}\Gamma^{-N_0'}$. So in every case that is not a contradiction, $\kappa(x)\ge\varepsilon_{m+1}\Gamma^{-N_0'}$.
\end{proof}

\subsection{The order of the constants}\label{sec:constants}

Table~\ref{tab:constants} lists every constant of \S\S\ref{sec:descent}--\ref{sec:accounting} with the conditions it must satisfy and the reason for each. Each depends only on those above it; the exponent $N$ is chosen after all the others, and $\Gamma$ last of all (\S\ref{sec:proof}).

\begin{table}[htbp]
\centering\small
\renewcommand{\arraystretch}{1.2}
\begin{tabular}{>{\raggedright\arraybackslash}p{0.2\textwidth}>{\raggedright\arraybackslash}p{0.14\textwidth}>{\raggedright\arraybackslash}p{0.56\textwidth}}
\toprule
constant & depends on & conditions, and why\\\midrule
$c_0,C_0$; $C_j$ & universal & analyticity radius and bound (Theorem~\ref{thm:AN}); interior estimates (Appendix~\ref{sec:analytic}). $c_0$ is shrunk so that $\eta_0\le\frac1{45}$; then $\varepsilon_0w_0=\eta_0^{1/2}\le0.15<c_{\rm N}$ automatically\\
$\hat A_1,\hat A_2,\hat A_3$; $\mathsf A$, $c_{\rm N}$ & universal & derivative bounds in a window (\S\ref{sec:class}); Nagumo constants (Theorem~\ref{thm:nagumo})\\
$J=3$ & -- & flatness order; $J\ge3$ makes the zoom factor $48\Gamma^{2-J}$ smaller than $1$\\
$P_1>P_2>P_3$, $N_0'$ & -- & the hierarchy of Theorem~\ref{thm:windows}(d) (every point is moderate, regular or flat). $P_3\ge J$: flat points can be zoomed. $N_0'\ge4P_1+C$: charged minima are Morse, their arcs are long, and their cores dissipate (Lemma~\ref{lem:slopes}); and Lemma~\ref{lem:hyst}\\
$C_*,C_3,C_4,C_5$; $C_6$ & $P_1$ & window constants at $P=P_1$, used at every level; $C_6=C_3+360$\\
$N$ & everything above & chosen \emph{last}, so that:
$N\ge N(P_1)$ (the Window Theorem; this includes $N\ge2C_4$);
$N>4P_1+C$ (the Dirichlet arcs lie in the monotone arcs, \S\ref{sec:arcs9});
$N\ge J(J+N_0'+5)+N_0'$ (so $n_*\ge J+N_0'+4$: leftover points are deep);
$N$ larger than $2C_5$ plus twice the exponent of $\pp$ in Proposition~\ref{prop:charged}, plus $4$ (deficits are rare)\\
$\Gamma$ large & everything above, including $N$ & $t_*$ close to $\omega$; used for $\log\Gamma\ge46$ (the allowed loss), $\log\Gamma\ge15$ (Lemma~\ref{cor:descend}), $\Gamma^{J-1}\ge24$ (Lemma~\ref{lem:hyst}), $\Gamma\ge10^{5}\hat A_2^{2}$ (Lemma~\ref{lem:slopes}), $r_\theta\ge3/\Gamma$, and the final sums\\
\bottomrule
\end{tabular}
\caption{The constants of \S\S\ref{sec:descent}--\ref{sec:accounting}, in the order in which they are chosen.}\label{tab:constants}
\end{table}

\end{document}